\documentclass[10pt,reqno]{amsart}

\usepackage[margin=1in]{geometry}
\usepackage[fleqn,tbtags]{mathtools}
\usepackage[shortlabels]{enumitem}
\usepackage{graphicx}
\usepackage{amssymb}
\usepackage{amsmath}
\usepackage{amsthm}
\usepackage{mathrsfs}
\usepackage{extarrows}
\usepackage[T1]{fontenc}

\usepackage{eucal}
\usepackage{microtype}
\usepackage{enumitem}
\usepackage{tikz}
\usepackage{tikz-cd}
\usetikzlibrary{arrows,positioning,calc}
\usepackage{xcolor}
\definecolor{myref}{HTML}{C7254E}
\definecolor{mycite}{HTML}{0077CC}
\definecolor{myurl}{HTML}{009688}

\usepackage[
    colorlinks=true,
    linkcolor=myref,
    citecolor=mycite,
    urlcolor=myurl,
    hypertexnames=false
]{hyperref}
\usepackage[nameinlink, capitalize, noabbrev]{cleveref}

\DeclareFontFamily{U}{mathx}{}
\DeclareFontShape{U}{mathx}{m}{n}{<-> mathx10}{}
\DeclareSymbolFont{mathx}{U}{mathx}{m}{n}
\DeclareMathSymbol{\bigboxtimes}{\mathop}{mathx}{"D2}

\theoremstyle{definition}
\newtheorem{defi}{Definition}[section]

\newtheorem{nota}[defi]{Remark}

\theoremstyle{plain}
\newtheorem{thm}[defi]{Theorem}
\newtheorem{prop}[defi]{Proposition}
\newtheorem{lem}[defi]{Lemma}
\newtheorem{coro}[defi]{Corollary}

\newcommand{\bb}{\mathbb}
\newcommand{\mcal}{\mathcal}
\newcommand{\scr}{\mathscr}
\newcommand{\TT}{\mathbf T}
\newcommand{\Hilb}{\mathsf{Hilb}}
\newcommand{\dHilb}{\mathsf{dHilb}}
\newcommand{\spec}{\operatorname{Spec}}
\newcommand{\DT}{\mathsf{DT}}

\newcommand{\Tot}{\operatorname{Tot}}
\newcommand{\Sym}{\operatorname{Sym}}
\newcommand{\Exp}{\mathsf{Exp}}
\newcommand{\Log}{\mathsf{Log}}
\newcommand{\rank}{\operatorname{rank}}
\newcommand{\supp}{\operatorname{supp}}
\newcommand{\Lamhat}{\widehat{\Lambda}}
\newcommand{\SP}{\operatorname{sp}}
\newcommand{\vir}{\mathrm{vir}}
\newcommand{\loc}{\mathrm{loc}}
\newcommand{\Spin}{\mathsf{Spin}}
\newcommand{\Kos}{\mcal{K}\mathrm{os}}

\title[$K$-theoretic zero-dimensional $\mathrm{DT}_4$-invariants for local Calabi-Yau $4$-folds]{$K$-theoretic zero-dimensional Donaldson-Thomas invariants\\for local Calabi-Yau $4$-folds}

\author{Xiaolong Liu}
\address{Institute of Mathematics, Academy of Mathematics and Systems Sciences, Chinese Academy of Sciences, Beijing, China}
\email{liuxiaolong@amss.ac.cn}



\begin{document}
	
\begin{abstract}
We define and compute the $K$-theoretic zero-dimensional Donaldson-Thomas invariants for local log Calabi-Yau $4$-folds with smooth boundary. Our approach combines a degeneration formula with a quantum difference equation, and also gives a new proof of Nekrasov's magnificent four conjecture.
\end{abstract}
	
\maketitle
	
\section{Introduction}\label{sec:intro}
\subsection{Background}
Donaldson-Thomas invariants of Calabi-Yau 4-folds are defined in special cases by \cite{CL14} and in general by \cite{BJ, OT}. 
They recently gain increasing interests because of its connections to different subjects including enumerative geometry \cite{KP,CMT,KT}, geometric representation theory \cite{CZ,COZZ25,COZZ26}, and mathematical physics \cite{Nek,KN,PYZ}. 

The main player of this paper are Hilbert stacks of points on Calabi-Yau 4-folds, or more generally logarithmic Calabi-Yau 4-folds $(X,D)$ where $D$ is a smooth anti-canonical divisor of a smooth 4-fold $X$. In physics language, such moduli spaces parametrize $\mathrm{D}_0$-$\mathrm{D}_8$ bound states. Here we are interested in their $K$-theoretic counting invariants. The precise setting and main results are explained in the coming section. 

\subsection{\texorpdfstring{$K$}{K}-theoretic relative Donaldson-Thomas theory}\label{sec:intro-K-th-rel-DT4}

Let $Y$ be a smooth quasi-projective $3$-fold and $S$ a smooth divisor of $Y$. Consider the local log Calabi-Yau 4-fold of form 
\[X=\Tot(\omega_Y(S)), \quad D=\Tot(\omega_S).\]
We equip the pair $(X,D)$ with a (possibly trivial) Calabi-Yau torus $\TT$-action, preserving the log Calabi-Yau forms, such that the total-space presentations above are $\TT$-equivariant. Let $\scr L\in\operatorname{Pic}^{\TT}(X)$, and let $y$ be the
character of an auxiliary torus $\bb C^*_y$ which acts on $X$ trivially.

We consider the relative Hilbert stack $\Hilb^n(X,D)$ of length $n$ zero dimensional subschemes on $(X,D)$ \cite{LW15}. 
By \cite{CZZ}, the natural evaluation map 
\[\Hilb^n(X,D)\to\mcal A^n\]
to the smooth stack $\mcal A^n$ of expanded pairs has a $(-2)$-shifted symplectic derived enhancement. It is in general a Deligne-Mumford stack with nontrivial stabilizer groups. By adapting the construction of \cite{OT, Kuh}, we show that:



\begin{prop}[Definitions \ref{def on tw pb-special}, \ref{def on tw pb}, Propositions \ref{rmk:two-special-cases}, \ref{prop:special-case-II}]
There is a class  
\[
\widehat{\scr O}^{\vir}_{\Hilb^n(X,D),\scr L,y}\in K_0^{\TT}(\Hilb^n(X,D))_{\loc}[y^{\pm1/2}],
\]
which satisfies the following properties:
\begin{enumerate}
    \item If $D=\emptyset$, then $\Hilb^n(X,D)=\Hilb^n(X)$ is a quasi-projective scheme, and 
    \[
    \widehat{\scr O}^{\vir}_{\Hilb^n(X),\scr L,y}=\widehat{\scr O}^{\vir}_{\Hilb^n(X)}\otimes\Lamhat_{-1}(\scr L^{[n]}\otimes y^{-1}),
    \]
    where $\widehat{\scr O}^{\vir}_{\Hilb^n(X)}$ is the virtual sheaf \cite{OT} and $\Lamhat_{-1}(\scr L^{[n]}\otimes y^{-1})$ is the tautological insertion.
    \item If $(Y,S)$ is the total space of a line bundle of (possibly non-proper) smooth surface pair, as in the local curve and local surface cases considered below, then
    \[
    \widehat{\scr O}^{\vir}_{\Hilb^n(X,D),\scr O,y}\in K_0^{\TT}(\Hilb^n(X,D))[y^{\pm1/2}]
    \]
    lies in the non-localized $K_0$-group.
\end{enumerate}
\end{prop}
Here we note that virtual structure sheaf of $\Hilb^n(X,D)$ does not exist in general because a line bundle on a DM stack does not necessarily have 
a square root as a $G$-theory class. This failure can be exactly sorted out by combining with tautological insertions and descending from the spin gerbe of \cite{Kuh} (cf.~\cite[Prop.~1.15]{CKM22},~\cite[Eq.~(34)]{KR25}).

Suppose $\Hilb^n(X,D)^{\TT}$ is proper for every $n\geq 1$. Throughout, we use the canonical orientation constructed in \cite[Thm.~4.6,~Rmk.~4.10]{CZZ}\footnote{For the existence of orientations of general case, see \cite{CGJ20,CGJ25,JU25} for details.}.
We can define the series
\[
 \DT(X,D)_{\scr L}(\mathfrak t,y;q) :=1+\sum_{n\geqslant 1}q^n\chi_{\TT}\!\left(
 \Hilb^n(X,D),\widehat{\scr O}^{\mathrm{vir}}_{\Hilb^n(X,D),\scr L,y}\right).
\]
Here $\mathfrak t$ denotes the characters of $\mathbf T$ and $\chi_{\TT}$ denotes the equivariant Euler characteristic as in Remark \ref{rmk:T-equi-chi}.

\subsection{Magnificent four}
In the case of $(X,D)=(\bb C^4,\emptyset)$, Nekrasov \cite{Nek} conjectured a remarkable closed formula for the partition function, known as the magnificent four conjecture. It was recently proved by Kool-Rennemo \cite{KR25} using the factorization sequences of Okounkov \cite{Oko17}.

One of the main purposes of this paper is to give a different proof of Nekrasov's magnificent four conjecture using a quantum difference equation (Theorem \ref{thm:QDE}), which deduced from degeneration formula, and pole analysis. 


\begin{thm}[{\cite[Thm.~1.1]{KR25}}, Theorem~\ref{thm:DT-C4}]
\label{thm:intro-DT-C4}
Let $\mathbf T=\{t_1t_2t_3t_4=1\}\subset(\bb C^*)^4$ act canonically on $\bb C^4$. Then we have
\[
 \DT(\bb C^4)_{\scr O}(\mathfrak t,y;-q)=\Exp\left(
 \frac{[t_1t_2][t_1t_3][t_2t_3][y]}
 {[t_1][t_2][t_3][t_4]\,
 [y^{1/2}q][y^{1/2}q^{-1}]}\right).
\]
Here we set $[x]=x^{1/2}-x^{-1/2}$ for a symbol $x$ and $\Exp$ is the plethystic exponential as in Conventions and Notations \eqref{note: Exp-def}.
\end{thm}
For another proof using the action of the cohomological Hall algebra of $\bb C^4$, see also \cite[Thm.~1.5]{Cao26}.

\subsection{\texorpdfstring{$K$}{K}-theoretic zero-dimensional DT series of local Calabi-Yau \texorpdfstring{$4$}{4}-folds}
By virtue of the degeneration technique, our main theorem is to prove the general case.
\begin{thm}[Theorem \ref{thm:tautological-DT4}]\label{thm:intro-tautological-DT4}
Under the assumptions of \S\ref{sec:intro-K-th-rel-DT4}, we have 
\[
\DT(X,D)_{\scr L}(\mathfrak t,y;-q)
 =\Exp\left(\chi_{\TT}\left(X,\frac{q(T_X(-\log D)-T_X^{\vee}(\log D))\left((\scr L\otimes y^{-1})^{1/2}-(\scr L\otimes y^{-1})^{-1/2}\right)}{\left(1-q(\scr L\otimes y^{-1})^{1/2}\right)\left(1-q(\scr L\otimes y^{-1})^{-1/2}\right)}\right)\right).
\]
\end{thm}

For smooth projective Calabi-Yau $4$-folds with trivial torus $\mathbf T$, an analogous formula holds by combining the work of Bojko \cite{Bojko24} and the wall-crossing formula recently proved by Bojko-Kuhn-Liu-Thimm \cite{BKLT26}.

Our proof proceeds by degeneration, reducing the general case to three basic cases: magnificent four (Theorem \ref{thm:intro-DT-C4}), local curves (Theorem \ref{thm:DT-local-curve}), and local surfaces (Theorem \ref{thm:local-canonical-surface}). For local curves, we apply the degeneration formula to degenerations of the marked base curve into unions of rational curves. For local surfaces, we combine the degeneration formula with the algebraic cobordism of surfaces equipped with line bundles.

\subsection*{Conventions and Notations}
\begin{enumerate}
\item Pick $F\in R[\![q]\!]$ for a ring $R$, let $[q^n]F\in R$ denote the coefficient of $q^n$ in $F$.
    \item All $K_0$-groups here are taken with $\bb Q$-coefficients.
    \item For torus $\TT$ acting on $\mathsf M$, we define localized $K_0$-group as
$K^{\TT}_0(\mathsf M)_{\loc}:=K^{\TT}_0(\mathsf M)\otimes_{\bb Q[\mathfrak t^{\pm1}]}\bb Q(\mathfrak t^{1/2})$ for characters $\mathfrak t$ of $\TT$.
    \item For any equivariant vector bundle $W$, we define 
\[
\Lambda_{-1}(W):=\sum_{i\geqslant 0}(-1)^i\left[\Lambda^iW\right],\quad 
\widehat{\Lambda}_{-1}(W):=\frac{\Lambda_{-1}(W)}{\sqrt{\det W}}.
\]
For latter one, $\sqrt{\det W}$ defined in $K_0$-groups of quasi-projective schemes.
\item Let $\Phi_k:K_0^{\TT}(\mathrm{pt})_{\loc}[y^{\pm1/2}][\![q]\!]\to K_0^{\TT}(\mathrm{pt})_{\loc}[y^{\pm1/2}][\![q]\!]$ be the \textit{Adams-type operation} defined by \[
\Phi_k\left(F(\mathfrak t^{1/2},y^{1/2},q)\right)=F(\mathfrak t^{k/2},y^{k/2},q^k).
\]
\item\label{note: Exp-def} For any $F\in qK_0^{\TT}(\mathrm{pt})_{\loc}[y^{\pm1/2}][\![q]\!]$, we define the \textit{plethystic exponential} of $F$ as 
    \[
    \Exp(F):=\exp\left(
    \sum_{k\geqslant 1}\frac{\Phi_k(F)}{k}
    \right).
    \]
\item For any $G\in 1+qK_0^{\TT}(\mathrm{pt})_{\loc}[y^{\pm1/2}][\![q]\!]$, we define the \textit{plethystic logarithm} of $G$ as 
    \[
    \Log(G):=
    \sum_{k\geqslant 1}\frac{\mu(k)}{k}\log(\Phi_k(G)).
    \]
    Here $\mu$ is the M\"obius function. Hence $\Log(\Exp F)=F$ and $\Exp(\Log(G))=G$.
\end{enumerate}

\subsection*{Acknowledgments}
The author is deeply grateful to Professor Yalong Cao for numerous long and fruitful discussions, as well as for his constant support, encouragement and generous guidance throughout this project.

\subsection*{AI usage declaration}
The author used GPT-6 Astra to search for references, discuss proof strategies, and check proofs. The paper was written entirely by the author, who independently verified all arguments and references and takes full responsibility for its contents.

\section{\texorpdfstring{$K$}{K}-theoretic zero-dimensional relative local \texorpdfstring{$\mathsf{DT}_4$}{DT4} theory}
\label{sec:pre-K-relDT}
\subsection{Relative Hilbert stacks of points}
For a smooth pair $(X,D)$, Li-Wu \cite{LW15} construct the relative Hilbert stack $\Hilb^n(X,D)$ over the stack of expansions $\mcal A^n$. The rubber Hilbert stack $\Hilb^{\sim,n}(\Delta,D_0\sqcup D_{\infty})$ can be defined over $\mcal A^{\sim,n}$ similarly. Furthermore, they prove the following fundamental result.

\begin{thm}[{\cite{LW15}}]
The relative Hilbert stacks $\Hilb^n(X,D)$ and $\Hilb^{\sim,n}(\Delta,D_0\sqcup D_{\infty})$ are Deligne-Mumford stacks which are proper if $(X,D)$ is proper.
\end{thm}

\begin{nota}
In \S\ref{sec:QDE}--\S\ref{sec:local-surfaces} of this article, we all consider the case of total spaces of splitting bundles over projective varieties with canonical non-trivial Calabi-Yau torus action. In all these cases we always have proper fixed loci by the previous theorem; see also \cite[Rmk.~2.23]{CZZ} for details.
\end{nota}

If $(X,D)$ is moreover a log Calabi-Yau pair of dimension four, then \cite{CZZ} proved the following theorem which will be used to construct the virtual structures later.

\begin{thm}[{\cite[Thm. ~3.3,~Thm~4.6,~Appendix~C]{CZZ}}]
Let $(X,D)$ be a log Calabi-Yau $4$-pair with $X$ and $D$ are smooth quasi-projective varieties. Assume there exists a smooth pair $(Y,S)$ such that 
\[
X=\Tot(\omega_Y(S)),\qquad D=\Tot(\omega_S),
\]
then the structure map $\Hilb^n(X,D)\to\mcal A^n$ admits a derived enhancement
\[
\mathsf{r}_{X\to D}^n:\dHilb^n(X,D)\to\mcal A^n
\]
which is an exact $(-2)$-shifted symplectic fibration with canonical orientation. This also holds for Hilbert stacks of simple degenerations $\dHilb^n(\mcal X/\bb A^1)\to\mcal C^n$ and rubber Hilbert stacks $\mathsf{r}^{\sim,n}:\dHilb^{\sim,n}(\Delta,D_0\sqcup D_{\infty})\to\mcal A^{\sim,n}$.
\end{thm}

\begin{nota}
For the orientation, we always choose the canonical one; see \cite[Rmk.~4.4,~Rmk.~4.10]{CZZ} for details. The exactness here imply the isotropy condition of obstruction theory; see \cite[Def.~1.10]{park21} and \cite[Rmk.~5.2.5]{park24} for details.
\end{nota}

Before constructing the virtual fundamental sheaf and its insertion, we first give some useful results.

\begin{lem}\label{lem:global-quotient-resolution}
For $n > 0$, consider $H^n$ to be the following cases.
\begin{enumerate}
    \item $H^n=\Hilb^n(X,D)$ or $\Hilb^{\sim,n}$, where $X$ is a smooth quasi-projective variety with a torus $\TT$-action, and let $D\subset X$ be a $\TT$-invariant smooth, possibly disconnected divisor.
    \item $H^n=\Hilb^{n}(\mcal X/\bb A^1)$, where $\mcal X\to\bb A^1$ is one of simple-degeneration of the local curves and local surfaces used below.
\end{enumerate}
Then we have $\TT$-equivariant isomorphism
\[
H^n\cong[U_n/G_n]
\]
for an algebraic torus $G_n$ and a quasi-projective $\TT$-equivariant scheme $U_n$ with an ample line bundle linearized by both $\TT$ and $G_n$. In particular, $\bb L_r|_{H^n}$ has a symmetric resolution for corresponding $(-2)$-shifted symplectic fibration $r$, in sense of \cite[Setting~2.5(3)]{CTZ}.
\end{lem}
\begin{proof}
For case (1), \cite[Cor.~2.14]{Bri17} gives a
$\TT$-equivariant locally closed immersion $X\hookrightarrow\bb P(V)$ for a finite-dimensional $\TT$-representation $V$. Let $(\overline{X}_0,\overline{D}_0)$ be its closure. We can take $\TT$-equivariant log resolution $(\overline{X},E)$, which is a smooth snc pair, of $(\overline{X}_0,\overline{D}_0)$ preserving original $X$; the existence follows from log resolution and its smooth functoriality as described in \cite{Kol07}. Let $\overline{D}\subset E$ denote the closure of $D$ in $\overline{X}$. Then by the similar arguments of the proof of \cite[Lem.~3.7]{Liu26}, we can prove $\overline{D}$ is again smooth. Hence $(\overline{X},\overline{D})$ is a compactified smooth pair. Then consider deformation to normal cone via $\overline{D}\subset\overline{X}$, we can get an equivariant projective family $\overline{\mcal X}\to\bb A^1$.

For case (2), we can take projective compactification to get a projective family $\overline{\mcal X}\to\bb A^1$, which is automatically torus equivariant; see also \cite[Lem.~3.23]{Liu26}.

In both cases, we denote the resulting equivariant compactified family by $\overline{\mcal X}\to\bb A^1$. Let $\overline{\mathfrak X}\to\mcal C^n$ be the family of stacks of expanded degenerations and $\overline{\mcal X}[n]\to\bb A^{n+1}$ be the $n$-th standard expanded family, with base map $(u_0,\ldots,u_n)\longmapsto u_0\cdots u_n$.

By \cite[\S2.2, Def.~3.1, Thm.~3.10]{GHH19}, the stack
$\Hilb^n(\overline{\mcal X}/\bb A^1)\to\mcal C^n$ has a presentation
\[
 \Hilb^n(\overline{\mcal X}/\bb A^1)
 \cong [U_n^{\mathrm s}/(\bb G_m)^n],
\]
where $U_n^{\mathrm s}\subset\Hilb(\overline{\mcal X}[n]/\bb A^{n+1})$ is the GIT-stable open quasi-projective subscheme. This proves the case for family Hilbert stacks.

For relative Hilbert stacks and corresponding rubber Hilbert stacks, applying \cite[Cor.~4.8,~Prop.~4.11]{Hu24} with $I=\{n+1\}$ and $I=\{1,n+1\}$, respectively, we obtain
\[
\Hilb^n(\overline{X},\overline{D})\cong[U_n^s\cap Z(u_n)/(\bb G_m)^n],\qquad
\Hilb^{\sim,n}(\overline{\Delta},\overline{D}_0\sqcup\overline{D}_{\infty})\cong[U_n^s\cap Z(u_0,u_n)/(\bb G_m)^n].
\]
The contraction of the expanded bubbles to $\overline X$
induces Hilbert-Chow type morphism $U_n^{\mathrm s}\cap V(u_n)
 \to \Sym^n\overline X$. Then the un-compactified one is just the base-change of this morphism along open immersion $\Sym^nX\subset\Sym^n\overline X$. This proves the relative and rubber case.

Finally, by \cite[Lem.~2.3(2), Prop.~2.6]{KR18}, the equivariant perfect complexes $\bb L_r|_{H^n}$ admit bounded equivariant vector-bundle resolutions. Applying the similar arguments as in \cite[Prop.~4.1]{OT}, we can get the symmetric resolution. The construction is equivariant for both tori and descends to the quotient stacks.
\end{proof}

\begin{lem}\label{lem:DM-stack-K-group-fixed-iso}
Let $\mathsf M$ be a separated Deligne-Mumford stack of finite type with torus $\TT$-action. Let $c:\mathsf M\to\overline{\mathsf M}$ be the coarse moduli space with induced unique canonical $\TT$-action. 
Consider the Cartesian diagram:
\[\begin{tikzcd}
	{\mathsf F:=\mathsf M\times_{\overline{\mathsf M}}\overline{\mathsf M}^{\TT}} & {\overline{\mathsf M}^{\TT}} \\
	{\mathsf M} & {\overline{\mathsf M},}
	\arrow["{c_F}", from=1-1, to=1-2]
	\arrow["i", hook, from=1-1, to=2-1]
	\arrow["\square"{description}, draw=none, from=1-1, to=2-2]
	\arrow[hook, from=1-2, to=2-2]
	\arrow["c", from=2-1, to=2-2]
\end{tikzcd}\]
then we have isomorphism
\[
i_*:K_0^{\TT}(\mathsf F)_{\loc}\cong K_0^{\TT}(\mathsf M)_{\loc}.
\]
Here we note that in general $\mathsf F\neq\mathsf M^{\TT}$.
\end{lem}
\begin{proof}
By \cite[Prop~3.11]{AKLPR2} and Noetherian induction, there exists a finite $\TT$-invariant stratification of $(\overline{\mathsf M}\backslash\overline{\mathsf M}^{\mathbf T})_{\mathrm{red}}$ by locally closed subspaces $U_i$ such that
\[
[U_i/\TT]\cong V_i\times BH_i
\]
over \(B\mathbf T\) for an affine scheme $V_i$ and a closed subgroup $H_i\subset\TT$. Note that since $U_i^{\mathbf T}=\emptyset$, we have $H_i\subsetneq\TT$.

Choose a non-trivial character $\chi_i$ of $\TT$ such that $\chi_i|_{H_i}=1$. Write $\mathsf M_i:=c^{-1}(U_i)$, then the corresponding line bundle on $B\TT$ pulls back to a trivial line bundle on $V_i\times BH_i$, which induce the $\TT$-equivariant isomorphism
\[
\scr O_{\mathsf M_i}\otimes\chi_i\cong\scr O_{\mathsf M_i}.
\]
Hence $(1-\chi_i)K_j^{\TT}(\mathsf M_i)=0$ for any $j\geq0$, hence $K_j^{\TT}(\mathsf M_i)_{\loc}=0$. Using dévissage and the localization sequence, we get $K_j^{\TT}(\mathsf M\backslash\mathsf F)_{\loc}=0$. Then the lemma follows from this and localization sequence.
\end{proof}

\begin{nota}\label{rmk:T-equi-chi}
If $p:\mathsf F\to\mathrm{pt}$ is proper, then we define
\[
\chi_{\TT}:K^{\TT}_0(\mathsf M)_{\loc}
\to K_0^{\TT}(\text{pt})_{\mathrm{loc}},\qquad
\alpha\mapsto p_*(i_*)^{-1}\alpha,
\]
which is extended to $\chi_{\TT}:K^{\TT}_0(\mathsf M)_{\loc}[y^{\pm1/2}]
\to K_0^{\TT}(\text{pt})_{\mathrm{loc}}[y^{\pm1/2}]$ when we use auxiliary variable $y$.

Let $\mathsf M$ be one of the general Li-Wu relative, family or rubber Hilbert stacks of points with $\TT$-action we used in this paper. For geometric point $[Z]\in\mathsf F$ and denote $G$ be the scaling group of bubbles, let $H^{\circ}=\mathrm{Stab}_{\mathbf T\times G}([Z])^{\circ}$, we can prove that $H^\circ\cong\TT$ using Li-Wu stability. By \cite[Prop.~A.23]{AKLPR}, we have closed embedding $i':\mathsf M^{\mathbf T}\hookrightarrow\mathsf M$, then the previous arguments shows that $(\mathsf M^{\TT})_{\mathrm{red}}=\mathsf F_{\mathrm{red}}$. Then dévissage give us $K_0^{\TT}(\mathsf M^{\TT})\cong K_0^{\TT}(\mathsf F)$ canonically. Hence $\chi_{\TT}$ can also be defined as $p'_*(i_*')^{-1}$ for $p':\mathsf M^{\TT}\to\mathrm{pt}$ which are compatible to all the constructions we used.
\end{nota}

\subsection{Identification of spin gerbe and root stack}
From now on, we will first assume $\mathsf M\to B$ to be the Hilbert stack of $n$ points of log Calabi-Yau $4$-smooth pairs $(X,D)$ such that there exists a smooth pair $(S,C)$ of surface and line bundle $\scr N\in\mathrm{Pic}(S)$ such that
\[
Y:=\Tot_S(\scr N),S_Y=Y|_{C},X=\Tot(\omega_Y(S_Y)),D=\Tot(\omega_{S_Y}),
\]
with two spectral constructions, or their stacks of simple degenerations, with corresponding stack of expansions of degenerations $B$, or their rubber Hilbert stacks. For example, for local curves and local surfaces. 
Let $\TT$ be the Calabi-Yau torus acting on them. We will handle general local case in \S\ref{subsec:general-virtual-pullback}. We fix the orientation given by the local structure.

Write universal diagram as
\[\begin{tikzcd}
	{\mcal Z} & {\mathfrak X|_{\mathsf M}} & {\mathfrak X} \\
	& {\mathsf M} & B
	\arrow[hook, from=1-1, to=1-2]
	\arrow["q"', from=1-2, to=1-3]
	\arrow["\pi"', from=1-2, to=2-2]
	\arrow["\square"{description}, draw=none, from=1-2, to=2-3]
	\arrow[from=1-3, to=2-3]
	\arrow[from=2-2, to=2-3]
\end{tikzcd}\]
and let 
\[
C_I:=\mathbf R\pi_*\mathbf R\scr Hom_{\mathfrak X|_{\mathsf M}}(\scr I_{\mcal Z},\scr I_{\mcal Z})_0[2]
\]
be the symmetric complex in sense that $C_I\cong C_I^{\vee}$ given by canonical Serre duality, with canonical orientation.
We also define 
\[
\scr L^{[n]}:=\pi_*(\scr O_{\mcal Z}\otimes q^*\scr L)
\]
for any $\TT$-equivariant line bundle $\scr L\in\mathrm{Pic}(\mathfrak X)$ pulled back from $X$, which is called the \textit{tautological vector bundle} of rank $n$.

\begin{prop}\label{prp:spin=root-stack-I}
In our case, we have a canonical $\TT$-equivariant equivalence
\[
\Spin_{\mathsf M}(C_I)\cong\sqrt{(\det\scr O^{[n]})/\mathsf M},
\]
where $\Spin_{\mathsf M}(C_I)$ is the spin gerbe over $\mathsf M$ defined by \cite[\S4.2]{Kuh}, and $\sqrt{(\det\scr O^{[n]})/\mathsf M}$ is the root stack of the determinant of the tautological bundle over $\mathsf M$.
\end{prop}
\begin{proof}
We first prove a fact that $\Spin_{\mathsf M}(P\oplus P^{\vee})\cong\sqrt{(\det P)/\mathsf M}$ for a perfect complex $P$. Indeed, choose any locally free resolution $E^{\bullet}=P^{\bullet}\oplus(P^{\bullet})^{\vee}$, by the comparison of standard Clifford module $\bigwedge^{\bullet}(P^0)^{\vee}$ and the spinor module, we know that the spin gerbe is equivalent to the root gerbe of 
\[
\det(E^{\bullet}_+[1])\otimes\det P^0
=\det P\otimes\left(\bigotimes_{j>0}(\det P^j)^{(-1)^{j+1}}\right)^{\otimes 2}.
\]
This proves the claim.

Now we consider $\mathfrak X^{\circ}|_{\mathsf M}$ be the universal family removing the double and boundary divisors.
By assumption, we have 
\[\begin{tikzcd}
	{\bb A^1\times\mathfrak X^{\circ}|_{\mathsf M}} & {\bb A^1\times\mathfrak Y^{\circ}|_{\mathsf M}} & {\bb A^1\times\mathfrak S^{\circ}|_{\mathsf M}} & {\bb A^1\times\mathsf M} \\
	{\mathfrak X^{\circ}|_{\mathsf M}=\Tot_{\mathfrak Y^{\circ}|_{\mathsf M}}(\omega_{\mathfrak Y^{\circ}|_{\mathsf M}/\mathsf M})} & {\mathfrak Y^{\circ}|_{\mathsf M}=\Tot_{\mathfrak S^{\circ}|_{\mathsf M}}(\scr N)} & {\mathfrak S^{\circ}|_{\mathsf M}} & {\mathsf M}
	\arrow["{\mathrm{id}\times \pi_{XY}}", from=1-1, to=1-2]
	\arrow["{\mathrm{pr}_{\mathfrak X^{\circ}|_{\mathsf M}}}", from=1-1, to=2-1]
	\arrow["{\mathrm{id}\times i_0}", shift left=2, from=1-2, to=1-1]
	\arrow["{\mathrm{id}\times \pi_{YS}}", from=1-2, to=1-3]
	\arrow["{\mathrm{pr}_{\mathfrak Y^{\circ}|_{\mathsf M}}}", from=1-2, to=2-2]
	\arrow["{\mathrm{id}\times p}", from=1-3, to=1-4]
	\arrow["{\mathrm{pr}_{\mathfrak S^{\circ}|_{\mathsf M}}}", from=1-3, to=2-3]
	\arrow["{\mathrm{pr}_M}", from=1-4, to=2-4]
	\arrow["{\pi_{XY}}", from=2-1, to=2-2]
	\arrow["{\pi_X}"{description}, bend right = 20, from=2-1, to=2-4]
	\arrow["{i_0}", shift left=2, from=2-2, to=2-1]
	\arrow["{\pi_{YS}}", from=2-2, to=2-3]
	\arrow["{\pi_Y}"{description}, bend right = 15, from=2-2, to=2-4]
	\arrow["p", from=2-3, to=2-4]
\end{tikzcd}\]
of smooth universal families with two bundle-structures and their $\bb A^1$-products, where $i_0$ be the zero section.
Denote $\scr G:=\pi_{XY,*}\scr O_{\mcal Z}$ and $\scr H:=\pi_{YS,*}\scr G$. Write 
\begin{align*}
&A:=\mathbf R\pi_{Y,*}\mathbf R\scr Hom_{\mathfrak Y^{\circ}|_{\mathsf M}}(\scr G,\scr G),\quad C_F:=\mathbf R\pi_{X,*}\mathbf R\scr Hom_{\mathfrak X^{\circ}|_{\mathsf M}}(\scr O_{\mcal Z},\scr O_{\mcal Z})[2],\\ 
&B_2:=\mathbf Rp_*\mathbf R\scr Hom_{\mathfrak S^{\circ}|_{\mathsf M}}(\scr H,\scr H),\quad B_{2,N}:=\mathbf Rp_*\mathbf R\scr Hom_{\mathfrak S^{\circ}|_{\mathsf M}}(\scr H,\scr H\otimes\scr N).
\end{align*}
Then those two spectral constructions induce distinguished triangles
\[
A^{\vee}[-2]\to C_F\to A[2]\to,\quad A\to B_2\to B_{2,N}\to,
\]
where the first one is induced by spectral map $\vartheta:\scr G\to\scr G\otimes\omega_{\mathfrak Y^{\circ}|_{\mathsf M}/\mathsf M}$.
Write coordinates $z$ for $\bb A^1$ and consider the action as $z\vartheta$. Let $\scr O_{\mcal Z,\bb A^1}$ be the result sheaf over $\bb A^1\times\mathfrak X^{\circ}|_{\mathsf M}$, then we have $(\mathrm{id}\times\pi_{XY})_*\scr O_{\mcal Z,\bb A^1}=\mathrm{pr}_{\mathfrak Y^{\circ}|_{\mathsf M}}^*\scr G$ and $(\mathrm{id}\times\pi_{X})_*\scr O_{\mcal Z,\bb A^1}=\mathrm{pr}_{\mathsf M}^*\scr O^{[n]}$ and $\pi_{XY,*}\scr O_{\mcal Z,z}=\scr G$ such that $\scr O_{\mcal Z,1}=\scr O_{\mcal Z}$ and $\scr O_{\mcal Z,0}=i_{0,*}\scr G$.
Consider the quadratic perfect complex over $\bb A^1$-family:
\[
\mathbf R(\mathrm{id}\times\pi_X)_*\mathbf R\scr Hom_{\bb A^1\times\mathfrak X^{\circ}|_{\mathsf M}}(\scr O_{\mcal Z,\bb A^1},\scr O_{\mcal Z,\bb A^1})[2],
\]
then over $z=1$ it recovers $C_F$ while over $z=0$ it recovers
\begin{align*}
C_{F_0}\cong&\mathbf R\pi_{Y,*}\mathbf R\scr Hom_{\mathfrak Y^{\circ}|_{\mathsf M}}(\scr G,\scr G\otimes\omega_{\mathfrak Y^{\circ}|_{\mathsf M}/\mathsf M})[1]\\
&\oplus\mathbf R\pi_{Y,*}\mathbf R\scr Hom_{\mathfrak Y^{\circ}|_{\mathsf M}}(\scr G,\scr G)[2]\cong A^{\vee}[-2]\oplus A[2]
\end{align*}
by taking canonical Koszul resolution of $i_{0,*}\scr G$.
By the claim we have proved before, this induce the isomorphism
\[
\Spin_{\mathsf M}(C_{F})\cong\Spin_{\mathsf M}(C_{F_0})\cong\sqrt{(\det A)^{-1}/\mathsf M},
\]
which equivalence at $0$ extends uniquely up to unique isomorphism relative to $0$, since we have $H^j_{\text{ét}}(\mathsf M,\mu_2)\cong H^j_{\text{ét}}(\mathsf M\times\bb A^1,\mu_2)$ canonically for $j=0,1,2$.
By Lemma \ref{lem:points-det-equivalent}, we have $\det A\cong\scr O_{\mathsf M}$. Hence this specifies a spin structure on $C_F$.

Now we consider $C_I$. Consider the universal section $s:\scr O_{\mathfrak X^{\circ}|_{\mathsf M}}\to\scr O_{\mcal Z}$ and consider the action of $z\in\bb A^1$ as
\[
I_{\mcal Z,z}=\mathrm{cone}(zs)[-1].
\]
Then $I_{\mcal Z,1}\cong\scr I_{\mcal Z}$ and $I_{\mcal Z,0}\cong\scr O\oplus\scr O_{\mcal Z}[-1]$. By the similar reason, we have canonical isomorphism 
\[
\Spin_{\mathsf M}(C_I)\cong\Spin_{\mathsf M}(C_{I,0}),
\]
where $C_{I,0}=\mathbf R\pi_{X,*}\mathbf R\scr Hom(I_{\mcal Z,0},I_{\mcal Z,0})_0[2]$. Now we identify the trace-free part of $\mathbf R\pi_{X,*}\mathbf R\scr Hom(I_{\mcal Z,0},I_{\mcal Z,0})[2]$.

Consider the canonical unit morphism as $u:\scr O\to D_F:=\mathbf R\scr Hom(\scr O_{\mcal Z},\scr O_{\mcal Z})$ with corresponding trace $\mathrm{tr}:D_F\to\scr O$. 
Write element as $\begin{pmatrix}
    a&*\\ *&d
\end{pmatrix}$, then the trace map given by $\begin{pmatrix}
    a&*\\ *&d
\end{pmatrix}\mapsto a+\mathrm{tr}[-1](d[-1])=a-\mathrm{tr} d$. Therefore the trace-free part is the one satisfies $a=\mathrm{tr} d$
and the pairing on it given by $(\mathrm{tr} d)(\mathrm{tr} d')-\mathrm{tr}(dd')$. Let $N:=u\circ\mathrm{tr}$, then $N^2=0$ since $\mathrm{tr}\circ u=\rank\scr O_{\mcal Z}\cdot\mathrm{id}_{\scr O}=0$. The transformation $d\mapsto (1-N/2)d$ gives 
\[-\mathrm{tr}((1-N/2)d,(1-N/2)d')=(\mathrm{tr} d)(\mathrm{tr} d')-\mathrm{tr}(dd').\]
This proves \[
C_{I,0}\cong(C_F,-q_F)\bot(\scr O^{[n]}[1]\oplus(\scr O^{[n]})^{\vee}[-1]).
\]
For orientations, by \cite[Eqn.~(4.4)]{CZZ}, then orientation induced by 
\[
\det(C_{I,0}[-1])\cong\det\scr O^{[n]}\otimes\det C_F[-1]\otimes\left(\det\scr O^{[n]}\right)^{-1}.
\]
After shifting, by \cite[Eqn.~(4)]{Kuh} the induced orientation agrees with those of $C_F$ and $(\scr O^{[n]}[1]\oplus(\scr O^{[n]})^{\vee}[-1])$.
Note that trace-free correction $1-N/2$ will not affect the orientation since $N$ is nilpotent.

This proves 
\[
\Spin_{\mathsf M}(C_I)\cong\sqrt{(\det(\scr O^{[n]}[1]))/\mathsf M}\cong\sqrt{(\det\scr O^{[n]})/\mathsf M}.
\]
Finally, applying them on $[\mathsf M/\TT]$ proves the equivariance.
\end{proof}

\begin{lem}\label{lem:points-det-equivalent}
Let $p:\mathfrak K\to\mathsf M$ be a smooth separated family of positive relative dimension with an $\mathsf M$-flat coherent sheaf $\scr H$ with support finite over $\mathsf M$. Let $\scr N$ be a line bundle over $\mathfrak K$. Then there is a canonical isomorphism
\[
\det\mathbf Rp_*\mathbf R\scr Hom(\scr H,\scr H\otimes\scr N)\cong\det\mathbf Rp_*\mathbf R\scr Hom(\scr H,\scr H).
\]
\end{lem}
\begin{proof}
Locally on $\mathsf M$, since support is finite over $\mathsf M$, we can choose the local trivialization $t:\scr N|_{\supp\scr H}\cong\scr O_{\supp\scr H}$. Let $P^\bullet$ be a finite locally free resolution near $\supp\scr H$, hence $P^j|_{\supp\scr H}\cong\scr O_{\supp\scr H}^{\oplus r_j}$.
Using finite support and positive relative dimension, we have
\[
 \sum_j(-1)^jr_j=\rank\scr H=0.
\]
The trivialization $t$ induces
\[
 \delta_t:
 \det\mathbf Rp_*\mathbf R\scr Hom(\scr H,\scr H\otimes\scr N)\cong
 \det\mathbf Rp_*\mathbf R\scr Hom(\scr H,\scr H).
\]
If $t'=at$, with $a\in\Gamma(\supp\scr H,\scr O_{\supp\scr H}^{\times})$, then
\[
 \begin{aligned}
 \delta_{t'}\delta_t^{-1}
 &=\det\!\left(\times a\circlearrowright
       \mathbf Rp_*\mathbf R\scr Hom(\scr H,\scr H)\right)=\prod_j
   \det\!\left(\times a\circlearrowright
       p_*(P^{j\vee}\otimes \scr H)\right)^{(-1)^j}\\
 &=\det(\times a\circlearrowright p_*\scr H)^{\sum_j(-1)^jr_j}
 =1.
 \end{aligned}
\]
Thus the maps $\delta_t$ glue independently of $t$ and commute
with base change.
\end{proof}

\subsection{Untwisted pre-virtual pullback map}
Before we define our untwisted pre-virtual pullback map, we prove a lemma first.
\begin{lem}\label{lem:regular-imm-sp}
Let $i:B'\subset B$ be a regular embedding with cartesian diagram
\[\begin{tikzcd}
	{\mathsf M':=\mathsf M\times_{B}B'} & {B'} \\
	{\mathsf M} & B
	\arrow["{f'}", from=1-1, to=1-2]
	\arrow[hook, from=1-1, to=2-1]
	\arrow["\square"{description}, draw=none, from=1-1, to=2-2]
	\arrow["i"', hook, from=1-2, to=2-2]
	\arrow["f", from=2-1, to=2-2]
\end{tikzcd}\]
Let $a:\mathfrak C_{f'}\hookrightarrow\mathfrak C_f\times_BB'$ be the natural closed immersion, then we have 
\[
i^!\circ\SP_f=a_*\circ\SP_{f'}\circ i^!:K_0^{\TT}(B)\to K_0^{\TT}(\mathfrak C_f\times_BB'),
\]
where $\SP_f$ denote the specialization map constructed in \cite{Qu18}.
\end{lem}
\begin{proof}
Let $\mathfrak D_f$ be the intrinsic deformation space and let $\mathfrak D':=\mathfrak D_f\times_BB'$, then $\mathfrak D_f|_0=\mathfrak C_f$, $\mathfrak D_f|_{\bb G_m}=B\times\bb G_m$ and we also have a natural closed immersion $\kappa:\mathfrak D_{f'}\hookrightarrow\mathfrak D'$ such that $\kappa|_0=a$ and $\kappa|_{\bb G_m}$ is an isomorphism. 

For any $\beta\in K_0^{\TT}(B)$, by equivariant localization sequence we can find extensions $\widetilde{\beta}\in K_0^{\TT}(\mathfrak D_f)$ of $\beta$ and $\widetilde{\gamma}\in K_0^{\TT}(\mathfrak D_{f'})$ of $i^!\beta$. By definition, we have $(i^!\widetilde{\beta})|_{\bb G_m}=(\kappa_*\widetilde{\gamma})|_{\bb G_m}$, using localization sequence, there exists $\delta\in K_0^{\TT}(\mathfrak D'|_0)$ such that 
\[
i^!\widetilde{\beta}-\kappa_*\widetilde{\gamma}=j_*\delta,
\]
where $j:\mathfrak D'|_0\subset\mathfrak D'$. As $j^!j_*\delta=[\delta\xrightarrow{0}\delta]=0$ and we denote $j_f:\mathfrak C_f\subset\mathfrak D_f$ and $j_{f'}:\mathfrak C_{f'}\subset\mathfrak D_{f'}$, we have
\begin{align*}
i^!\SP_f(\beta)&=i^!j_f^!\widetilde{\beta}=j^!i^!\widetilde{\beta}\\
    &=j^!\kappa_*\widetilde{\gamma}+j^!j_*\delta=a_*j_{f'}^!\widetilde{\gamma}=a_*\SP_{f'}(i^!\beta).
\end{align*}
This proves the claim.
\end{proof}

Now we begin to define the untwisted pre-virtual pullback map. By Lemma \ref{lem:global-quotient-resolution}, we have a symmetric resolution $C_I\cong[V\to E\cong E^{\vee}\to V^{\vee}]$.
Fix \[
g:\mcal G:=\Spin_{\mathsf M}(C_I)\cong\sqrt{(\det\scr O^{[n]})/\mathsf M}\to\mathsf M
\]
by Proposition \ref{prp:spin=root-stack-I}, the universal spin structure induces a universal spinor module $\mcal S$ for $g^*E$ and the universal root structure induce $\mcal R$ of $\det\scr O^{[n]}$. Consider the volume form as $\omega_E:=(\sqrt{-1})^{1/2\rank E}o_E^{\text{OT}}(1)\in\Gamma(\mathsf M,\mathrm{Cl}(E))$\footnote{Here we always using the convention of Oh-Thomas's orientation. To compare with Kuhn's convention, we add $(\sqrt{-1})^{1/2\rank E}$ here.} which defines the eigen subbundles $\mcal S_{\pm}$.
Now over the $\mu_2$-gerbe, it acts by $-1$ on both $\mcal S$ and $\mcal R$, hence $\mcal S\otimes\mcal R^{-1}$ descends on $\mathsf M$:
\[
\mcal S_0:=g_*(\mcal S\otimes\mcal R^{-1}),\quad g^*\mcal S_0\cong\mcal S\otimes\mcal R^{-1}.
\]
Consider 
\[\begin{tikzcd}
	{C_f} & E \\
	{\mathfrak C_f} & {[E/V],}
	\arrow[hook, from=1-1, to=1-2]
	\arrow["p"', from=1-1, to=2-1]
	\arrow["\square"{description}, draw=none, from=1-1, to=2-2]
	\arrow[from=1-2, to=2-2]
	\arrow[hook, from=2-1, to=2-2]
\end{tikzcd}\]
then by isotropy condition, we have $q_E|_{C_f}=0$; see also \cite[Lem.~1.11]{park21}.

Let $\tau\in\Gamma(C_f,E|_{C_f})$ be the tautological section, we consider the $2$-periodic complex
\[
\mcal K_f:=\left[\begin{tikzcd}
	{\mcal S_{0,+}|_{C_f}} & {\mcal S_{0,-}|_{C_f}}
	\arrow["{c(\tau)}", bend left = 15, from=1-1, to=1-2]
	\arrow["{c(\tau)}", bend left = 15, from=1-2, to=1-1]
\end{tikzcd}\right],
\]
where $c$ denotes Clifford multiplication satisfies $c(\tau)^2=q_E(\tau)=0$.
Note also that $\mcal K_f$ is locally contractible off zero-section $\mathsf M$\footnote{Indeed, we choose a smooth chart of $C_f\backslash\mathsf M$ and write $B_E(v,w):=q_E(v+w)-q_E(v)-q_E(w)$. Now $\tau$ is nowhere zero. Since it is nondegenerate, there exists a section $v$ of $E|_{C_f}$ with $B_E(\tau,v)=1$. The Clifford relation yields
\[
c(\tau)c(v)+c(v)c(\tau)=B_E(\tau,v)\operatorname{id}_{\mcal S_0}
 =\operatorname{id}_{\mcal S_0}.
\]
Thus $c(v)$ is a contracting homotopy and $\mcal K_f$
is locally contractible off the zero section $\mathsf M$.}. Hence we will consider the map defined in \cite{OS22}:
\[
\mathsf h_{\mathsf M}^{C_f}(\mcal K_f):K_0^{\TT}(C_f)\to K_0^{\TT}(\mathsf M)
\]
defined by $[\scr F]\mapsto[\scr H^0(\mcal K_f\otimes\Upsilon(\scr F))]-[\scr H^1(\mcal K_f\otimes\Upsilon(\scr F))]$ for the $2$-periodic $\Upsilon(\scr F)$ and its linear extension.

\begin{defi}\label{def:untwisted-pre-virtual-pullback}
The \textit{untwisted pre-virtual pullback} $\Psi_f$ of $f:\mathsf M\to B$ is defined by 
\[
\Psi_f:K_0^{\TT}(B)\xrightarrow{\SP_f}K_0^{\TT}(\mathfrak C_f)\xrightarrow{p^*}K_0^{\TT}(C_f)\xrightarrow{h_{\mathsf M}^{C_f}(\mcal K_f)}K_0^{\TT}(\mathsf M).
\]
\end{defi}

\begin{nota}
In Kuhn's original work \cite{Kuh}, they consider $\widetilde{C}_f:=C_f\times_{\mathsf M}\mcal G$ and $\widetilde{\mcal K}_f:=(\mcal S|_{\widetilde{C}_f},c(\tau))$ and define 
\[
\scr H:=[\scr H^0(\widetilde{\mcal K}_f)]-[\scr H^1(\widetilde{\mcal K}_f)]\in K_0^{\TT}(\mcal G).
\]
By definition, in our case we have $\Psi_f[\scr O_B]=g_*(\scr H\otimes\mcal R^{-1})$.
\end{nota}

\begin{prop}
In our case, the definition of $\Psi_f$ is independent of the choice of symmetric resolutions.
\end{prop}
\begin{proof}
Note that the proof is just modify the proofs in \cite[\S5.3-\S5.4]{Kuh}. The only difference is that we will consider the one with coefficients of coherent sheaves as in \cite[Rmk~5.12]{Kuh}. Hence in the final paragraph of the proof of \cite[Prop.~5.16]{Kuh}, while they use $\operatorname{Kos}_{A[x_1,...,x_r]}(x_1,...,x_r)\cong A$ for $\spec A$ locally, we can modify it as $
\operatorname{Kos}_{A[x_1,...,x_r]}(x_1,...,x_r)
\otimes_{A[x_1,...,x_r]}N[x_1,...,x_r]\cong N$ for any $A$-module $N$; see also \cite[\href{https://stacks.math.columbia.edu/tag/062F}{Tag~062F}]{SP26}.
\end{proof}

Now we begin to prove some useful and important properties of $\Psi_f$.

\begin{prop}\label{prp-Psi-bivariance}
$\Psi_f$ is a bivariant operator. More precisely, for cartesian diagram
\[\begin{tikzcd}
	{\mathsf M'} & {\mathsf M} \\
	{B'} & B
	\arrow["{b_{\mathsf M}}", from=1-1, to=1-2]
	\arrow["{f'}"', from=1-1, to=2-1]
	\arrow["\square"{description}, draw=none, from=1-1, to=2-2]
	\arrow["f"', from=1-2, to=2-2]
	\arrow["b", from=2-1, to=2-2]
\end{tikzcd}\]
we have the following properties.
\begin{enumerate}
    \item If $b$ is proper and representable, then $b_{\mathsf M,*}\circ\Psi_{f'}=\Psi_f\circ b_*$.
    \item If $b$ is flat, then $b_{\mathsf M}^*\circ\Psi_f=\Psi_{f'}\circ b^*$.
    \item If $b$ is a regular embedding, then $b_{\mathsf M}^!\circ\Psi_f=\Psi_{f'}\circ b^!$.
    \item For two $f_i:\mathsf M_i\to B_i$ for $i=1,2$, we have 
    \[
    \Psi_{f_1\times f_2}(\beta_1\boxtimes\beta_2)=\Psi_{f_1}(\beta_1)\boxtimes\Psi_{f_2}(\beta_2),
    \]
    for any $\beta_i\in K_0^{\TT}(B_i)$.
\end{enumerate}
\end{prop}
\begin{proof}
Here we let 
\[\begin{tikzcd}
	{C_{f'}} & {C_f\times_ BB'} & {C_f} \\
	{\mathfrak C_{f'}} & {\mathfrak C_f\times_ BB'} & {\mathfrak C_f}
	\arrow["{a_b}", hook, from=1-1, to=1-2]
	\arrow["{p'}", from=1-1, to=2-1]
	\arrow["\square"{description}, draw=none, from=1-1, to=2-2]
	\arrow["{b_C}", from=1-2, to=1-3]
	\arrow[from=1-2, to=2-2]
	\arrow["\square"{description}, draw=none, from=1-2, to=2-3]
	\arrow["p", from=1-3, to=2-3]
	\arrow["a", hook, from=2-1, to=2-2]
	\arrow["{b_{\mathfrak C}}", from=2-2, to=2-3]
\end{tikzcd}\]
and $\mcal K':=b_C^*\mcal K_f$.
Now we have $\mcal K_{f'}=a_b^*\mcal K'$. Write $c_b:=b_C\circ a_b$.

For (1), in this case, the morphism $c_b$ is proper and representable. Then we have 
\begin{align*}
    b_{\mathsf M,*}\Psi_{f'}(\beta')&=b_{\mathsf M,*}\mathsf h_{\mathsf M'}^{C_{f'}}(\mcal K_{f'})((p')^*\SP_{f'}(\beta'))=\mathsf h_{\mathsf M}^{C_{f}}(\mcal K_{f})(c_{b,*}(p')^*\SP_{f'}(\beta'))\\
    &=\mathsf h_{\mathsf M}^{C_{f}}(\mcal K_{f})(p^*(b_{\mathfrak C}\circ a)_*\SP_{f'}(\beta'))=\mathsf h_{\mathsf M}^{C_{f}}(\mcal K_{f})(p^*\SP_{f}(b_*\beta'))=\Psi_f(b_*\beta').
\end{align*}
Here the second equality follows from \cite[Lem.~2.20]{OS22}, the third follows from flat base-change and the fourth one follows from \cite[Prop.~2.1(1)]{Qu18}.

For (2), then both $a,a_b$ are isomorphisms by \cite[Prop.~1.2]{Qu18}. Then the result follows from \cite[Prop.~2.1(2)]{Qu18} and the fact that Clifford complex and cohomology sheaves commute with flat pullback.

For (3), consider $[\scr F]$ first and write $r>0$ large enough. Define $D^{\bullet}:=(\mcal K_f\otimes\scr F)\otimes^{\mathbf L}_{\scr O_B}\scr O_{B'}$ and take finite locally free resolution $P^{\bullet}$ of $\scr O_{B'}$ as $\scr O_B$-module. Then we have two spectral sequences
\begin{align*}
&{}_{\mathrm{I}}E_2^{-j,\bar{i}}:=\scr Tor_j^{\scr O_B}(\scr H^{\bar{i}}(\mcal K_f\otimes\scr F),\scr O_{B'})\Rightarrow\scr H^{\overline{i-j}}(D^{\bullet}),\\
&{}_{\mathrm{II}}E_2^{-j,\bar{i}}:=\scr H^{\bar{i}}(\mcal K'\otimes\scr Tor_j^{\scr O_B}(\scr F,\scr O_{B'}))\Rightarrow\scr H^{\overline{i-j}}(D^{\bullet}),
\end{align*}
where $\bar{i}:=i\pmod2$. Here ${}_{\mathrm I}E_2^{-j,\bar i}$ follows from the first spectral sequence in \cite[\href{https://stacks.math.columbia.edu/tag/061Z}{Tag~061Z}]{SP26} and ${}_{\mathrm{II}}E_2^{-j,\bar i}$ follows from the second page of the second spectral sequence in \cite[\href{https://stacks.math.columbia.edu/tag/061Z}{Tag~061Z}]{SP26}.
Both of them are $\TT$-equivariant.
Since their filtrations on each total cohomology sheaf are finite, we have
\begin{align*}
    b_{\mathsf M}^!\mathsf h_{\mathsf M}^{C_f}(\mcal K_f)[\scr F]&=\sum_{j=0}^r\sum_{i=0}^1(-1)^{i+j}[{}_{\mathrm{I}}E_2^{-j,\bar i}]=[\scr H^{\bar0}(D^{\bullet})]-[\scr H^{\bar1}(D^{\bullet})]\\
    &=\sum_{j=0}^r\sum_{i=0}^1(-1)^{i+j}[{}_{\mathrm{II}}E_2^{-j,\bar i}]=\mathsf h_{\mathsf M'}^{C_f\times_BB'}(\mcal K')(b_C^![\scr F]).
\end{align*}
Extending this linearly, we get $b_{\mathsf M}^!\mathsf h_{\mathsf M}^{C_f}(\mcal K_f)(\alpha)=\mathsf h_{\mathsf M'}^{C_f\times_BB'}(\mcal K')(b_C^!\alpha)$. Moreover, projection formula induce $\mathsf h_{\mathsf M'}^{C_f\times_BB'}(\mcal K')\circ a_{b,*}=\mathsf h_{\mathsf M'}^{C_{f'}}(\mcal K_{f'})$. Then we have
\begin{align*}
    b_{\mathsf M}^!\Psi_f(\beta)&=\mathsf h_{\mathsf M'}^{C_f\times_BB'}(\mcal K')(b_C^!p^*\SP_f\beta)=\mathsf h_{\mathsf M'}^{C_f\times_BB'}(\mcal K')(a_{b,*}(p')^*\SP_{f'}b^!\beta)\\
    &=\mathsf h_{\mathsf M'}^{C_{f'}}(\mcal K_{f'})((p')^*\SP_{f'}b^!\beta)=\Psi_{f'}(b^!\beta),
\end{align*}
here the second equality follows from Lemma \ref{lem:regular-imm-sp}.

For (4), in this case, the clifford, spinor and root constructions are all compatible with exterior tensor products; see also \cite[Def.~2.17-Cor.~2.20]{KR25}.
By \cite[Lem.~2.17]{OS22}, let $\alpha_i:=p_i^*\operatorname{sp}_{f_i}(\beta_i)$, we have
\begin{align*}
    \mathsf h_{\mathsf M_1\times\mathsf M_2}^{C_{f_1}\times C_{f_2}}(\mcal K_{f_1}\boxtimes_{2\text{-per}}\mcal K_{f_2})(\alpha_1\boxtimes\alpha_2)&=\mathsf h_{\mathsf M_1\times\mathsf M_2}^{\mathsf M_1\times C_{f_2}}(\mcal K_{f_2}|_{\mathsf M_1\times C_{f_2}})(\mathsf h_{\mathsf M_1\times C_{f_2}}^{C_{f_1}\times C_{f_2}}(\mcal K_{f_1}|_{C_{f_1}\times C_{f_2}})(\alpha_1\boxtimes\alpha_2))\\
    &=\mathsf h_{\mathsf M_1\times\mathsf M_2}^{\mathsf M_1\times C_{f_2}}(\mcal K_{f_2}|_{\mathsf M_1\times C_{f_2}})(\mathsf h_{\mathsf M_1}^{C_{f_1}}(\mcal K_{f_1})(\alpha_1)\boxtimes\alpha_2)\\
    &=\mathsf h_{\mathsf M_1}^{C_{f_1}}(\mcal K_{f_1})(\alpha_1)\boxtimes\mathsf h_{\mathsf M_2}^{C_{f_2}}(\mcal K_{f_2})(\alpha_2)\in K_0^{\TT}(\mathsf M_1\times\mathsf M_2).
\end{align*}
The specialization maps are compatible with exterior tensor product automatically. Then we result follows.
\end{proof}

Finally, we will give a comparison of $\Psi_f$ and $\sqrt{\widehat{f^!}}:K_0^{\TT}(B)_{\loc}\to K_0^{\TT}(\mathsf M)_{\loc}$ defined in \cite{park21} if $\mathsf M$ is a quasi-projective scheme.

\begin{prop}\label{prop red to sch}
Let $\mathsf M$ be a quasi-projective scheme, then we have 
\[
\left(\sqrt{\det\scr O^{[n]}}\right)\star\Psi_f=\sqrt{\widehat{f^!}}:K_0^{\TT}(B)_{\loc}\to K_0^{\TT}(\mathsf M)_{\loc},
\]
where $\star$ is defined in \cite[\S7]{OT} and $\sqrt{\widehat{f^!}}$ is the square-root virtual pullback defined in \cite[Appendix~B]{park21}. When $B=\mathrm{pt}$, this recovers $\widehat{\scr O}^{\vir}_{\mathsf M,\mathrm{OT}}$ defined in \cite{OT}.
\end{prop}
\begin{proof}
Pick an equivariant symmetric resolution $[V\to E\cong E^{\vee}\to V^{\vee}]$. Consider
\[
\mathsf{Split}_{\Lambda_{\rho}}\xrightarrow{a}\mathsf{IsoFlag_M}\xrightarrow{\rho}\mathsf M,
\]
where $\mathsf{IsoFlag_M}$ is the isotropic flag bundle considered in \cite[\S3]{OT} and $\mathsf{Split}_{\Lambda_{\rho}}$ is an affine bundle over $\mathsf{IsoFlag_M}$ parametrizing the splitting of the canonical maximal isotropic subbundle $\Lambda_{\rho}$ of $\rho^*E$; see \cite[\S5.2]{CTZ} as a Jouanolou-type trick. Note that $\mathbf R\rho_*\scr O=\scr O$ and hence $\rho_*\rho^*=\mathrm{id}$. As $a$ is an affine bundle, then 
\[
a^*\rho^*:K_0^{\TT}(\mathsf M)_{\loc}\to K_0^{\TT}(\mathsf{Split}_{\Lambda_{\rho}})_{\loc}
\]
is injective. Hence without loss of generality, we assume there is a splitting $E\cong\Lambda\oplus\Lambda^{\vee}$ of positive isotropy subbundle $\Lambda$ with induced quadratic form.

Write $g:\mcal G:=\Spin_{\mathsf M}(C_I)\cong\mathsf M\left(\sqrt{\det\scr O^{[n]}}\right)$ with universal spinor bundle $\mcal S$ and the descended bundle $\mcal S_0$, then by definition we have 
\[
\mcal S_0\otimes_{\mathrm{Cl}(E)}\mcal S_0\cong\det(V^{\vee})\otimes(\det\scr O^{[n]})^{-1}.
\]
Consider line bundle $\scr A:=\scr Hom_{\mathrm{Cl}(E)}\left(\bigwedge^{\bullet}\Lambda^{\vee},\mcal S_0\right)$ with induced evaluation isomorphism $\bigwedge^{\bullet}\Lambda^{\vee}\otimes\scr A\cong\mcal S_0$,
we have 
\begin{equation}\label{eqn:AtensorA}
\scr A\otimes\scr A\cong\det(V^{\vee})\otimes(\det\scr O^{[n]})^{-1}\otimes\det\Lambda.
\end{equation}
Let $\tau=(\tau_{\Lambda},\tau_{\Lambda^{\vee}})\in\Gamma(C_f,E|_{C_f})$ be the tautological section, then via evaluation isomorphism, the Clifford action on $\mcal S_0|_{C_f}$ given by $c(\tau)=(\tau_{\Lambda^{\vee}}\wedge(-)+\iota_{\tau_{\Lambda}})\otimes\mathrm{id}_{\scr A|_{C_f}}$ under evaluation map. Define $\Kos_{\Lambda}$ be the Koszul $2$-periodic complex induced by $\bigwedge^{\bullet}\Lambda^{\vee}$ and $\tau_{\Lambda^{\vee}}\wedge(-)+\iota_{\tau_{\Lambda}}$, we have
\[
\mcal K_f\cong\Kos_{\Lambda}\otimes\scr A|_{C_f}.
\]
Therefore, the projection formula gives
\begin{equation}\label{eqn:hM-comparison}
    \mathsf h_{\mathsf M}^{C_f}(\mcal K_f)=[\scr A]\otimes \mathsf h_{\mathsf M}^{C_f}(\Kos_{\Lambda}):K_0^{\TT}(C_f)\to K_0^{\TT}(\mathsf M).
\end{equation}

Now we claim that we have
\begin{equation}\label{eqn:OT-comparison-hM}
    \sqrt{0_{E}^!}(\alpha)=\sqrt{\det\Lambda}\star\mathsf h_{\mathsf M}^{C_f}(\Kos_{\Lambda})(\alpha).
\end{equation}
Indeed, by the proof of \cite[Prop.~5.6,(5.8)]{CTZ}, we have 
\[
 \mathfrak c_d(\Lambda^\vee|_{C_f},\tau)(\alpha)
 =(-1)^{\rank\Lambda}[\det\Lambda]\otimes \mathsf h_M^{C_f}(\Kos_\Lambda)(\alpha).
\]
Therefore, we have 
\[
\sqrt{0_{E}^!}(\alpha)=(-1)^{\rank\Lambda}\sqrt{\det\Lambda^{\vee}}\star\mathfrak c_d(\Lambda^\vee|_{C_f},\tau)(\alpha)=\sqrt{\det\Lambda}\star\mathsf h_M^{C_f}(\Kos_\Lambda)(\alpha).
\]
This proves the claim.

Finally, using Eqn. \eqref{eqn:AtensorA}, Eqn. \eqref{eqn:hM-comparison}, and Eqn. \eqref{eqn:OT-comparison-hM}, we have
\begin{align*}
    \left(\sqrt{\det\scr O^{[n]}}\right)\star\Psi_f(\beta)&=\left(\sqrt{\det\scr O^{[n]}}\right)\star\left([\scr A]\otimes \mathsf h_{\mathsf M}^{C_f}(\Kos_{\Lambda})(p^*\SP_f\beta)\right)\\
    &=\left(\sqrt{\det V^{\vee}\otimes\det\Lambda}\right)\star\left(\mathsf h_{\mathsf M}^{C_f}(\Kos_{\Lambda})(p^*\SP_f\beta)\right)\\
    &=\left(\sqrt{\det V^{\vee}}\right)\star\sqrt{0_E^!}(p^*\SP_f\beta)=\sqrt{\widehat{f^!}}(\beta).
\end{align*}
This proves the result.
\end{proof}

\begin{nota}[A description via derived algebraic geometry]
Consider again
\[
\mathfrak X^{\circ}=\Tot_{\mathfrak Y^{\circ}}(\omega_{\mathfrak Y^{\circ}/B})\xrightarrow{\pi_{XY}}\mathfrak Y^{\circ}\xrightarrow{\pi_Y}B.
\]
Consider $\mathsf S_Y:=\mathsf{dCoh}_n(\mathfrak Y^{\circ}/B)$ be the derived stack of zero-dimensional coherent sheaves of $\chi=n$.

Let $\bb G$ be the universal sheaf on $\mathfrak Y^{\circ}\times_B\mathsf S_Y\xrightarrow{p}\mathsf S_Y$ and consider $\mathsf P:=\Tot_{\mathsf S_Y}(\mathbf Rp_*\bb G)\xrightarrow{\rho}\mathsf S_Y$ as considered in \cite[Rmk~3.8]{park21}. Consider homotopical pullback diagram
\[\begin{tikzcd}
	{\mathsf P^{\mathrm{taut}}\cong\mathbf{Spec}\mathrm{Sym}((\rho^*\mathbf R p_*\bb G)^{\vee}[1])} & {\mathsf P} \\
	{\mathsf P} & {\Tot_{\mathsf P}(\rho^*\mathbf R p_*\bb G).}
	\arrow[from=1-1, to=1-2]
	\arrow[from=1-1, to=2-1]
	\arrow["\square"{description}, draw=none, from=1-1, to=2-2]
	\arrow["0"', from=1-2, to=2-2]
	\arrow["0", from=2-1, to=2-2]
\end{tikzcd}\]
Then we consider $\mathsf {dM}^{\mathrm{taut}}:=\TT^*[-2](\mathsf P^{\mathrm{taut}}/B)$ and an open immersion $\mathsf M\subset(\mathsf {dM}^{\mathrm{taut}})_{\text{cl}}$ corresponding to the spectral surjective pair with Li-Wu stability, which induce a unique open derived substack 
\[
\mathsf {dM}\subset\mathsf {dM}^{\mathrm{taut}}
\]
such that $(\mathsf {dM})_{\text{cl}}\cong\mathsf M$ with $\bb L_{\mathsf {dM}/B}|_{\mathsf M}[-1]\cong C_I\oplus(\scr O^{[n]})^{\vee}\oplus\scr O^{[n]}$. In our case, it has a spin structure.
\end{nota}

\subsection{Twisted tautological virtual pullback}
In the previous section, we generalized $\widehat{\scr O}^{\vir}_{\mathsf M}\otimes\frac{1}{\sqrt{\det \scr O^{[n]}}}$ to our relative case in the situation with two spectral constructions. Now we will generalize this to general tautological insertions.

Let $\scr L$ be the $\TT$-equivariant line bundle from original space. Write $p_{\mcal Z}:\mcal Z\to\mathsf M$ be the universal subscheme and consider the norm defined as in \cite[\href{https://stacks.math.columbia.edu/tag/0BCX}{Tag 0BCX}]{SP26}:
\[
\mcal N:=\mathrm{Norm}_{\mcal Z/\mathsf M}(\scr L|_{\mcal Z})=\det(\scr L^{[n]})\otimes\det(\scr O^{[n]})^{-1}.
\]
The general tautological insertion needs a square root of $\mcal N$ in the localized equivariant $K_0$-groups. We obtain this by descending $\mcal N$ to the coarse moduli space. First we know that by \cite{KM}, $\mathsf M$ has a coarse moduli space $c:\mathsf M\to\overline{\mathsf M}$. Consider again
\[\begin{tikzcd}
	{\mathsf F:=\mathsf M\times_{\overline{\mathsf M}}\overline{\mathsf M}^{\TT}} & {\overline{\mathsf M}^{\TT}} \\
	{\mathsf M} & {\overline{\mathsf M},}
	\arrow["{c_F}", from=1-1, to=1-2]
	\arrow["i", hook, from=1-1, to=2-1]
	\arrow["\square"{description}, draw=none, from=1-1, to=2-2]
	\arrow[hook, from=1-2, to=2-2]
	\arrow["c", from=2-1, to=2-2]
\end{tikzcd}\]
using Lemma \ref{lem:DM-stack-K-group-fixed-iso}, we have isomorphism $i_*:K_0^{\TT}(\mathsf F)_{\loc}\cong K_0^{\TT}(\mathsf M)_{\loc}$.

\begin{lem}\label{lem-coarse-descent-norm}
The stabilizers act trivially on $\mcal N$, so there exists a unique equivariant line bundle $\overline{\mcal N}$ on $\overline{\mathsf M}$ such that $\mcal N\cong c^*\overline{\mcal N}$. Therefore we can define a bivariant operator
\begin{align*}
    \mcal N^{-1/2}\star:&K_0^{\TT}(\mathsf M)_{\loc}\to K_0^{\TT}(\mathsf M)_{\loc}\\
    &\alpha\mapsto i_*\left(c_F^*\left(\overline{\mcal N}|_{\overline{\mathsf M}^{\TT}}^{-1/2}\right)\otimes i_*^{-1}\alpha\right),
\end{align*}
which is compatible with exterior tensor products such that $(\mcal N^{-1/2}\star)^2\alpha=[\mcal N^{-1}]\otimes\alpha$.
\end{lem}
\begin{proof}
By \cite[Ex.~8.1,~Thm.~10.3]{Alp13}, we just need to prove that for any geometric point $x\in\mathsf M$, the stabilizer $\mathrm{Aut}(x)$ acts trivially on $\mcal N$.

Indeed, assume that $x$ represents the subscheme $\mcal Z_x\subset X[k]$ or $X_t[k]$ or $\Delta[k]$ in these different cases.
Write $U= X$ or $X_t$ or $D$ if $\Delta=\bb P_D(\scr O_D\oplus\scr N)$, then we have composition of $\mcal Z_x$ and projections $r:\mcal Z_x\to U$. Then for any $g\in \mathrm{Aut}(x)$, we have $r\circ g=r$.

Write $\mcal Z_x=\bigsqcup \mcal Z_{x,i}$ such that $|r(\mcal Z_{x,i})|=\{y_i\}$ for different single points, and choose the local generator $e_i$ of $\scr L$ near $y_i$, then $g^*r^*e_i=(r\circ g)^*e_i=r^*e_i$ and
\[
\Phi_i:H^0(\mcal Z_{x,i},\scr O)\cong H^0(\mcal Z_{x,i},\scr L|_{\mcal Z_{x,i}}),\quad f\mapsto fr^*e_i
\]
satisfies $g^*\Phi_i(f)=\Phi_i(g^*f)$.
Regard $H^0(\mcal Z_{x},\scr O)$ and $H^0(\mcal Z_{x},\scr L|_{\mcal Z_x})$ as $\mathrm{Aut}(x)$-representation with action $\rho_\scr O,\rho_{\scr L}$, respectively.
Let $\Phi:=\bigoplus_i\Phi_i$, then we have
\[
\rho_{\scr L}=\Phi\circ\rho_{\scr O}\circ\Phi^{-1},\quad\det\rho_{\scr L}\cong\det\rho_{\scr O}.
\]
As $\mcal N_x=\det H^0(\mcal Z_{x},\scr L|_{\mcal Z_x})\det H^0(\mcal Z_{x},\scr O)^{-1}$, then $\chi_{\mcal N_x}=1$ as $\mathrm{Aut}(x)$-representation. 

Finally we prove that $\mcal N^{-1/2}\star$ is bivariant. Indeed, on each connected component $\overline{F}_a\subset\overline{\mathsf M}^{\TT}$, write $\overline{\mcal N}|_{\overline{F}_a}=\mcal L_a\otimes\xi_a$ and $([\mcal L_a]-1)^{N_a}=0$ for weight zero line bundle $\mcal L_a$ on $\overline{F}_a$ and $N_a\gg0$. Similar as the proof of \cite[Prop.~7.2]{OT}, we define $\overline{\mathrm{Sq}}$ to be a class on $\overline{\mathsf M}^{\TT}$ such that
\[
\overline{\mathrm{Sq}}|_{\overline{F}_a}=\xi_a^{-1/2}\sum_{j=0}^{N_a}\binom{-1/2}{j}([\mcal L_a]-1)^j,
\]
then $\overline{\mathrm{Sq}}|_{\overline{F}_a}^2=[\overline{\mcal N}^{-1}|_{\overline{F}_a}]$ and $\mcal N^{-1/2}\star\alpha=i_*(c_F^*(\overline{\mathrm{Sq}})\otimes i_*^{-1}\alpha)$, which proves $(\mcal N^{-1/2}\star)^2\alpha=[\mcal N^{-1}]\otimes\alpha$.

Now by the Chinese remainder theorem, there exists a polynomial $\mathrm{Sq}_{-1/2}^{\TT}(z)\in K_0^{\TT}(\mathrm{pt})_{\loc}[z]$ such that
\[
\mathrm{Sq}_{-1/2}^{\TT}(z)\equiv\xi_a^{-1/2}\sum_{j=0}^{N_a}\binom{-1/2}{j}(z/\xi_a-1)^j\pmod{(z-\xi_a)^{N_a+1}}
\]
for every distinct weight $\xi_a$, hence $\mathrm{Sq}_{-1/2}^{\TT}(\overline{\mcal N}|_{\overline{\mathsf M}^{\TT}})=\overline{\mathrm{Sq}}$ and $\mathrm{Sq}_{-1/2}^{\TT}(i^*\mcal N)=c_F^*\overline{\mathrm{Sq}}$. This implies
\[
\mcal N^{-1/2}\star\alpha=\mathrm{Sq}_{-1/2}^{\TT}([\mcal N])\otimes\alpha,
\]
then the bivariance follows from the ordinary one.
\end{proof}

Using this, we have the following construction.

\begin{defi}\label{def on tw pb-special}
For our $f:\mathsf M\to B$ with $B$ smooth, define the \textit{twisted tautological virtual pullback with respect to $\scr L$ and character $y$} to be
\[
\sqrt{\widehat{f}_{\scr L,y}}:K_0^{\TT}(B)\xrightarrow{\Psi_f}K_0^{\TT}(\mathsf M)\xrightarrow{y^{n/2}\left(\mathrm{Norm}_{\mcal Z/\mathsf M}(\scr L|_{\mcal Z})\right)^{-1/2}\star\left(\Lambda_{-1}(\scr L^{[n]}\otimes y^{-1})\otimes\right)}K_0^{\TT}(\mathsf M)_{\loc}[y^{\pm1/2}],
\]
and define $\widehat{\scr O}^{\vir}_{\mathsf M,\scr L,y}:=\sqrt{\widehat{f}_{\scr L,y}}[\scr O_B]\in K_0^{\TT}(\mathsf M)_{\loc}[y^{\pm1/2}]$.
\end{defi}
In particular, we have the following special cases.
\begin{prop}\label{rmk:two-special-cases}
In this case, we have the following two special cases.
\begin{enumerate}
    \item If $\scr L=\scr O$, then we have
    \[
    \widehat{\scr O}^{\vir}_{\mathsf M,\scr O,y}=y^{n/2}\left(\Lambda_{-1}(\scr O^{[n]}\otimes y^{-1})\otimes\Psi_f[\scr O_B]\right)\in K_0^{\TT}(\mathsf M)[y^{\pm 1/2}].
    \]
    \item If $\mathsf M$ is a quasi-projective scheme, then
    \[
    \widehat{\scr O}^{\vir}_{\mathsf M,\scr L,y}=\widehat{\scr O}^{\vir}_{\mathsf M,\mathrm{OT}}\otimes\widehat{\Lambda}_{-1}(\scr L^{[n]}\otimes y^{-1}),
    \]
    where $\widehat{\scr O}^{\vir}_{\mathsf M,\mathrm{OT}}:=\sqrt{\widehat{f^!}}[\scr O_B]$ is the Oh-Thomas virtual sheaf \cite{OT}.
\end{enumerate}
\end{prop}
\begin{proof}
For (1), it holds by Definition \ref{def on tw pb-special} and the fact that $\Psi_f$ takes values in $K_0^{\mathbf T}(\mathsf M)$. For (2), this follows from combining Definition \ref{def on tw pb-special} with Proposition \ref{prop red to sch} and definition of $\mathrm{Norm}_{\mathcal Z/\mathsf M}(\mathscr L|_{\mathcal Z})$. 
\end{proof}

\subsection{For general local Calabi-Yau \texorpdfstring{$4$}{4}-pairs}\label{subsec:general-virtual-pullback}
In this section, we will consider the general local Calabi-Yau pairs with relative or rubber Hilbert stack of $n$ points $f:\mathsf M\to B$ over stack of expansions $B$.

We have 
\[
\mathfrak X^{\circ}|_{\mathsf M}=\Tot_{\mathfrak Y^{\circ}|_{\mathsf M}}(\omega_{\mathfrak Y^{\circ}|_{\mathsf M}/\mathsf M})\xrightarrow{\pi_{XY}}\mathfrak Y^{\circ}|_{\mathsf M}\xrightarrow{\pi_Y}\mathsf M
\]
with $\pi_X:=\pi_Y\circ\pi_{XY}$.
Let $\mcal Z\subset\mathfrak X^{\circ}|_{\mathsf M}$ be the universal subscheme, let
$\scr G:=\pi_{XY,*}\scr O_{\mcal Z}$. Write 
\[A:=\mathbf R\pi_{Y,*}\mathbf R\scr Hom_{\mathfrak Y^{\circ}|_{\mathsf M}}(\scr G,\scr G),\]
we have
\[
A^{\vee}[-2]\to C_F\to A[2]\to.
\]

\begin{lem}\label{lem:coarse-descent-A}
We have $\rank A=0$ and every stabilizer acts trivially on $\det A$. Hence there exists a unique equivariant line bundle $\overline{\det A}$ on $\overline{\mathsf M}$ such that 
\[
c^*\overline{\det A}\cong\det A.
\]
\end{lem}
\begin{proof}
Using \cite[Ex.~8.1,~Thm.~10.3]{Alp13} again, we just need to prove that for any geometric point $x\in\mathsf M$, the stabilizer $\mathrm{Aut}(x)$ acting trivially on $\det A$.

Indeed, $A|_x=\mathbf R\scr Hom_{\mathfrak Y^{\circ}|_x}(\scr G_x,\scr G_x)$. For any $p\in\supp(\scr G_x)$, let $\Gamma_p\subset\mathrm{Aut}(x)$ be the stabilizer and $\scr G_p$ be the finite-length component supported on $p$. Put $i_p:\{p\}\subset\mathfrak Y^{\circ}|_x$, $W_p:=H^0(\scr G_p)$, $V_p:=T_{\mathfrak Y^{\circ}|_x,p}$ and $C_p:=\mathbf R\scr Hom_{\mathfrak Y^{\circ}|_x}(\scr G_p,\scr G_p)$. Then $A|_x=\bigoplus_{p\in\supp(\scr G_x)}C_p$ and $[\scr G_p]=[i_{p,*}W_p]$ in $K_0^{\Gamma_p}(\{p\})$. This proves 
\[
[C_p]=[W_p^{\vee}\otimes W_p]\Lambda_{-1}(V_p).
\]
Hence $\rank C_p=0$ and $\det C_p=1\in\mathrm{Pic}(B\Gamma_p)$. Therefore we have $\rank A=0$.

For $g\in \mathrm{Aut}(x)$ and any cycle $p,gp,...,g^{r-1}p$, we have
\[
g|_{\bigoplus_{i=0}^{r-1}H^j(C_{g^ip})}=\begin{pmatrix}
    0&\cdots&0&g^r|_{H^j(C_p)}\\
    I&\cdots&0&0\\
    \vdots&&\vdots&\vdots\\
    0&\cdots&I&0
\end{pmatrix}.
\]
Hence
\[
\det\left(g\circlearrowright\bigoplus_{i=0}^{r-1}H^j(C_{g^ip})\right)=(-1)^{(r-1)\dim H^j(C_p)}\det(g^r|_{H^j(C_p)}).
\]
Then we have
\begin{align*}
\det\left(g\circlearrowright\bigoplus_{i=0}^{r-1}C_{g^ip}\right)&=\prod_j\left((-1)^{(r-1)\dim H^j(C_p)}\det(g^r|_{H^j(C_p)})\right)^{(-1)^j}\\
&=(-1)^{(r-1)\rank C_p}\prod_j\det(g^r|_{H^j(C_p)})^{(-1)^j}\\
&=\det(g^r\circlearrowright C_p)=1.
\end{align*}
Here, the third equality follows from $\rank C_p=0$ and the fourth one follows from $g^r\in\Gamma_p$ and that $\det C_p=1\in\mathrm{Pic}(B\Gamma_p)$. Thus the determinant on each cycle has trivial action. Multiplying over all cycles gives the result.
\end{proof}

Fix the resolution $C_I\cong[V\to E\to V^{\vee}]$.
By the similar proof as in Proposition \ref{prp:spin=root-stack-I}, we have
\[
\mcal G_A:=\Spin_{\mathsf M}(C_I)\cong\sqrt{(\det A\otimes\det\scr O^{[n]})/\mathsf M}.
\]
Write $g_A:\mcal G_A\to\mathsf M$ with $\mcal R_A$ be the square-root over $\mcal G_A$. Let $\mcal S_A$ be the universal spinor module, we can define
\[
\mcal S_{0,A}:=g_{A,*}(\mcal S_A\otimes\mcal R_A^{-1}),\quad\mcal K_{f,A}=(\mcal S_{0,A}|_{C_f},c(\tau)).
\]
Hence we have the bivariant operator
\[
\Psi_f^A:K_0^{\TT}(B)\xrightarrow{\SP_f}K_0^{\TT}(\mathfrak C_f)\xrightarrow{p^*}K_0^{\TT}(C_f)\xrightarrow{h_{\mathsf M}^{C_f}(\mcal K_{f,A})}K_0^{\TT}(\mathsf M).
\]
Write $\mcal Q_{\scr L}:=\det A\otimes\mathrm{Norm}_{\mcal Z/\mathsf M}(\scr L|_{\mcal Z})^{-1}$, then by Lemma \ref{lem-coarse-descent-norm} and Lemma \ref{lem:coarse-descent-A}, we have
\[
\mcal Q_{\scr L}\cong c^*\overline{\mcal Q}_{\scr L}:=c^*(\overline{\det A}\otimes\overline{\mcal N}^{-1}).
\]
Define $\mcal Q_{\scr L}^{1/2}\star$ similar as before, we can define the following virtual sheaf.

\begin{defi}\label{def on tw pb}
Define
\[
\sqrt{\widehat{f}_{\scr L,y}}:K_0^{\TT}(B)\xrightarrow{\Psi_f^A}K_0^{\TT}(\mathsf M)_{\loc}\xrightarrow{y^{n/2}\mcal Q_{\scr L}^{1/2}\star\left(\Lambda_{-1}(\scr L^{[n]}\otimes y^{-1})\otimes\right)}K_0^{\TT}(\mathsf M)_{\loc}[y^{\pm1/2}],
\]
and $\widehat{\scr O}^{\vir}_{\mathsf M,\scr L,y}:=\sqrt{\widehat{f}_{\scr L,y}}[\scr O_B]\in K_0^{\TT}(\mathsf M)_{\loc}[y^{\pm1/2}]$.
\end{defi}
This is also compatible with those at the previous sections, in particular, we have the following property. 
\begin{prop}\label{prop:special-case-II}
If $\mathsf M$ is a quasi-projective scheme, then
    \[
    \widehat{\scr O}^{\vir}_{\mathsf M,\scr L,y}=\widehat{\scr O}^{\vir}_{\mathsf M,\mathrm{OT}}\otimes\widehat{\Lambda}_{-1}(\scr L^{[n]}\otimes y^{-1}),
    \]
    where $\widehat{\scr O}^{\vir}_{\mathsf M,\mathrm{OT}}:=\sqrt{\widehat{f^!}}[\scr O_B]$ is the Oh-Thomas virtual sheaf \cite{OT}.
\end{prop}

Finally, we prove that this construction is independent to the choice of $A$.

\begin{prop}
The virtual pullback $\sqrt{\widehat{f}_{\scr L,y}}$ is independent of the choice of total-space presentations.
\end{prop}
\begin{proof}
Here we note that choice of two total-space presentations need not come from different spectral constructions over a common base. We consider
\[\begin{tikzcd}
	{\mcal Z} & {\mathfrak X^{\circ}|_{\mathsf M}} & {\mathfrak Y^{\circ}_j|_{\mathsf M}} \\
	&& {\mathsf M}
	\arrow[hook, from=1-1, to=1-2]
	\arrow["{\pi_j}", from=1-2, to=1-3]
	\arrow["{p_X}"', from=1-2, to=2-3]
	\arrow["{p_j}", from=1-3, to=2-3]
\end{tikzcd}\]
for $j=1,2$ of two choices of total-space presentations from $X$.

First, we claim that the two orientations are coincident. Indeed, as they are locally constant, we just need to compare them at some geometric fiber. We first consider $\scr F_p$ support on single point $p$ of length $m$. Consider them étale locally with coordinates $x_1,...,x_4$, write $W_p:=H^0(\scr F_p)$ and $n_i:W_p\to W_p$ by $w\mapsto x_iw$, then $\scr F_p$ determined by $W,n_i$. Consider a flat family over $\bb A^1_v$ defined by $\mcal F=(W_p\otimes\bb C[v],x_i\cdot w=vn_i(w))$, then $\mcal F_1=\scr F_p$ and $\mcal F_0=\kappa(p)^{\oplus m}$. Since their ratio of orientations is constant along $\bb A^1$, we can assume $\scr F_p=\kappa(p)^{\oplus m}$. 

In this case, we can use \cite[Lem.~B.1,~Prop.~B.2]{CZZ}. Indeed, let $V=T_p(\mathfrak X^{\circ}_b)$ and $\ell_j=\ker(d\pi_j)_p$, consider $E=\mathrm{End}(W_p)\otimes\Lambda^2V$. Then the orientations given by two maximal isotropic subbundles $\Lambda_j:=\mathrm{End}(W_p)\otimes(\ell_j\wedge V)$. If $\ell_1=\ell_2$, the orientations are coincident. If not, we have
\[
\Lambda_1\cap\Lambda_2=\mathrm{End}(W_p)\otimes(\ell_1\wedge \ell_2)
\]
with $\dim(\Lambda_1\cap\Lambda_2)=m^2$. By the proof of \cite[Prop.~B.2]{CZZ}, the ratio of orientations given by $(-1)^{\dim\Lambda_1-\dim(\Lambda_1\cap\Lambda_2)}=1$ also coincident.

In the general case, write $\scr F=\bigoplus_p\scr F_p$. We can use the similar idea, that is, consider 
\[\mcal F=\bigoplus_p\mcal F_{p,v}=\bigoplus_p(W_p[\![v]\!],x_i\cdot w=n_i(w)+vc_{p,i}w)\]
over $\spec\bb C[\![v]\!]$ for some general $c_{p,i}\in\bb C$. Then $\mcal F_0=\scr F$ and for geometric generic $\eta$, if $p\neq p'\in\supp(\mcal F_{\eta})$, then $\pi_j(p)\neq\pi_j(p')$ for $j=1,2$. Therefore the result follows from the previous case of single point. Then the claim follows.

Let $A_j=\mathbf Rp_{j,*}\mathbf R\scr Hom(\pi_{j,*}\scr O_{\mcal Z},\pi_{j,*}\scr O_{\mcal Z})$. Consider
\[\begin{tikzcd}
	{\mcal G:=\Spin_{\mathsf M}(C_I)} & {\sqrt{(\det(A_j)\otimes\det(\scr O^{[n]}))/\mathsf M})} \\
	{\mathsf M}
	\arrow["{\Phi_j,\cong}", from=1-1, to=1-2]
	\arrow["g"', from=1-1, to=2-1]
	\arrow["{g_j}", from=1-2, to=2-1]
\end{tikzcd}\]
Let $\mcal R_{A_j}$ be the universal roots with $\mcal R_j:=\Phi_j^*\mcal R_{A_j}$, then $\mcal R_2\otimes\mcal R_1^{-1}$ descends to $\mathsf M$, called $\mcal P$. By direct calculation, we have
\[
\Psi_f^{A_2}=\mcal P^{-1}\otimes\Psi_f^{A_1}.
\]
Now we claim $\mcal P$ descends to $\overline{\mathsf M}$. Indeed, let $x=(X[k]_0,Z)\in\mathsf M$ with $h\in\mathrm{Aut}(x)$ with finite order and we will use the similar idea of the proof of orientation. 

For $p$ contained in $Z$ in some bubble, denote $r_p$ be the order of $h$ on that bubble. Let $Z=\bigsqcup_pZ_p$ and consider the orbit $\{p,hp,...,h^{r_p-1}p\}$. Then for any $0\leqslant a,b<r_p$, we have $\pi_j(h^ap)=\pi_j(h^bp)$ equivalent to $\pi_j(h^{a-b}p)=\pi_j(p)$ which imply $r_p|a-b$ and hence $a=b$. Therefore $\pi_j$ already separates the points within this orbit. Moreover, using the similar $h$-invariant family over $\spec\bb C[\![v]\!]$:
\[Z_v=\bigsqcup_{[p]}\bigsqcup_{a=0}^{r_p-1}h^aZ_{p,v}\] 
as above. Since $h$ has finite order, the scalar by which it acts on the fibers of \(\mathcal P\) is constant along this family and hence we can assume $\pi_j|_{\supp Z}$ is injective for $j=1,2$. As $\mcal S_{0,A_2}\cong\mcal S_{0,A_1}\otimes\mcal P^{-1}$, at $p$ we have $\mcal S_{2,p}\cong\mcal S_{1,p}\otimes\mcal P^{-1}_p$ for two resulting spinor modules. Taking trivialization or a nontrivial element of $\mcal P^{-1}_p$ is equivalent to a comparison Clifford-linear morphism $u_p:\mcal S_{1,p}\to\mcal S_{2,p}$ which is even without extra signs, since the comparison of the orientation as above. Therefore the action of $h$ on $\mcal P=\bigotimes_p\mcal P_p$ is a permutation on each term without signs. Therefore, we only need to consider the action on a single orbit.

We now prove $h|_{\bigotimes_{a=0}^{r_p-1}\mcal P_{h^ap}}=1$. Indeed, choose bases $e_a\in\mcal P_{h^ap}$ and let $he_a=\lambda_ae_{a+1}$. As $h^{r_p}|_{\mcal P_{p}}=1$, hence $e_0=h^{r_p}e_0=(\lambda_0\cdots\lambda_{r_p-1})e_0$ and therefore $\lambda_0\cdots\lambda_{r_p-1}=1$. Hence we have
\[
h(e_0\otimes\cdots\otimes e_{r_p-1})=(\lambda_0\cdots\lambda_{r_p-1})(e_0\otimes\cdots\otimes e_{r_p-1})=e_0\otimes\cdots\otimes e_{r_p-1},
\]
which proves the claim.

Finally, we have $\mcal Q_{2,\scr L}=\mcal Q_{1,\scr L}\otimes\mcal P^{\otimes2}$. By the claim we have proved $(\overline{\mcal P^{\otimes2}})^{1/2}\cong\overline{\mcal P}$. Therefore by definition, we have
\[
\mcal Q_{2,\scr L}^{1/2}\star=(\mcal Q_{1,\scr L}^{1/2}\star)\circ([\mcal P]\otimes-).
\]
Therefore we have
\begin{align*}
\sqrt{\widehat{f}_{\scr L,y}^{(2)}}(\beta)&=y^{n/2}\mcal Q_{2,\scr L}^{1/2}\star\left(\Lambda_{-1}(\scr L^{[n]}\otimes y^{-1})\otimes\Psi_f^{A_2}(\beta)\right)\\
    &=y^{n/2}(\mcal Q_{1,\scr L}^{1/2}\star)[\mcal P]\otimes\left(\Lambda_{-1}(\scr L^{[n]}\otimes y^{-1})\otimes\mcal P^{-1}\otimes\Psi_f^{A_1}(\beta)\right)\\
    &=y^{n/2}\mcal Q_{1,\scr L}^{1/2}\star\left(\Lambda_{-1}(\scr L^{[n]}\otimes y^{-1})\otimes\Psi_f^{A_1}(\beta)\right)=\sqrt{\widehat{f}_{\scr L,y}^{(1)}}(\beta).
\end{align*}
Hence the result follows.
\end{proof}

Finally we give a lemma which we will use later.

\begin{lem}\label{lem:limit-base-torus}
Let $\TT=\TT_{\mathsf b}\times\TT_{\mathsf f}$ such that $\mathsf M^{\TT_{\mathsf f}}$ proper, let $\mathfrak t_{\mathsf b}$ be the characters of $\TT_{\mathsf b}$, then we have
    \[
    \lim_{\mathfrak t_{\mathsf b}^{1/2}\to1}\chi_{\TT}(\mathsf M,\widehat{\scr O}^{\vir,\TT}_{\mathsf M,\scr L,y})=\chi_{\TT_{\mathsf f}}(\mathsf M,\widehat{\scr O}^{\vir,\TT_{\mathsf f}}_{\mathsf M,\scr L,y}).
    \]
\end{lem}
\begin{proof}
Note that $\lim_{\mathfrak t_{\mathsf b}^{1/2}\to1}\chi_{\TT}(\mathsf M,\widehat{\scr O}^{\vir,\TT}_{\mathsf M,\scr L,y})=\chi_{\TT_{\mathsf f}}(\mathsf M,(\widehat{\scr O}^{\vir,\TT}_{\mathsf M,\scr L,y})|_{\TT_{\mathsf f}})$ follows from properness, similar arguments of Lemma \ref{lem:DM-stack-K-group-fixed-iso} to $\mathsf M\times_{\overline{\mathsf M}}\overline{\mathsf M}^{\TT_{\mathsf f}}$, and functoriality of proper pushforward. 

For $(\widehat{\scr O}^{\vir,\TT}_{\mathsf M,\scr L,y})|_{\TT_{\mathsf f}}=\widehat{\scr O}^{\vir,\TT_{\mathsf f}}_{\mathsf M,\scr L,y}$, the only thing we need to consider is $\mcal Q_{\scr L}^{1/2}\star$ and we just need to show that $\mathrm{Sq}_{1/2}^{\TT}$ in Lemma \ref{lem-coarse-descent-norm} can be chosen as 
\[
\mathrm{Sq}_{1/2}^{\TT}(z)\in\bb Q(\mathfrak t_{\mathsf f}^{1/2})[\mathfrak t_{\mathsf b}^{\pm1/2}]_{(\mathfrak t_{\mathsf b}^{1/2}-1)}[z]
\]
such that $\mathrm{Sq}_{1/2}^{\TT_{\mathsf f}}:=\lim_{\mathfrak t_{\mathsf b}^{1/2}\to1}\mathrm{Sq}_{1/2}^{\TT}$ satisfies the similar congruent condition. Indeed, write $\Xi$ to be the set of weights of $\overline{\mathcal Q}_{\mathscr L}$ on fixed loci of two tori. As $\xi^{1/2}+\eta^{1/2}\in\left(\bb Q(\mathfrak t_{\mathsf f}^{1/2})[\mathfrak t_{\mathsf b}^{\pm1/2}]_{(\mathfrak t_{\mathsf b}^{1/2}-1)}\right)^{\times}$ for any $\xi,\eta\in\Xi$, by Chinese remainder theorem, there exists $B(w)\in\bb Q(\mathfrak t_{\mathsf f}^{1/2})[\mathfrak t_{\mathsf b}^{\pm1/2}]_{(\mathfrak t_{\mathsf b}^{1/2}-1)}[w]$ such that $B(w)\equiv\pm w\pmod{\prod_{\xi\in\Xi}(w\mp\xi^{1/2})^N}$ for $N\gg0$. This also holds for $B(-w)$ and we can pick 
\[
\mathrm{Sq}_{1/2}^{\TT}(w^2)=\frac{B(w)+B(-w)}{2}\equiv w\pmod{(w-\xi^{1/2})^N}.
\]
Put $w=\xi^{1/2}(1+x)^{1/2}$ we get $\mathrm{Sq}_{1/2}^{\TT}(\xi(1+x))\equiv\xi^{1/2}\sum_{j=0}^{N-1}\binom{1/2}{j}x^j\pmod{x^N}$. Therefore, we have 
\[
\mathrm{Sq}_{1/2}^{\TT}(z)\equiv\xi^{1/2}\sum_{j=0}^{N-1}\binom{1/2}{j}(z/\xi-1)^j\pmod{(z/\xi-1)^N},
\]
similar for $\mathrm{Sq}_{1/2}^{\TT_{\mathsf f}}$. Hence the result follows.
\end{proof}

\section{A quantum difference equation of rubber invariants}\label{sec:QDE}

Consider the compactification $(X,D)$ of $\bb C^4$ as in \cite[\S6]{CZZ}
where
\[
X=\Tot_{\bb P^1}(\scr O(-1))\times\bb C^2,\quad D=\{\infty\}\times\bb C^3,
\]
so that $(X,D)$ is a log Calabi-Yau pair with canonical Calabi-Yau torus $\TT$-action with tangent characters:
\[
\text{at }0:t_1^{-1},t_2^{-1},t_3^{-1},t_4^{-1};\qquad\text{at }\infty:t_1,t_1^{-1}t_2^{-1},t_3^{-1},t_4^{-1}.
\]
Consider the corresponding rubber geometry as 
\[
\Delta:=\bb P^1\times\bb C^3,\quad 
D_0:=\{0\}\times\bb C^3,\quad D_{\infty}:=\{\infty\}\times\bb C^3,
\]
with induced torus action with tangent characters as $t_1^{-1}t_2^{-1},t_3^{-1},t_4^{-1}$. For orientations, we consider $U=\Tot_{\bb P^1}(\scr O(-1)\oplus\scr O)$, $S=\{\infty\}\times\bb C^2$ and $U'=\bb P^1\times\bb C^2$, $S'=\{0,\infty\}\times\bb C^2$ such that
\[
X=\Tot(\omega_U(S)),\quad D=\Tot(\omega_S);\quad \Delta=\Tot(\omega_{U'}(S')),\quad D_0\sqcup D_{\infty}=\Tot(\omega_{S'}).
\]
Therefore, by the results in \S\ref{sec:pre-K-relDT}, we have the twisted tautological virtual sheaves
\[
\widehat{\scr O}^{\vir}_{\Hilb^n(X,D),\scr O,y}\in K_0^{\TT}(\Hilb^n(X,D))[y^{\pm1/2}],\quad\widehat{\scr O}^{\vir}_{\Hilb^{\sim,n}(\Delta,D_0\sqcup D_{\infty}),\scr O,y}\in K_0^{\TT}(\Hilb^{\sim,n}(\Delta,D_0\sqcup D_{\infty}))[y^{\pm1/2}].
\]
In this section, we will consider $\Hilb^{\sim,n}:=\Hilb^{\sim,n}(\Delta,D_0\sqcup D_{\infty})\to\mcal A^{\sim,n}$ and its invariants. But before that, we prove an elementary result.

\begin{lem}\label{lem:rubber-flatness}
The structure map $\Hilb^{\sim,n}\to\mcal A^{\sim,n}$ is flat.
\end{lem}
\begin{proof}
Let $\mcal R^{\sim,n}$ be the universal rubber expanded space and write $\mcal R^{\sim,n,\circ}$ be the one remove all the nodal and boundary divisors. Therefore $\mcal R^{\sim,n,\circ}\to\mcal A^{\sim,n}$ is smooth and by Li-Wu stability, we also have $\Hilb^{\sim,n}\subset\Hilb(\mcal R^{\sim,n,\circ}/\mcal A^{\sim,n})$ as an open substack of stable objects. By \cite[Thm.~3.1]{Hu24} and checking on the smooth chart of $\mcal A^{\sim,n}$, we know that $\Hilb(\mcal R^{\sim,n,\circ}/\mcal A^{\sim,n})$ is flat over $\mcal A^{\sim,n}$. Hence so is $\Hilb^{\sim,n}\to\mcal A^{\sim,n}$.
\end{proof}

\subsection{Splitting formula for rubber virtual sheaves}
Fix $n>0$ and consider the rubber stack of expansions 
\[f_n:\Hilb^{\sim,n}\to\mcal A^{\sim,n}.\]
Note that $\mcal A^{\sim,n}$ is a moduli stack parameterizing the chains of bubbles with total-weight $n$. For any $a,b>0$ such that $a+b=n$, define boundary divisor 
\[
\mcal D_{a,b}=\left\{\underbrace{\Delta\cup\cdots\cup\Delta}_{\text{total weight}=a}\cup\underbrace{\Delta\cup\cdots\cup\Delta}_{\text{total weight}=b}\right\}=\overline{\left\{\underbrace{\Delta}_{a}\cup\underbrace{\Delta}_{b}\right\}}\subset\mcal A^{\sim,n}.
\]
Denote $\mathsf{D}_{a,b}:=\mcal D_{a,b}\times_{\mcal A^{\sim,n}}\Hilb^{\sim,n}\subset\Hilb^{\sim,n}$, which is also a Cartier divisor by Lemma \ref{lem:rubber-flatness}.

Pick any ordered positive partition $\mathbf n=(n_0,...,n_r)$ of $n$ and put $a_i:=n_0+\cdots+n_{i-1}$ for any $1\leqslant i\leqslant r$. Then we have the following cartesian diagram:
\[\begin{tikzcd}
	{\bigcap_{i=1}^r\mathsf D_{a_i,n-a_i}\cong\prod_{i=0}^r\Hilb^{\sim,n_i}} & {\Hilb^{\sim,n}} \\
	{\bigcap_{i=1}^r\mcal D_{a_i,n-a_i}\cong\prod_{i=0}^r\mcal A^{\sim,n_i}} & {\mcal A^{\sim,n}.}
	\arrow["{\iota_{\mathbf n}}", hook, from=1-1, to=1-2]
	\arrow[from=1-1, to=2-1]
	\arrow["\square"{description}, draw=none, from=1-1, to=2-2]
	\arrow[from=1-2, to=2-2]
	\arrow["{i_{\mathbf n}}", hook, from=2-1, to=2-2]
\end{tikzcd}\]
Note that by Li-Wu stability, all bubbles have positive weights.

\begin{lem}\label{lem:virtual-sheaf-splitting}
We have 
\[
i_{\mathbf n}^!\left(
\widehat{\scr O}_{\Hilb^{\sim,n},\scr O,y}^{\vir}\right)
=\bigboxtimes_{i=0}^r\left(\widehat{\scr O}_{\Hilb^{\sim,n_i},\scr O,y}^{\vir}\right).
\]
\end{lem}
\begin{proof}
First, the disjoint decomposition of the universal subscheme gives
\[
\iota_{\mathbf n}^*\scr O^{[n]}=\bigoplus_{i=0}^r\scr O^{[n_i]}.
\]
By the cartesian diagram above and bivariance in Proposition \ref{prp-Psi-bivariance}, we have
\begin{align*}
    i_{\mathbf n}^!\widehat{\scr O}_{\Hilb^{\sim,n},\scr O,y}^{\vir}&=y^{n/2}i_{\mathbf n}^!(\Lambda_{-1}(\scr O^{[n]}\otimes y^{-1})\otimes\Psi_{f_n}[\scr O_{\mcal A^{\sim,n}}])\\
    &=y^{n/2}\bigboxtimes_{i=0}^r(\Lambda_{-1}(\scr O^{[n_i]}\otimes y^{-1})\otimes\Psi_{f_{n_i}}[\scr O_{\mcal A^{\sim,n_i}}])=\bigboxtimes_{i=0}^r\left(\widehat{\scr O}_{\Hilb^{\sim,n_i},\scr O,y}^{\vir}\right).
\end{align*}
This proves the lemma.
\end{proof}
It follows that:
\begin{equation}\label{eq:degeneration-Virsheaf-global}
\begin{aligned}
    &\widehat{\scr O}_{\Hilb^{\sim,n},\scr O,y}^{\vir}\otimes\left(1-\scr O\left(-\sum_{\substack{a+b=n\\a,b>0}}\mathsf D_{a,b}\right)\right)\\
    &=\sum_{r=1}^{n-1}(-1)^{r-1}\sum_{\substack{n_0+\cdots+n_r=n\\n_i>0}}\iota_{\mathbf n,*}\left(\bigboxtimes_{i=0}^r\left(\widehat{\scr O}_{\Hilb^{\sim,n_i},\scr O,y}^{\vir}\right)\right).
\end{aligned}
\end{equation}

\subsection{Recursion formulae for rubber invariants}
Consider
\[\begin{tikzcd}
	{\mcal Z^{\sim,n}} & {\mcal R^{\sim,n}\times_{\mcal A^{\sim,n}}\Hilb^{\sim,n}} & {\mcal R^{\sim,n}} \\
	& {\Hilb^{\sim,n}} & {\mcal A^{\sim,n}}
	\arrow[hook, from=1-1, to=1-2]
	\arrow["{e_n}", bend left = 15, from=1-1, to=1-3]
	\arrow["{p_n}"', from=1-1, to=2-2]
	\arrow[from=1-2, to=1-3]
	\arrow[from=1-2, to=2-2]
	\arrow["\square"{description}, draw=none, from=1-2, to=2-3]
	\arrow["{\pi_n}"', from=1-3, to=2-3]
	\arrow["{f_n}", from=2-2, to=2-3]
\end{tikzcd}\]
where $\mcal Z^{\sim,n}$ is the universal subscheme and $\mcal R^{\sim,n}$ is the universal rubber expanded space.

In our case, we have $\mcal A^{\sim}\cong\mcal M_{0,2}^{\text{ss}}$ be the moduli stack of semi-stable nodal curves of genus $0$ with two marking points; see also \cite[Appendix~A]{CZZ}. 
Pullback this construction to the weighted case $\mcal A^{\sim,n}$, we can consider the (weighted-) universal curve $\mcal C_{0,2}^n\to\mcal A^{\sim,n}$
with canonical universal sections 
\[
\sigma_0:\mcal A^{\sim,n}\to\mcal C_{0,2}^n,\quad\sigma_{\infty}:\mcal A^{\sim,n}\to\mcal C_{0,2}^n.
\]
Define the line bundles of splitting nodes on $\mcal A^{\sim,n}$ as 
\[
\mcal L_0:=\sigma_0^*\omega_{\mcal C_{0,2}^n/\mcal A^{\sim,n}},\quad
\mcal L_{\infty}:=\sigma_{\infty}^*\omega_{\mcal C_{0,2}^n/\mcal A^{\sim,n}}.
\]
We let $\mcal L_{0,\mcal R}$ and $\mcal L_{0,\mathsf H}$ be the pullback bundle on $\mcal R^{\sim,n}$ and $\Hilb^{\sim,n}$, respectively. Similar for $\mcal L_{\infty}$.
They satisfy $e_n^*\mcal L_{\bullet,\mcal R}\cong p_n^*\mcal L_{\bullet,\mathsf H}$ for $\bullet=0$ or $\infty$.

\begin{lem}\label{lem:cotangent-line-boundaries}
The identities
\[
\mcal L_{0,\mathsf H}^{\otimes n}\cong\scr O\left(\sum_{\substack{a+b=n\\a,b>0}}b\mathsf{D}_{a,b}\right),\quad
\mcal L_{\infty,\mathsf H}^{\otimes n}\cong\scr O\left(\sum_{\substack{a+b=n\\a,b>0}}a\mathsf{D}_{a,b}\right),\quad 
\mcal L_{0,\mathsf H}\otimes\mcal L_{\infty,\mathsf H}\cong\scr O\left(\sum_{\substack{a+b=n\\a,b>0}}\mathsf{D}_{a,b}\right)
\]
hold in $\mathrm{Pic}^{\TT}(\Hilb^{\sim,n})$.
\end{lem}
\begin{proof}
This can be proved by direct calculation of norm of sections. Here we give a more geometric proof instead. For $\mcal L_{0,\mathsf H}\otimes\mcal L_{\infty,\mathsf H}$, this is just \cite[Prop.~5.8.2]{Kat05} and then pullback to $\Hilb^{\sim,n}$.
We only consider $\mcal L_{0,\mathsf H}^{\otimes n}$, as $\mcal L_{\infty,\mathsf H}^{\otimes n}$ is similar.

Indeed, we have
\[
p_n^{-1}(\mathsf D_{a,b})\cong\left(\mcal Z^{\sim,a}\times\Hilb^{\sim,b}\right)\sqcup\left(\Hilb^{\sim,a}\times\mcal Z^{\sim,b}\right),
\]
and we let $\mathsf D_{a,b}^{(1)}:=\Hilb^{\sim,a}\times\mcal Z^{\sim,b}$ which is a Cartier divisor since $\mathsf D_{a,b}$ is Cartier by Lemma \ref{lem:rubber-flatness} and $p_n$ is finite flat.
Let $p_{a,b}:\mathsf D_{a,b}^{(1)}\to\mathsf D_{a,b}$ with inclusion $i_{a,b}:\mathsf D_{a,b}\subset\Hilb^{\sim,n}$. Note that $p_{a,b}$ is also finite flat of degree $b$.

Consider the contraction map
\[
c:\mcal C_{0,2}^n\times_{\mcal A^{\sim,n}}\mcal Z^{\sim,n}\to\bb P_w^1\times\mcal Z^{\sim,n}
\]
given by $(0,p,\infty)\mapsto(0,1,\infty)$ which fixes the component containing $p$ and contracts other components to $0$ and $\infty$.
Let $s:=(dc)^*|_0(dw|_0)\in H^0(\mcal Z^{\sim,n},p_n^*\mcal L_{0,\mathsf H})$. We find that $dc|_0=0$ if $p$ lies on a component not containing $0$, and $dc|_0$ is an isomorphism if $p$ lies on the component containing $0$. Local computation shows the multiplicity is $1$, so the section $s$ determine the divisor $\sum_{a+b=n,a,b>0}\mathsf{D}_{a,b}^{(1)}$. Hence we have 
\[
p_n^*\mcal L_{0,\mathsf H}\cong\scr O_{\mcal Z^{\sim,n}}\left(\sum_{\substack{a+b=n\\a,b>0}}\mathsf{D}_{a,b}^{(1)}\right).
\]
Now we consider norms along $p_n$.
Pushing forward the divisor exact sequence, we have
\[
0\to p_{n,*}\scr O_{\mcal Z^{\sim,n}}\to p_{n,*}\scr O_{\mcal Z^{\sim,n}}\left(\mathsf{D}_{a,b}^{(1)}\right)\to i_{a,b,*}p_{a,b,*}\scr O_{\mathsf{D}_{a,b}^{(1)}}\left(\mathsf{D}_{a,b}^{(1)}\right)\to0.
\]
Then we have 
\begin{align*}
\mathrm{Norm}_{p_n}\left(\scr O_{\mcal Z^{\sim,n}}\left(\mathsf{D}_{a,b}^{(1)}\right)\right)&\cong\frac{\det\left(p_{n,*}\scr O_{\mcal Z^{\sim,n}}\left(\mathsf{D}_{a,b}^{(1)}\right)\right)}{\det\left(p_{n,*}\scr O_{\mcal Z^{\sim,n}}\right)}\\
&\cong\det\left(i_{a,b,*}p_{a,b,*}\scr O_{\mathsf{D}_{a,b}^{(1)}}\left(\mathsf{D}_{a,b}^{(1)}\right)\right)
\cong\scr O_{\Hilb^{\sim,n}}\left(b\mathsf{D}_{a,b}\right),
\end{align*}
where the final equality follows from the fact that $p_{a,b,*}\scr O_{\mathsf{D}_{a,b}^{(1)}}\left(\mathsf{D}_{a,b}^{(1)}\right)$ is a vector bundle of rank $b$ on $\mathsf D_{a,b}$. On the other hand, by \cite[\href{https://stacks.math.columbia.edu/tag/0BCY}{Tag 0BCY}]{SP26},
we have
\[
\mcal L_{0,\mathsf H}^{\otimes n}
\cong\mathrm{Norm}_{p_n}(p_n^*\mcal L_{0,\mathsf H})\cong\bigotimes_{\substack{a+b=n\\a,b>0}}\mathrm{Norm}_{p_n}\left(\scr O_{\mcal Z^{\sim,n}}\left(\mathsf{D}_{a,b}^{(1)}\right)\right)\cong\scr O\left(\sum_{\substack{a+b=n\\a,b>0}}b\mathsf{D}_{a,b}\right).
\]
This proves the result.
\end{proof}
Define
\[
A_n(a,b):=\chi_{\TT}\left(\Hilb^{\sim,n},\widehat{\scr O}_{\Hilb^{\sim,n},\scr O,y}^{\vir}\otimes \mcal L_{0,\mathsf H}^{\otimes a}\otimes\mcal L_{\infty,\mathsf H}^{\otimes b}\right).
\]
Define $\mcal A_{a,b}(q)=\sum_{n\geqslant 1}q^nA_n(a,b)$ and let $F_{\infty}(q):=\mcal A_{0,0}(q)$.
Here, we will prove two types of recursion formulae for $A_n(a,b)$.
But before that we first consider an observation remark.
\begin{nota}
Let $i:D\subset B$ be an effective Cartier divisor with ideal sheaf $\scr I:=\scr O_B(-D)$. Let $\scr Q:=i^*\scr I$ on $D$. Then $sD$ is defined by $\scr I^s$. Define $\theta_s(\scr Q)=1+\scr Q+\cdots+\scr Q^{s-1}$, then we have $i^![\scr O_{sD}]=1-\scr Q^s=(1-\scr Q)\theta_s(\scr Q)$ and
\begin{align*}
i_*\theta_s(\scr Q)&=\sum_{k=0}^{s-1}[\scr O_B(-kD)]i_*[\scr O_D]=1-[\scr O_B(-sD)]=[\scr O_{sD}].
\end{align*}
\end{nota}

\begin{prop}\label{prp:recursion-rubber-I}
For any $n>0$ and $a,b$, we have 
\begin{align*}
    A_n(a,b)-A_n(a-n,b)&=\sum_{r=1}^{n-1}(-1)^{r-1}\sum_{\substack{n_0+\cdots+n_r=n\\n_i>0}}\sum_{\substack{0\leqslant m_i<s_i\\1\leqslant i\leqslant r}}\left(A_{n_0}(a,m_1)\left(\prod_{i=1}^{r-1}A_{n_i}(m_i,m_{i+1})\right)A_{n_r}(m_r,b)\right)\\
    &=\sum_{m=1}^{n-1}\sum_{k=0}^{m-1}A_{n-m}(a,k)A_m(k-m,b),
\end{align*}
where $s_i:=n_i+\cdots+n_r=n-a_i$ for any $1\leqslant i\leqslant r$; similar for $A_n(a,b)-A_n(a,b-n)$.
\end{prop}
\begin{proof}
By Lemma \ref{lem:cotangent-line-boundaries}, we have 
\begin{align*}
1-\mcal L_{0,\mathsf H}^{-n}
&=1-\prod_{c=1}^{n-1}\scr O(-(n-c)\mathsf D_{c,n-c})\\
&=\sum_{r=1}^{n-1}(-1)^{r-1}\sum_{\substack{n_0+\cdots+n_r=n\\n_j>0}}\prod_{i=1}^r[(1-\scr O(-\mathsf D_{a_i,n-a_i}))\theta_{s_i}(\scr O(-\mathsf D_{a_i,n-a_i}))].
\end{align*}
For any partition $\mathbf n$ of $n$ of $r+1$ positive numbers, let $\mcal L_{0,\mathsf H,i}$ and $\mcal L_{\infty,\mathsf H,i}$ be the cotangent line bundles on the $i$-th block described by the last section. Then we have
$\iota_{\mathbf n}^*\mcal L_{0,\mathsf H}=\mcal L_{0,\mathsf H,0}$, $\iota_{\mathbf n}^*\mcal L_{\infty,\mathsf H}=\mcal L_{\infty,\mathsf H,r}$, and $\iota_{\mathbf n}^*\scr O(-\mathsf D_{a_i,n-a_i})=\mcal L_{\infty,\mathsf H,i-1}\otimes\mcal L_{0,\mathsf H,i}=:\scr Q_i$.
Then combining these, we have
\begin{align*}
&\widehat{\scr O}_{\Hilb^{\sim,n},\scr O,y}^{\vir}\otimes(1-\mcal L_{0,\mathsf H}^{-n})\\
&=\sum_{r=1}^{n-1}(-1)^{r-1}\sum_{\mathbf n=\{n_0,...,n_r\}}\iota_{\mathbf n,*}\left(\left(\bigboxtimes_{i=0}^r\left(\widehat{\scr O}_{\Hilb^{\sim,n_i},\scr O,y}^{\vir}\right)\right)\otimes\prod_{i=1}^r\theta_{s_i}(\scr Q_i)\right).
\end{align*}
Then the first equation follows from this and the following equality:
\begin{align*}
\iota_{\mathbf n}^*(\mcal L_{0,\mathsf H}^{\otimes a}\otimes\mcal L_{\infty,\mathsf H}^{\otimes b})\otimes\prod_{i=1}^r\theta_{s_i}(\scr Q_i)&=\sum_{\substack{0\leqslant m_i<s_i\\1\leqslant i\leqslant r}}\mcal L_{0,\mathsf H,0}^{\otimes a}\otimes\mcal L_{\infty,\mathsf H,r}^{\otimes b}\otimes\prod_{i=1}^r(\mcal L_{\infty,\mathsf H,i-1}^{\otimes m_i}\otimes\mcal L_{0,\mathsf H,i}^{\otimes m_i})\\
&=\sum_{\substack{0\leqslant m_i<s_i\\1\leqslant i\leqslant r}}\mcal L_{0,\mathsf H,0}^{\otimes a}\otimes\mcal L_{\infty,\mathsf H,0}^{\otimes m_1}\otimes\left(\bigotimes_{i=1}^{r-1}(\mcal L_{0,\mathsf H,i}^{\otimes m_i}\otimes\mcal L_{\infty,\mathsf H,i}^{\otimes m_{i+1}})\right)\otimes\mcal L_{0,\mathsf H,r}^{\otimes m_r}\otimes\mcal L_{\infty,\mathsf H,r}^{\otimes b}.
\end{align*}

For the second equality, if $n=1$, the both sides vanish, hence we assume $n>1$. By the first equation, we have
\begin{align*}
 A_n(a,b)-A_n(a-n,b)=&\sum_{m=1}^{n-1}\sum_{k=0}^{m-1}A_{n-m}(a,k)
 \left(A_m(k,b)-\sum_{r=2}^{m}(-1)^{r-2}\right.\\
&\left.\sum_{\substack{n_1+\cdots+n_r=m\\n_i>0}}
 \quad\sum_{\substack{0\leqslant m_i<n_i+\cdots+n_r\\2\leqslant i\leqslant r}}
 \cdot A_{n_1}(k,m_2)
 \left(\prod_{i=2}^{r-1}A_{n_i}(m_i,m_{i+1})\right)
 A_{n_r}(m_r,b)\right).
 \end{align*}
By the first equation again, we have
 \begin{align*}
 &\sum_{r=2}^{m}(-1)^{r-2}
\sum_{\substack{n_1+\cdots+n_r=m\\n_i>0}}
 \quad\sum_{\substack{0\leqslant m_i<n_i+\cdots+n_r\\2\leqslant i\leqslant r}}
 A_{n_1}(k,m_2)
 \left(\prod_{i=2}^{r-1}A_{n_i}(m_i,m_{i+1})\right)
 A_{n_r}(m_r,b)\\
 &=
 A_m(k,b)-A_m(k-m,b).
 \end{align*}
Then combining these two equalities, we get the second equation.
\end{proof}

\begin{prop}\label{prp:recursion-rubber-II}
For any $n>0$ and $a,b$, we have
\[
A_n(a,b)-A_n(a-1,b-1)=\sum_{r=1}^{n-1}(-1)^{r-1}\sum_{\substack{n_0+\cdots+n_r=n\\n_j>0}}A_{n_0}(a,0)\left(\prod_{i=1}^{r-1}A_{n_i}(0,0)\right)A_{n_r}(0,b),
\]
which induce 
\[
\mcal A_{a,b}(-q)-\mcal A_{a-1,b-1}(-q)=\frac{\mcal A_{a,0}(-q)\mcal A_{0,b}(-q)}{1+F_{\infty}(-q)}.
\]
\end{prop}
\begin{proof}
By Lemma \ref{lem:cotangent-line-boundaries}, we have
\[
(\mcal L_{0,\mathsf H}^a\otimes\mcal L_{\infty,\mathsf H}^b)\otimes\left(1-\scr O\left(-\sum_{\substack{c+d=n\\c,d>0}}\mathsf D_{c,d}\right)\right)=\mcal L_{0,\mathsf H}^a\otimes\mcal L_{\infty,\mathsf H}^b-\mcal L_{0,\mathsf H}^{a-1}\otimes\mcal L_{\infty,\mathsf H}^{b-1}.
\]
Then the first equation follows from this equality and Lemma \ref{lem:virtual-sheaf-splitting}.
The second is just the sum of the first equation.
\end{proof}

\subsection{A rubber quantum difference equation}
For a variable $u$, we define
\begin{align*}
W(q,u):=1+\sum_{n\geqslant 1}q^n\chi_{\TT}\left(\Hilb^{\sim,n},\frac{\widehat{\scr O}_{\Hilb^{\sim,n},\scr O,y}^{\vir}}{1-u\mcal L_{0,\mathsf H}}\right)=1+\sum_{a\geqslant 0}u^a\mcal A_{a,0}(q),
\end{align*}
then $W(q,0)=1+F_{\infty}(q)$.
Define 
\[
P_k(q,u)=u^k+\frac{1}{1+F_{\infty}(q)}\sum_{\ell=1}^ku^{k-\ell}\mcal A_{0,\ell}(q),
\]
and define
\[
\mcal T(q,u):=\sum_{m\geqslant 1}q^m\sum_{k=0}^{m-1}A_m(k-m,0)P_k(q,u),
\]
then only finitely many $A_k(i,j)$ in each coefficient and $[q^n]\mcal T(q,u)$ is a polynomial in $u$ of degree $<n$.

\begin{thm}\label{thm:QDE}
We have the following \textsf{quantum difference equation}:
\[
W(-uq,u)=(1-\mcal T(-q,u))W(-q,u).
\]
Moreover, define $-\Log(1-\mcal T(-q,u))=\sum_{n\geqslant 1}q^n\Pi_n(u)$, then $\Pi_n(u)\in K_0^{\TT}(\mathrm{pt})_{\loc}[y^{\pm1/2},u]$ with $\deg_u\Pi_n(u)<n$ and the unique solution with initial condition $W(0,u)=1$ is
\[
W(-q,u)=\Exp\left(\sum_{n\geqslant 1}\frac{q^n\Pi_n(u)}{1-u^n}\right).
\]
In particular, $[q^n]\Log W(-q,u)$ has at most simple $u$-poles at $n$-th roots of unity.
\end{thm}
\begin{proof}
The proof is inspired by Okounkov's QDE in \cite[§8.1]{Oko17}, where the key ingredients are a shift of the degree variable and a gluing formula.

Indeed, define the full rubber series
\[
K(-q;u,v):=\sum_{n,a,b\geq0}(-q)^nu^av^bA_n(a,b)=\frac{1}{1-uv}+\sum_{a,b\geq0}u^av^b\mcal A_{a,b}(-q),
\]
where we assign $A_0(a,b)=\delta_{ab}$ for empty chain of bubbles. By Proposition \ref{prp:recursion-rubber-I}, we have 
\begin{align*}
    A_n(a,0)-\mathbf 1_{\{a\geq n\}}A_n(a-n,0)=\sum_{m=1}^{n}\sum_{k=0}^{m-1}A_{n-m}(a,k)A_m(k-m,0),
\end{align*}
which gives the shift of variable $q\mapsto uq$ after taking the sum:
\begin{align*}
W(-q,u)-W(-uq,u)&=\sum_{m\geq1}(-q)^m\sum_{k=0}^{m-1}A_m(k-m,0)
\left(u^k+\sum_{a\geq0}u^a\mathcal A_{a,k}(-q)\right)\\
&=\sum_{m\geq1}(-q)^m\sum_{k=0}^{m-1}A_m(k-m,0)\cdot [v^k]K(-q;u,v).
\end{align*}
Moreover, Proposition \ref{prp:recursion-rubber-II} is a gluing equality
\begin{center}
\newcommand{\rubberedge}[3]{
  \begin{tikzpicture}[
    x=#1,y=.78mm,
    baseline=-2.4pt,
    inner sep=0pt
  ]
    \draw[line width=.68pt]
      plot[domain=0:1,samples=97]
      (\x,{sin(1440*\x)});

    \path (0,-1.7mm);

    \foreach \t in {0,1}
      \draw[fill=white,line width=.62pt]
        (\t,0) circle[radius=.84mm];

    \node[above=1.7mm] at (0,0)
      {$\scriptstyle #2$};
    \node[above=1.7mm] at (1,0)
      {$\scriptstyle #3$};
  \end{tikzpicture}%
}
\newcommand{\zeroLeg}{(1-u\mcal L_{0,\mathsf H})^{-1}}
\newcommand{\inftyLeg}{(1-v\mcal L_{\infty,\mathsf H})^{-1}}
\resizebox{13.2cm}{!}{$\displaystyle
  (1-uv)\;
  \underbrace{
    \rubberedge{27mm}{\zeroLeg}{\inftyLeg}
  }_{K(-q;u,v)}
  \,=\,
  \underbrace{
    \rubberedge{23mm}{\zeroLeg}{1}
  }_{W(-q,u)}
  \;G^{-1}\;
  \underbrace{
    \rubberedge{23mm}{1}{\inftyLeg}
  }_{K(-q;0,v)}
$}
\end{center}
with gluing operator $G=1+F_{\infty}(-q)$ and $W(-q,u)=K(-q;u,0)$, that is, we have
\[
(1-uv)K(-q;u,v)=W(-q,u)\frac{1}{1+F_{\infty}(-q)}K(-q;0,v).
\]
This implies
\[
[v^k]K(-q;u,v)=W(-q,u)\frac{1}{1+F_{\infty}(-q)}\cdot[v^k]\frac{K(-q;0,v)}{1-uv}=W(-q,u)P_k(-q,u).
\]
Combining all of these equations with the definition of $\mcal T(-q,u)$, we obtain the desired QDE:
\[
W(-uq,u)=(1-\mcal T(-q,u))W(-q,u).
\]
Moreover, $\deg_u\Pi_n(u)<n$ follows from those for $\mcal T(-q,u)$ and the definition of $\Log$.

Finally we will solve this QDE.
Define the quantum difference operator $\sigma_uF(q,u)=F(uq,u)$, then we have
\[
(1-\sigma_u)\Log W(-q,u)=-\Log(1-\mcal T(-q,u))=\sum_{n\geqslant 1}q^n\Pi_n(u).
\]
Taking $q^n$-coefficients of both sides, we have
\[
(1-u^n)[q^n]\Log W(-q,u)=\Pi_n(u).
\]
Since $1-u^n$ is invertible, these equations prove that the coefficients of $\Log W(-q,u)$ are rational in $u$, uniquely determine them. This gives the unique solution of this QDE.
\end{proof}

\begin{nota}
One can use the same idea to give another proof of quantum differential equation as the proof of \cite[Lem.~6.6]{CZZ} in the cohomological case. Here we use the notation $W_{\infty}^{\mathrm{coh}}$ and $F_{\infty,\ell}^{\mathrm{coh}}$ defined in \cite{CZZ}.

By Lemma \ref{lem:cotangent-line-boundaries}, we have $n\psi_0=\sum_{\substack{a+b=n\\a,b>0}}b[\mathsf{D}_{a,b}]$. Hence for $\ell\geqslant 1$ we have
\begin{align*}
q\frac{\partial}{\partial q}F_{\infty,\ell}^{\mathrm{coh}}
&=\sum_{n\geqslant 1}\sum_{\substack{a+b=n\\a,b>0}}\left(q^a\int_{[\Hilb^{\sim,a}]^{\vir}_{\TT}}e_{\TT\times\bb C_m^*}(\scr O^{[a]}\otimes e^m)\psi_0^{\ell-1}\right)\left(bq^b\int_{[\Hilb^{\sim,b}]^{\vir}_{\TT}}e_{\TT\times\bb C_m^*}(\scr O^{[b]}\otimes e^m)\right)\\
&=F_{\infty,\ell-1}^{\mathrm{coh}}\cdot q\frac{\partial}{\partial q}F_{\infty,0}^{\mathrm{coh}},
\end{align*}
which is the quantum differential equation in the proof of \cite[Lem.~6.6]{CZZ}. After taking sum, we have $q\partial_qW_{\infty}^{\mathrm{coh}}=\frac{1}{s_1}W_{\infty}^{\mathrm{coh}}\cdot q\partial_qF_{\infty,0}^{\mathrm{coh}}$, which is the analogue of our quantum difference equation.
\end{nota}

\section{\texorpdfstring{$K$}{K}-theoretic Donaldson-Thomas invariant of \texorpdfstring{$\bb C^4$}{C4}}
In this section, we will use the quantum difference equation deduced from the previous section and the pole-analysis to compute the $K$-theoretic Donaldson-Thomas invariant of $\bb C^4$.

First, we collect some basic results for vertex formalism.
By \cite{CKM22}, \cite[Appendix B]{CZZ} and the sign rules computed in \cite[Prop.~4.5]{KR25}, we have
\[
\DT(\bb C^4)_{\scr O}(\mathfrak t,y;q)=\sum_{\pi\text{ solid partitions}}(-1)^{\mu_{\pi}}q^{|\pi|}[-\widetilde{\mathsf v}_{\pi}^{\DT}],
\]
where $\mu_{\pi}=\#\{(i,i,i,j)\in\pi:i<j\}$ and
\[
\widetilde{\mathsf v}_{\pi}^{\DT}
=\mathsf Z_{\pi}-y\overline{\mathsf Z_{\pi}}-\overline{\mathsf P_{123}}\mathsf Z_{\pi}\overline{\mathsf Z_{\pi}}.
\]
Here $\mathsf Z_{\pi}:=\sum_{(i,j,k,l)\in\pi}t_1^it_2^jt_3^kt_4^l$ and $\mathsf P_{123}=(1-t_1)(1-t_2)(1-t_3)$. By \cite[Prop.~1.15]{CKM22}, we have $[-\widetilde{\mathsf v}_{\pi}^{\DT}]\in\bb Q(t_1,t_2,t_3)[y^{\pm1/2}]$.
\begin{lem}\label{lem:vertex-lemmas}
We have the following properties.
\begin{enumerate}
    \item For $\pi\neq\emptyset$, we have $\operatorname{ord}_{t_it_j=1} \left([-\widetilde{\mathsf v}_{\pi}^{\mathrm{DT}}]\right)\geq1$ for any $1\leqslant i<j\leqslant 3$.
    \item If $\pi\neq\emptyset$, then $[-\widetilde{\mathsf v}_{\pi}^{\DT}]$ is bounded for $t_i\to0,\infty$ for $i=1,2,3$.
    \item We have $\widetilde{\mathsf v}_{\pi}^{\DT}|_{y=t_4}=\mathsf V^{\text{3D}}_{\pi^{\text{3D}}}$ if the subscheme correspond to $\pi$ is scheme theoretically contained in $\{x_4=0\}$, and $[-\widetilde{\mathsf v}_{\pi}^{\DT}]|_{y=t_4}=0$ otherwise.
\end{enumerate}
\end{lem}
\begin{proof}
(1) and (2) follow from \cite[Prop.~5.1]{KR25} and \cite[Lem.~5.3]{KR25}, respectively. (3) follows from \cite[Prop.~2.1]{CKM22}.
\end{proof}
Moreover, Lemma \ref{lem:vertex-lemmas}(3), the sign rule and \cite[Thm.~3.3.6]{Oko17} imply the dimension reduction formula:
\begin{equation}\label{eqn:dim-red-C3}
    \begin{aligned}
\DT(\bb C^4)_{\scr O}(\mathfrak t,t_4;-q)=\DT(\bb C^3)(-q)=\Exp\left(\frac{[t_1t_2][t_2t_3][t_1t_3]}{[t_1][t_2][t_3][\kappa^{1/2}q][\kappa^{1/2}q^{-1}]}\right),
\end{aligned}
\end{equation}
where $\kappa=t_1t_2t_3$ and 
\[
\DT(\bb C^3)(q)=1+\sum_{n>0}q^n\chi_{\TT}\left(\Hilb^n(\bb C^3),\widehat{\scr O}^{\vir}_{\Hilb^n(\bb C^3)}\right),
\]
where $\widehat{\scr O}^{\vir}_{\Hilb^n(\bb C^3)}=\scr O^{\vir}_{\Hilb^n(\bb C^3)}\otimes(\det\bb T^{\vir}_{\Hilb^n(\bb C^3)})^{-1/2}$.

\subsection{Pole analysis}\label{subsec:pole-analysis}
We have the following decomposition formula via torus localization formula.
\begin{prop}\label{prop:fundamental-torus-localization}
We have
\[
\DT(X,D)_{\scr O}=\DT(\bb C^4)_{\scr O}\cdot W(q,t_1^{-1}).
\]
\end{prop}
\begin{proof}
Consider $\bb C^*=\{t_1,t_1^{-1},1,1\}\subset\TT$, then similar as \cite[Lem.~6.5]{CZZ} we have
\[
\Hilb^n(X,D)^{\bb C^*}=\Hilb^n(\bb C^4)^{\bb C^*}\sqcup\coprod_{n_-+n_+=n,n_+>0}(\Hilb^{n_-}(\bb C^4)\times\Hilb^{\sim,n_+})^{\bb C^*}.
\]
There is an open immersion
\[
j:\Hilb^{n_-}(\bb C^4)\times\Hilb^{\sim,n_+}\subset\Hilb^n(X,D)\times_{\mcal A^n}\mcal A_0^{\dagger,n_-,n_+}
\]
and a closed immersion $i:\mcal A_0^{\dagger,n_-,n_+}\hookrightarrow\mcal A^n$.
Then the bivariant property in Proposition \ref{prp-Psi-bivariance} and Proposition \ref{rmk:two-special-cases}(2) give 
\[
j^*i^!\widehat{\scr O}^{\vir}_{\Hilb^n(X,D),\scr O,y}=\left(\widehat{\scr O}^{\vir}_{\Hilb^{n_-}(\bb C^4)}\otimes\widehat{\Lambda}_{-1}(\scr O^{[n_-]}\otimes y^{-1})\right)\boxtimes\widehat{\scr O}^{\vir}_{\Hilb^{\sim,n_+},\scr O,y}.
\]
Since node-normal contribution is $t_1\mcal L_{0,\mathsf H}^{-1}$, then push-pull formula gives the contribution 
\[
\frac{1}{\Lambda_{-1}(t_1^{-1}\mcal L_{0,\mathsf H})}=\frac{1}{1-t_1^{-1}\mcal L_{0,\mathsf H}}
\]
at rubber invariant. This gives the result.
\end{proof}

Then we have 
\begin{equation}\label{eqn:decomposition-C4}
\Log\DT(X,D)_{\scr O}(-q)=\Log \DT(\bb C^4)_{\scr O}(-q)+\Log W(-q,t_1^{-1}).
\end{equation}
Hence in order to determine $\DT(\bb C^4)_{\scr O}$, we just need to determine $\DT(X,D)_{\scr O}$ and $W(q,t_1^{-1})$.

\begin{lem}\label{lem:pole-Hilb-Chow}
We have the following pole result.
\begin{enumerate}
    \item The poles of $[q^n]\DT(X,D)_{\scr O}(-q)$ and $[q^n]\Log\DT(X,D)_{\scr O}(-q)$ are contained in
    \[
    \bigcup_{r=1}^n\left(\{t_2^r=1\}\cup\{(t_1t_2)^r=1\}\cup\{t_3^r=1\}\cup\{t_4^r=1\}\right).
    \]
    \item The poles of $A_n(a,b)$ are contained in
    \[
    \bigcup_{r=1}^n\left(\{(t_1t_2)^r=1\}\cup\{t_3^r=1\}\cup\{t_4^r=1\}\right).
    \]
\end{enumerate}
\end{lem}
\begin{proof}
For (1), consider the composition of the contraction of bubbles, Hilbert-Chow morphism with natural projection as $X=\mathrm{Bl}_0\bb C^2\times\bb C^2\to\bb C^4$:
\[
P_n:\Hilb^n(X,D)\to\Sym^nX\to\Sym^n\bb C^4\to\bigoplus_{r=1}^n\bb C^4,
\]
which is a proper equivariant morphism.
Here the $\TT$-action on the $r$-th $\bb C^4$ here is $t_2^r,(t_1t_2)^r,t_3^r,t_4^r$ and the final map is given by 
\[
\{(x_i,y_i,z_i,w_i)\}\mapsto\bigoplus_{r=1}^n\left(\sum_ix_i^r,\sum_iy_i^r,\sum_iz_i^r,\sum_iw_i^r\right).
\]
By Proposition \ref{rmk:two-special-cases}(1), we have $\widehat{\scr O}^{\vir}_{\Hilb^n(X,D),\scr O,y}\in K_0^{\TT}(\Hilb^n(X,D))[y^{\pm1/2}]$ of non-localized class, then 
\[P_{n,*}\widehat{\scr O}^{\vir}_{\Hilb^n(X,D),\scr O,y}=p_n\cdot[\scr O]\in K_0^{\TT}\left(\bigoplus_{r=1}^n\bb C^4\right)[y^{\pm1/2}],
\]
where $p_n\in K_0^{\TT}(\mathrm{pt})[y^{\pm1/2}]$ is a Laurent polynomial.
Then
\[
[q^n]\DT(X,D)_{\scr O}(-q)=(-1)^np_n\cdot\chi_{\TT}\left(\bigoplus_{r=1}^n\bb C^4,\scr O\right)=\frac{(-1)^np_n}{\Lambda_{-1}\left(T_{0}\bigoplus_{r=1}^n\bb C^4\right)^{\vee}}.
\]
Then the result follows by this and the following coefficient formula
\[
[q^n]\Log(G)=\sum_{d|n}\frac{\mu(d)}{d}\Phi_d\left([q^{n/d}]\log(G)\right).
\]

For (2), in this case, we have $\mcal R^{\sim}\cong\mcal C_{0,2}\times\bb C^3$. Define
\[
\rho_n:\Hilb^{\sim,n}\to\Sym^n\bb C^3
\]
by $[Z]\mapsto\sum_{p\in|Z|}\mathrm{length}(\scr O_{Z,p})[\mathrm{pr}_{\bb C^3}(p)]$ which is equivariant. We claim it is proper. Indeed, we have a natural compactification with cartesian diagram
\[\begin{tikzcd}
	{\Hilb^{\sim,n}} & {\Sym^n\bb C^3} \\
	{\Hilb^{\sim,n}(\bb P^3\times\bb P^1,\bb P^3\times\{0,\infty\})} & {\Sym^n\bb P^3}
	\arrow["{\rho_n}", from=1-1, to=1-2]
	\arrow[hook, from=1-1, to=2-1]
	\arrow["\square"{description}, draw=none, from=1-1, to=2-2]
	\arrow[hook, from=1-2, to=2-2]
	\arrow["{\overline{\rho}_n}", from=2-1, to=2-2]
\end{tikzcd}\]
which proves $\rho_n$ is proper.
Then we can consider 
\[
\Hilb^{\sim,n}\to\Sym^n\bb C^3\to\bigoplus_{r=1}^n\bb C^3
\]
which is proper and equivariant where $\TT$-action on the $r$-th $\bb C^3$ given by $(t_1t_2)^r,t_3^r,t_4^r$. Then the result follows from the similar arguments in (1).
\end{proof}

Then we can prove the following result.

\begin{prop}\label{prp:poles-t_i^n=1}
For $n>0$, the only possible poles of $[q^n]\Log\DT(\bb C^4)_{\scr O}(-q)$ are at $t_i^n=1$ for $1\leqslant i\leqslant 4$. Along each $t_i=\zeta$ for $\zeta^n=1$, the order of pole $\leqslant1$.
\end{prop}
\begin{proof}
By Eqn. \eqref{eqn:decomposition-C4} and Theorem \ref{thm:QDE}, we have
\[
[q^n]\Log\DT(\bb C^4)_{\scr O}(-q)=[q^n]\Log\DT(X,D)_{\scr O}(-q)-\frac{\Pi_n(t_1^{-1})}{1-t_1^{-n}}.
\]
Note that the definition of $\Pi_n(u)$, Theorem \ref{thm:QDE} and Lemma \ref{lem:pole-Hilb-Chow}(2) also imply $\Pi_n(t_1^{-1})$ only has poles contained in
\[
    \bigcup_{r=1}^n\left(\{(t_1t_2)^r=1\}\cup\{t_3^r=1\}\cup\{t_4^r=1\}\right).
\]
Applying Lemma \ref{lem:pole-Hilb-Chow} to the other two invariants imply that the only possible poles of $[q^n]\Log\DT(\bb C^4)_{\scr O}(-q)$ are at
\[
t_1^n=1,t_2^s=1,(t_1t_2)^s=1,t_3^s=1,t_4^s=1,\quad1\leqslant s\leqslant n.
\]
Then along each $t_1=\zeta$ for $\zeta^n=1$, the order of pole $\leqslant 1$.
As $t_i$ are symmetric to each other, there are no poles at $(t_1t_2)^s=1$.
Then the result follows from symmetry again.
\end{proof}

Finally, we consider the pole at $t_1=\zeta$ for $\zeta\neq1$.

\begin{lem}\label{lem:poles-R-zeta-bounded}
For $\zeta^n=1$, define
\[
R_{\zeta}(t_2,t_3,t_4;y):=\left.\left((1-t_1^{-n})\left([q^n]\Log\DT(\bb C^4)_{\scr O}(-q)\right)\right)\right|_{t_1=\zeta}
\]
in $\bb Q(\zeta)(t_2,t_3)[y^{\pm1/2}]$ with $t_4=(\zeta t_2t_3)^{-1}$. Then $R_{\zeta}$ is bounded for each $t_2,t_3\to0,\infty$.
\end{lem}
\begin{proof}
Denote $\mcal L_n:=[q^n]\Log\DT(\bb C^4)_{\scr O}(-q)$, then by definition, we have
\[
\mcal L_n=\sum_{d|n}\frac{\mu(d)}{d}\sum_{r=1}^{n/d}\frac{(-1)^{r-1}}{r}\sum_{\substack{n_1+\cdots+n_r=n/d\\n_i>0}}\prod_{j=1}^r\Phi_d([q^{n_j}]\DT(\bb C^4)(-q)).
\]
Hence by Lemma \ref{lem:vertex-lemmas}(2), $\mcal L_n$ is bounded if $t_2\to0,\infty$.

By Proposition \ref{prp:poles-t_i^n=1}, there exists $N_n\in\bb Q[t_1^{\pm1},t_2^{\pm1},t_3^{\pm1},y^{\pm1/2}]$ such that 
\[
\mcal L_n=\frac{N_n(t_1,t_2,t_3;y)}{(1-t_1^n)(1-t_2^n)(1-t_3^n)(1-(t_1t_2t_3)^{-n})}.
\]
Write $N_n=\sum_{j\in\bb Z}c_j(t_1,t_3;y)t_2^j$ with finitely many $c_j$. Moreover, we have
\[
(1-t_2^n)(1-(t_1t_2t_3)^{-n})\sim\left\{\begin{aligned}
    &-t_2^n,&t_2\to\infty,\\
    &-(t_1t_3)^{-n}t_2^{-n},&t_2\to0.
\end{aligned}\right.
\]
Combining this with the boundedness, we know that $c_j=0$ for $j>n$ and $j<-n$. Hence $N_n=\sum_{-n\leqslant j\leqslant n}c_j(t_1,t_3;y)t_2^j$. Therefore, we have
\[
R_{\zeta}=-\frac{\sum_{-n\leqslant j\leqslant n}c_j(\zeta,t_3;y)t_2^j}{(1-t_3^n)(1+t_3^{-n}-t_2^n-t_2^{-n}t_3^{-n})}.
\]
Hence \[
\lim_{t_2\to\infty}R_{\zeta}=\frac{c_n(\zeta,t_3;y)}{1-t_3^n},\quad \lim_{t_2\to0}R_{\zeta}=\frac{t_3^nc_{-n}(\zeta,t_3;y)}{1-t_3^n}.
\]
Similar to $t_3$. These prove the claim.
\end{proof}

\begin{lem}\label{lem:poles-c-zero}
For $\zeta,\eta$ such that $\zeta^n=\eta^n=1$, define
\[
C_{\zeta,\eta}(t_3,t_4;y):=\left.\left((1-t_1^{-n})(1-t_2^{-n})\left([q^n]\Log\DT(\bb C^4)_{\scr O}(-q)\right)\right)\right|_{t_1=\zeta,t_2=\eta},
\]
with $t_4=(\zeta\eta t_3)^{-1}$. Then $C_{\zeta,\eta}(t_3,t_4;y)=0$ for any $\zeta,\eta$.
\end{lem}
\begin{proof}
Note that by Eqn. \eqref{eqn:decomposition-C4} and Theorem \ref{thm:QDE}, we have
\[
R_{\zeta}=-\Pi_n(\zeta^{-1})|_{t_1=\zeta}.
\]
Note that $\Pi_n$ is a rubber invariant, hence the symmetry of rubber invariants, we have $R_{\zeta}(t_2,t_3,t_4;y)=R_{\zeta}(\zeta^{-1}t_3,\zeta t_2,t_4;y)$. By symmetry from $\bb C^4$, we have $R_{\zeta}(\zeta^{-1}t_3,\zeta t_2,t_4;y)=R_{\zeta}(\zeta t_2,\zeta^{-1}t_3,t_4;y)$. Hence we have
\[
R_{\zeta}(t_2,t_3,t_4;y)=R_{\zeta}(\zeta^k t_2,\zeta^{-k}t_3,t_4;y)
\]
for any $k\in\bb Z$. Since
\[
C_{\zeta,\eta}(t_3;y)=\frac{N_n(\zeta,\eta,t_3;y)}{(1-t_3^n)(1-t_3^{-n})}.
\]
Then we have $C_{\zeta,\eta}(t_3;y)=C_{\eta,\zeta}(t_3;y)$ and $C_{\zeta,\eta}(t_3;y)=C_{\zeta,\zeta^k\eta}(\zeta^{-k}t_3;y)$ for any $k\in\bb Z$.

By Lemma \ref{lem:vertex-lemmas}(1), we know that $(t_1t_2-1)|N_n$, which induce $C_{\kappa,\kappa^{-1}}(t_3;y)=0$ for any $\kappa^n=1$. Hence let $\rho$ be a primitive $n$-th root of unity and let $\zeta=\rho^a$ and $\eta=\rho^b$. If $(a,b)=(0,0)$ then the result holds. Otherwise, the Euclidean algorithm and two equalities of $C_{\zeta,\eta}(t_3;y)$ prove that $C_{\zeta,\eta}(t_3;y)=C_{\rho^g,1}(\varpi t_3;y)=C_{\rho^g,\rho^{-g}}(\rho^g\varpi t_3;y)=0$ for $g=\gcd(a,b)$, where $\varpi$ is a product of roots of unity.
Then result follows.
\end{proof}

\begin{prop}\label{prp:poles-only-t_i=1}
The only possible poles of $[q^n]\Log\DT(\bb C^4)_{\scr O}(-q)$ lie along $t_i=1$, each has order at most $1$, that is, we have
\[[q^n]\Log\DT(\bb C^4)_{\scr O}(-q)=\frac{\widetilde{N}_n(\mathfrak t,y^{1/2})}{[t_1][t_2][t_3][t_4]}\]
for $\widetilde{N}_n(\mathfrak t,y^{1/2})\in \bb Q[t_1^{\pm1},...,t_4^{\pm1},y^{\pm1/2}]/(t_1t_2t_3t_4-1)$.
\end{prop}
\begin{proof}
By Lemma \ref{lem:poles-c-zero}, we have $((1-t_2^{-n})R_{\zeta})|_{t_2=\eta}=C_{\zeta,\eta}(t_3;y)=0$. Hence $R_{\zeta}$ is regular at $t_2=\eta$. By symmetry, so is $t_3$. Therefore 
\[
R_{\zeta}\in\bb Q(\zeta)[t_2^{\pm1},t_3^{\pm1},y^{\pm1/2}].
\]
By Lemma \ref{lem:poles-R-zeta-bounded}, we have $R_{\zeta}(y)\in\bb Q(\zeta)[y^{\pm1/2}]$. This holds for any $\zeta^n=1$, including $\zeta=1$.

Now we let $\zeta\neq1$, note that $[q^n]\Log\DT(\bb C^3)(-q)$ is regular along $t_1=\zeta\neq1$. By Eqn. \eqref{eqn:dim-red-C3}, this shows $R_{\zeta}(t_4)=0$. As $t_4$ varies freely, we have $R_{\zeta}=0$. By symmetry again, this proves that the only possible simple poles of $[q^n]\Log\DT(\bb C^4)_{\scr O}(-q)$ at $t_i=1$ for $i=1,...,4$. The result follows.
\end{proof}

\begin{nota}
Hence we use K-theoretic relative DT-theory, degeneration formula, quantum difference equation and pole-analysis to deduce Proposition \ref{prp:poles-only-t_i=1}, which is \cite[Cor.~3.15]{KR25} where the authors use factorization sequences as in \cite{Oko17}.
\end{nota}

\subsection{\texorpdfstring{$K$}{K}-theoretic Donaldson-Thomas invariant of \texorpdfstring{$\bb C^4$}{C4}}

Finally we can give the result.

\begin{thm}\label{thm:DT-C4}
We have
\[
\DT(\bb C^4)_{\scr O}(\mathfrak t,y;-q)
=\Exp\left(
 \frac{[t_1t_2][t_1t_3][t_2t_3][y]}
 {[t_1][t_2][t_3][t_4]\,
 [y^{1/2}q][y^{1/2}q^{-1}]}\right).
\]
\end{thm}
\begin{proof}
By Lemma \ref{lem:vertex-lemmas} and Proposition \ref{prp:poles-only-t_i=1}, we have
\[
[q^n]\Log\DT(\bb C^4)_{\scr O}(-q)=\frac{[t_1t_2][t_1t_3][t_2t_3][y]}{[t_1][t_2][t_3][t_4]}h_n(t_1,t_2,t_3;y)
\]
for $h_n(t_1,t_2,t_3;y)\in\bb Q[t_1^{\pm1},t_2^{\pm1},t_3^{\pm1},y^{\pm1/2}]$. By Lemma \ref{lem:vertex-lemmas}(2), we know that the left hand side is bounded if $t_1\to0,\infty$. Similar to $\frac{[t_1t_2][t_1t_3][t_2t_3][y]}{[t_1][t_2][t_3][t_4]}$. Hence so is $h_n(t_1,t_2,t_3;y)$. By symmetry, this is true for $t_1,t_2,t_3$. As it is a Laurent polynomial, this proves $h_n=h_n(y)\in\bb Q[y^{\pm1/2}]$.

Using Eqn. \eqref{eqn:dim-red-C3}, we have
\[
[q^n]\Log\DT(\bb C^4)_{\scr O}(\mathfrak t,t_4;-q)=[q^n]\Log\DT(\bb C^3)(-q)=-\frac{[t_1t_2][t_1t_3][t_2t_3][\kappa^n]}{[t_1][t_2][t_3][\kappa]}.
\]
Hence $h_n(t_4)=-\frac{[t_4^n]}{[t_4]}$. Therefore $h_n(y)=-\frac{[y^n]}{[y]}$. Then the result follows.
\end{proof}

Now we let
\[
H(y,q):=\frac{[y]}{[y^{1/2}q][y^{1/2}q^{-1}]}=-\sum_{n\geqslant 1}[y^n]q^n.
\]
Here we give some corollaries which will be used later.

\begin{coro}\label{cor:cor-of-C4-rubber-relative}
We have the following equalities.
\begin{enumerate}
    \item The rubber invariants are 
    \[W(-q,u)=\Exp\left(\frac{H(y,q)}{1-u}\right)\] 
    and $1+F_{\infty}(-q)=W(-q,0)=\Exp\left(H(y,q)\right)$.
    \item The relative invariant is 
    \[\DT(X,D)_{\scr O}(-q)=\Exp\left(H(y,q)\left(\mathfrak s-1\right)\right)\]
    for $\mathfrak s:=\sum_{i=2}^4\frac{1}{1-t_i}$.
\end{enumerate}
\end{coro}
\begin{proof}
We have
\[
[q^n]\Log\DT(X,D)_{\scr O}(-q)=[q^n]\Log\DT(\bb C^4)_{\scr O}(-q)+\frac{\Pi_n(t_1^{-1})}{1-t_1^{-n}}.
\]
By Lemma \ref{lem:pole-Hilb-Chow}(1), $[q^n]\Log\DT(X,D)_{\scr O}(-q)$ has no pole at $t_1=\zeta$ for any $\zeta^n=1$. By Theorem \ref{thm:DT-C4}, $[q^n]\Log\DT(\bb C^4)_{\scr O}(-q)$ has no pole at $t_1=\zeta$ for any $\zeta^n=1$ and $\zeta\neq1$. This shows that
\[
\Pi_n(\zeta^{-1})=0
\]
if $\zeta\neq1$. As inversion permutes the non-trivial $n$-th roots of unity, we have $1+u+\cdots+u^{n-1}|\Pi_n(u)$. By Theorem \ref{thm:QDE}, we know that $\deg_u\Pi_n(u)<n$. Hence we have
\[
\Pi_n(u)=\frac{\Pi_n(1)}{n}(1+u+\cdots+u^{n-1}).
\]
At $t_1=1$, we have 
\[0=\lim_{t_1\to1}(1-t_1^{-1})[q^n]\Log\DT(X,D)_{\scr O}(-q)=-[y]h_n(y)+\frac{\Pi_n(1)}{n}.\]
Hence $\Pi_n(u)=[y]h_n(y)(1+u+\cdots+u^{n-1})$. Hence we have
\[
[q^n]\Log W(-q,u)=\frac{[y]h_n(y)}{1-u},
\]
this proves (1). Finally (2) follows from (1) and Theorem \ref{thm:DT-C4}.
\end{proof}

\begin{coro}\label{cor:F-infty-rho}
Write $\rho\geqslant 1$, consider $X^{(\rho)}:=\bigsqcup_{e=1}^{\rho}X$ and $D^{(\rho)}:=\bigsqcup_{e=1}^{\rho}D$. Define
\begin{align*}
&\DT(X^{(\rho)},D^{(\rho)})_{\scr O}(q)=1+\sum_{n\geqslant 1}q^n\chi_{\TT}\left(\Hilb^{n}(X^{(\rho)},D^{(\rho)}),\widehat{\scr O}^{\vir}_{\Hilb^{n}(X^{(\rho)},D^{(\rho)}),\scr O,y}\right),\\
&F_{\infty,\rho}(q):=\sum_{n\geqslant 1}q^n\chi_{\TT}\left(\Hilb^{\sim,n}(D^{(\rho)}\times\bb P^1,D^{(\rho)}\times\{0,\infty\}),\widehat{\scr O}^{\vir}_{\Hilb^{\sim,n}(D^{(\rho)}\times\bb P^1,D^{(\rho)}\times\{0,\infty\}),\scr O,y}\right).
\end{align*}
Then we have
\begin{align*}
&\DT(X^{(\rho)},D^{(\rho)})_{\scr O}(-q)=\Exp\left(\rho H(y,q)\left(\mathfrak s-1\right)\right)=(\DT(X,D)_{\scr O}(-q))^{\rho},\\
&1+F_{\infty,\rho}(-q)=\Exp\left(\rho H(y,q)\right)=(1+F_{\infty}(-q))^{\rho}.
\end{align*}
\end{coro}
\begin{proof}
This follows from the similar way of the proofs of \S\ref{sec:QDE}, \S\ref{subsec:pole-analysis} and Corollary \ref{cor:cor-of-C4-rubber-relative} and we omit the proof. Note that $\DT(X^{(\rho)},D^{(\rho)})_{\scr O}$ and $F_{\infty,\rho}$ can not be computed directly from $\DT(X,D)_{\scr O}$ and $F_{\infty}$, as during the expansion, the different components expand simultaneously.
\end{proof}

\subsection{\texorpdfstring{$K$}{K}-theoretic Donaldson-Thomas invariants of local toric Calabi-Yau \texorpdfstring{$4$}{4}-folds}

\begin{thm}\label{thm:KthDT-local-toric-2}
Let $X=\Tot(\omega_Y)$ for any smooth quasi-projective toric threefold $Y$,
consider $\mathbf T=\{t_1t_2t_3t_4=1\}\subset(\bb C^*)^4$
acting canonically on it. Pick any $\mathbf T$-equivariant line bundle $\scr L$, then we have
\[
\DT(X)_{\scr L}(\mathfrak t,y;-q)
 =\Exp\left(
 \chi_{\TT}\left(
 X,\frac{q(T_X-T_X^\vee)\bigl((\scr L\otimes y^{-1})^{1/2}
                   -(\scr L\otimes y^{-1})^{-1/2}\bigr)}
        {\bigl(1-q(\scr L\otimes y^{-1})^{1/2}\bigr)
         \bigl(1-q(\scr L\otimes y^{-1})^{-1/2}\bigr)}\right)\right).
\]
\end{thm}
\begin{proof}
We only need to prove the compatibility of orientations, generalize those of \cite[Prop.~3.6]{Liu25}. Let $p:X\to Y$ and $Y^{\TT}=\{y_a\}_{a\in A}$ with toric charts $V_a\ni y_a$. Let $U_a:=p^{-1}(V_a)=\Tot(\omega_{V_a})$ with $X^{\TT}=\{x_a=(y_a,0)\}_{a\in A}$. 

Note that by \cite[Eqn.~(6)(7)]{Liu25}, we only need to consider orientation induced by moduli stack of zero-dimensional sheaves. Let $\scr O_Z=\bigoplus_a\scr O_{Z_a}$ for a torus-fixed subscheme where each $Z_a$ is supported on $x_a$. Write $\bb V:=\mathbf R\mathrm{Hom}_Y(p_*\scr O_Z,p_*\scr O_Z)[1]$, $\bb D:=\mathbf R\mathrm{Hom}_X(\scr O_Z,\scr O_Z)[1]$ with $\bb V_a:=\mathbf R\mathrm{Hom}_{V_a}(p_*\scr O_{Z_a},p_*\scr O_{Z_a})[1]$ and $\bb D_a:=\mathbf R\mathrm{Hom}_{U_a}(\scr O_{Z_a},\scr O_{Z_a})[1]$. Hence we have restriction maps $c:\bb V\cong\bigoplus_a\bb V_a$ and $b:\bb D\cong\bigoplus_a\bb D_a$ with compatible spectral constructions with Serre dualities:
\[\begin{tikzcd}
	{\bb V^{\vee}[-2]} & {\bb D} & {\bb V} \\
	{\bigoplus_a\bb V_a^{\vee}[-2]} & {\bigoplus_a\bb D_a} & {\bigoplus_a\bb V_a}
	\arrow[from=1-1, to=1-2]
	\arrow["{(c^{-1})^{\vee}[-2]}", from=1-1, to=2-1]
	\arrow[from=1-2, to=1-3]
	\arrow["b", from=1-2, to=2-2]
	\arrow["c", from=1-3, to=2-3]
	\arrow[from=2-1, to=2-2]
	\arrow[from=2-2, to=2-3]
\end{tikzcd}\]
Let $e:\det\bb D\cong\det\bb V^{\vee}\otimes\det\bb V\xrightarrow{\mathrm{ev}}\bb C$ and $e_a:\det\bb D_a\cong\det\bb V^{\vee}_a\otimes\det\bb V_a\xrightarrow{\mathrm{ev}}\bb C$ be the induced evaluation maps, then since $\rank\bb V_a=0$, we have
\[
e=\left(\bigotimes_ae_a\right)\circ\det b.
\]
As $\rank\bb V=0$, we have $\det b(o_F)=\bigotimes_ao_{F_a}$. 

Finally, we just need to compare $o_{F_a}$ with standard orientation of $\bb C^4$, where there is a coordinate change between them. Consider
\[\begin{tikzcd}
	{U_a=\Tot(\omega_{V_a})} & {\bb C^4=\Tot(\omega_{\bb C^3})} \\
	{V_a} & {\bb C^3}
	\arrow["{\Phi_a,\cong}", from=1-1, to=1-2]
	\arrow["{p_a}", from=1-1, to=2-1]
	\arrow["{\mathrm{pr}}", from=1-2, to=2-2]
	\arrow["{\varphi_a,\cong}", from=2-1, to=2-2]
\end{tikzcd}\]
where the right column has standard coordinates with $\Phi_a(x,\eta)=(\varphi_a(x),(d\varphi_a^{-1})^*\eta)$ which preserves Calabi-Yau volume forms. Write $F_a^{\mathrm{std}}:=\Phi_{a,*}\scr O_{Z_a}$ and $G_a^{\mathrm{std}}:=\mathrm{pr}_*\Phi_{a,*}\scr O_{Z_a}$, by construction of $\Phi_a$, we have the following commutative diagram of spectral resolutions
\[\begin{tikzcd}
	0 & {\Phi_{a,*}p_a^*(p_{a,*}\scr O_{Z_a}\otimes\omega_{V_a}^{-1})} & {\Phi_{a,*}p_a^*p_{a,*}\scr O_{Z_a}} & {\Phi_{a,*}\scr O_{Z_a}} & 0 \\
	0 & {\mathrm{pr}^*(G_a^{\mathrm{std}}\otimes\omega_{\bb C^3}^{-1})} & {\mathrm{pr}^*(G_a^{\mathrm{std}})} & {F_a^{\mathrm{std}}} & 0
	\arrow[from=1-1, to=1-2]
	\arrow[from=1-2, to=1-3]
	\arrow["\cong", from=1-2, to=2-2]
	\arrow[from=1-3, to=1-4]
	\arrow["\cong", from=1-3, to=2-3]
	\arrow[from=1-4, to=1-5]
	\arrow["{=}", from=1-4, to=2-4]
	\arrow[from=2-1, to=2-2]
	\arrow[from=2-2, to=2-3]
	\arrow[from=2-3, to=2-4]
	\arrow[from=2-4, to=2-5]
\end{tikzcd}\]
This induces
\[\begin{tikzcd}
	{\bb V_a^{\vee}[-2]} & {\bb D_a} & {\bb V_a} \\
	{\bb V_a^{\mathrm{std},\vee}[-2]} & {\bb D_a^{\mathrm{std}}} & {\bb V_a^{\mathrm{std}}}
	\arrow[from=1-1, to=1-2]
	\arrow["{(\gamma_a^{-1})^{\vee}[-2],\cong}", from=1-1, to=2-1]
	\arrow[from=1-2, to=1-3]
	\arrow["{\beta_a,\cong}", from=1-2, to=2-2]
	\arrow["{\gamma_a,\cong}", from=1-3, to=2-3]
	\arrow[from=2-1, to=2-2]
	\arrow[from=2-2, to=2-3]
\end{tikzcd}\]
which proves\[
\det\beta_a(o_{F_a})\cong o_{F_a^{\mathrm{std}}}^{{\mathrm{std}}}.
\]
Then the result follows. 
\end{proof}

\section{\texorpdfstring{$K$}{K}-theoretic log Donaldson-Thomas invariant of local curves}
Let $C$ be a smooth connected projective curve of genus $g$, with distinct points $p_1,...,p_r$. Let $L_i\in\mathrm{Pic}(C)$ for $i=1,2,3$ such that $L_1\otimes L_2\otimes L_3\cong\omega_C(p_1+\cdots+p_r)$. Consider
\[
X:=\Tot_C(L_1\oplus L_2\oplus L_3),\quad D=\bigsqcup_{j=1}^rX|_{p_j}.
\]
Consider $\TT=\{(t_2,t_3,t_4)\in(\bb C^*)^3:t_2t_3t_4=1\}$ acting on fibres canonically. For orientation, let $U=\Tot_C(L_1\oplus L_2)$ and $S=\bigsqcup_{j=1}^rU|_{p_j}$, then
\[
X=\Tot(\omega_U(S)),\quad D=\Tot(\omega_S).
\]
Let $\scr L\in\mathrm{Pic}(C)$, in this section, we will use the degeneration formula to compute $\DT(X,D)_{\scr L}$.

\subsection{\texorpdfstring{$K$}{K}-theoretic degeneration formula for local curves}

\begin{prop}\label{prp:K-th-degeneration-local-curves}
Consider a simple degeneration from $C$ to $C_-\cup C_+$ such that $C_-\cap C_+$ consists of $\rho$ distinct points and $\scr L$ degenerates to $\scr L_-,\scr L_+$ and $L_i$ degenerate to $L_{i,-},L_{i,+}$ for $i=1,2$, and $L_{3,\pm}$ are determined by these and log relative differential module. Write 
\[
X_{\pm}:=\Tot_{C_{\pm}}(L_{1,\pm}\oplus L_{2,\pm}\oplus L_{3,\pm}).
\]
Let the gluing divisor be $\Sigma:=\bigsqcup_{e=1}^{\rho}\Sigma_e$ for $\Sigma_e\cong\bb C^3$.
Let $p_1,...,p_r$ degenerate to $p_1,...,p_{r_-}$ on $C_-$ and $p_{r_-+1},...,p_{r_-+r_+}$ on $C_+$, we denote $D_-=\bigsqcup_{j=1}^{r_-}X_-|_{p_j}$ and $D_+=\bigsqcup_{j=r_-+1}^{r_-+r_+}X_+|_{p_j}$   we have
\[
\DT(X,D)_{\scr L}=\frac{\DT(X_-,D_-\sqcup\Sigma)_{\scr L_-}\cdot \DT(X_+,D_+\sqcup\Sigma)_{\scr L_+}}{(1+F_{\infty})^{\rho}},
\]
where $F_{\infty}$ be the rubber invariants used at the previous section.
\end{prop}
\begin{proof}
We first consider the case $D=\emptyset$. Write $\pi:\mcal X\to\bb A^1$ be such family with family insertion-line bundle $\mcal L$ and consider the corresponding stack of expanded degeneration $\mcal C^n$, then we have the family Hilbert stack of points
\[
\Hilb^n(\mcal X/\bb A^1)\to\mcal C^n\to\bb A^1.
\]
Therefore, by Proposition \ref{prp-Psi-bivariance}, we have
\[
i_t^!\widehat{\scr O}^{\vir}_{\Hilb^n(\mcal X/\bb A^1),\mcal L,y}=\widehat{\scr O}^{\vir}_{\Hilb^n(\mcal X/\bb A^1)_t,\mcal L_t,y}
\]
for $i_t:\{t\}\hookrightarrow\bb A^1$. Now we consider the special fiber.

Over $\Hilb^n(\mcal X/\bb A^1)_0\to\mcal C^n_0$, we have decomposition
\[
\mcal C^n_0=\bigcup_{a=0}^n\mcal C_0^{\dagger,(a,n-a)}.
\]
For $a,b\geqslant 0$ and $\mathbf m=(m_1,...,m_k)$ of $m_j>0$ such that $a+b+\sum_jm_j=n$, consider
\[
\mcal C_0^{\dagger,(a,\mathbf m,b)}:=\bigcap_{h=0}^k\mcal C_0^{\dagger,(a+\sum_{j=1}^hm_j,b+\sum_{j=h+1}^km_j)}\xhookrightarrow{i_{a,\mathbf m,b}}\mcal C_0^n.
\]
Then we have canonical isomorphism and cartesian diagram:
\[\begin{tikzcd}
	{\Hilb^a(X_-,\Sigma)\times\prod_{j=1}^k\Hilb^{\sim,m_j}(\Sigma\times\bb P^1,\Sigma\times\{0,\infty\})\times\Hilb^b(X_+,\Sigma)} & {\Hilb^n(\mcal X/\bb A^1)_0} \\
	{\mcal C_0^{\dagger,(a,\mathbf m,b)}\cong\mcal A^a\times\prod_{j=1}^k\mcal A^{\sim,m_j}\times\mcal A^{b}} & {\mcal C_0^n}
	\arrow["{j_{a,\mathbf m,b}}", hook, from=1-1, to=1-2]
	\arrow[from=1-1, to=2-1]
	\arrow["\square"{description}, draw=none, from=1-1, to=2-2]
	\arrow[from=1-2, to=2-2]
	\arrow["{i_{a,\mathbf m,b}}", hook, from=2-1, to=2-2]
\end{tikzcd}\]
Then we have
\begin{align*}
i_0^!\widehat{\scr O}^{\vir}_{\Hilb^n(\mcal X/\bb A^1),\mcal L,y}&=\sum_{k=0}^n(-1)^k\sum_{\substack{a+b+m_1+\cdots+m_k=n\\a,b\geqslant 0,m_j>0}}(j_{a,\mathbf m,b})_*\left(\widehat{\scr O}^{\vir}_{\Hilb^a(X_-,\Sigma),\scr L_-,y}\boxtimes\right.\\
&\qquad\left.\bigboxtimes_{j=1}^k\left(\widehat{\scr O}^{\vir}_{\Hilb^{\sim,m_j}(\Sigma\times\bb P^1,\Sigma\times\{0,\infty\}),\scr O,y}\right)\boxtimes\widehat{\scr O}^{\vir}_{\Hilb^b(X_+,\Sigma),\scr L_+,y}\right).
\end{align*}
Taking localized Euler characteristics and summing all degrees, we have
\begin{align*}
\DT(X,\emptyset)_{\scr L}&=\DT(X_-,\Sigma)_{\scr L_-}\DT(X_+,\Sigma)_{\scr L_+}\sum_{k\geqslant 0}(-F_{\infty,\rho})^k\\
&=\frac{\DT(X_-,\Sigma)_{\scr L_-}\cdot \DT(X_+,\Sigma)_{\scr L_+}}{1+F_{\infty,\rho}}=\frac{\DT(X_-,\Sigma)_{\scr L_-}\cdot \DT(X_+,\Sigma)_{\scr L_+}}{(1+F_{\infty})^{\rho}}.
\end{align*}
Here we use Corollary \ref{cor:F-infty-rho}.

For general $D$, we first define the Calabi-Yau $4$-fold:
\[
\widetilde{X}:=\Tot_C\left(L_1(-p_1-\cdots-p_r)\oplus L_2\oplus L_3\right).
\]
The deformation to normal cone $C\rightsquigarrow C\cup_{\{p_1,...,p_r\}}\bigsqcup_{j=1}^r\bb P^1$
induces $\widetilde X\rightsquigarrow X\cup_{D_{\mathrm{pre}}^{(r)}}X_{\mathrm{pre}}^{(r)}$. By the case for empty boundary and Corollary \ref{cor:F-infty-rho}, we have
\begin{equation}\label{eqn:degeneration-tilde-X-pre}
    \DT(\widetilde{X})_{\scr L}=\DT(X,D)_{\scr L}\left(\frac{\DT(X_{\mathrm{pre}}^{(r)},D_{\mathrm{pre}}^{(r)})_{\scr O}}{1+F_{\infty,r}}\right)=\DT(X,D)_{\scr L}\left(\frac{\DT(X_{\mathrm{pre}},D_{\mathrm{pre}})_{\scr O}}{1+F_{\infty}}\right)^r,
\end{equation}
where $(X_{\mathrm{pre}},D_{\mathrm{pre}})$ is $(X,D)$ in \S\ref{subsec:pole-analysis}.

Further we define
\[
\widetilde{X}_{-}:=\Tot_{C_{-}}\left(L_{1,-}(-p_1-...-p_{r_-})\oplus L_{2,-}\oplus L_{3,-}\right),\quad 
\]
similar for $\widetilde{X}_{+}$ using $p_{r_-+1},...,p_{r_-+r_+}$. Then we have degeneration $\widetilde X\rightsquigarrow \widetilde{X}_{-}\cup_{\Sigma}\widetilde{X}_{+}$, using the formula we have proved with empty boundary and Eqn. \eqref{eqn:degeneration-tilde-X-pre}, we have
\[
\DT(X,D)_{\scr L}\left(\frac{\DT(X_{\mathrm{pre}},D_{\mathrm{pre}})_{\scr O}}{1+F_{\infty}}\right)^r=\DT(\widetilde X,\emptyset)_{\scr L}=\frac{\DT(\widetilde{X}_-,\Sigma)_{\scr L_-}\cdot \DT(\widetilde{X}_+,\Sigma)_{\scr L_+}}{(1+F_{\infty})^{\rho}}.
\]
Using the similar result as Eqn. \eqref{eqn:degeneration-tilde-X-pre} to $(X_\pm,D_\pm\sqcup\Sigma)$ and $(\widetilde X_\pm,\Sigma)$ and taking quotients, we have
\[
\DT(X_\pm,D_\pm\sqcup\Sigma)_{\scr L_{\pm}}=\DT(\widetilde X_\pm,\Sigma)_{\scr L_{\pm}}\left(\frac{1+F_{\infty}}{\DT(X_{\mathrm{pre}},D_{\mathrm{pre}})_{\scr O}}\right)^{r_{\pm}}.
\]
Then the result follows from combining these two equations.
\end{proof}

\subsection{\texorpdfstring{$K$}{K}-theoretic log Donaldson-Thomas invariant of local curves}

\begin{thm}\label{thm:DT-local-curve}
Write $g=g(C),d_i=\deg L_i,d:=\sum_id_i=2g-2+r$ and $\ell=\deg\scr L$, then Theorem \ref{thm:intro-tautological-DT4} holds for $(X,D)$. More explicitly,
\[
 \DT(X,D)_{\scr L}(\mathfrak t,y,-q)
 =\Exp\left(H(y,q)\left((1-g)+d(2-\mathfrak s)\right)
 -\ell y\frac{\partial H(y,q)}{\partial y}\right),
\]
where $H(y,q)=\frac{[y]}{[y^{1/2}q][y^{1/2}q^{-1}]}$ and $\mathfrak s:=\sum_{i=2}^4\frac{1}{1-t_i}$.
\end{thm}
\begin{proof}
Let $\mcal M_{g,r}$ be the moduli stack of smooth connected projective curves of genus $g$ with $r$ marked points. Let $\mcal C_{g,r}\to\mcal M_{g,r}$ be the universal curve. Consider the fiber product of relative Picard stacks
\[
\mathsf {Pic}^{d_1,d_2,\ell}_{g,r}:=\mathsf{Pic}^{d_1}_{\mcal C_{g,r}/\mcal M_{g,r}}\times_{\mcal M_{g,r}}\mathsf{Pic}^{d_2}_{\mcal C_{g,r}/\mcal M_{g,r}}\times_{\mcal M_{g,r}}\mathsf{Pic}^{\ell}_{\mcal C_{g,r}/\mcal M_{g,r}}.
\]
Note that any $\mathsf{Pic}^{e}_{\mcal C_{g,r}/\mcal M_{g,r}}\to\mcal M_{g,r}$ is smooth by \cite[\href{https://stacks.math.columbia.edu/tag/0DPJ}{Tag 0DPJ}]{SP26}.
Hence $\mathsf {Pic}^{d_1,d_2,\ell}_{g,r}\to\mcal M_{g,r}$ is smooth surjective with connected geometric fibres. As $\mcal M_{g,r}$ is connected, so is $\mathsf {Pic}^{d_1,d_2,\ell}_{g,r}$. Therefore our invariants depend only on $\mathbf d=(d_1,d_2,d_3),\ell,g$ and we denote them as $\DT_g(\mathbf d,\ell;-q)$. 

We first consider the case $g=0$. For any $\mathbf c$ corresponding to $r$ marked points, we have simple degeneration with single nodal point:
\[
(\mathbf c,\ell)\rightsquigarrow(\mathbf c+\mathbf e_i,\ell)+(-\mathbf e_i,0),
\]
where $\mathbf e_i$ is the $i$-th standard basis vector.
By Proposition \ref{prp:K-th-degeneration-local-curves}, we have
\begin{equation}\label{eqn:genus-0-degeneration-block}
    \DT_0(\mathbf c+\mathbf e_i,\ell;-q)=\DT_0(\mathbf c,\ell;-q)\frac{1+F_{\infty}(-q)}{\DT_0(-\mathbf e_i,0;-q)}.
\end{equation}
Therefore, consider general $\mathbf d=(d_1,d_2,d_3)$ with $r=d_1+d_2+d_3+2\geqslant 0$. Define
\[
\mathbf b:=(\max\{d_1,0\},\max\{d_2,0\},\max\{d_3,0\}).
\]
From Eqn. \eqref{eqn:genus-0-degeneration-block}, we have
\[
\DT_0(\mathbf d,\ell;-q)\left(\frac{1+F_{\infty}(-q)}{\DT_0(-\mathbf e_1,0;-q)}\right)^{\sum_i(b_i-d_i)}=\DT_0(\mathbf b,\ell;-q)=\DT_0(\mathbf 0,\ell;-q)\left(\frac{1+F_{\infty}(-q)}{\DT_0(-\mathbf e_1,0;-q)}\right)^{\sum_ib_i}
\]
by symmetry. Hence we have
\begin{equation}\label{eqn:formula-genus-0}
\DT_0(\mathbf d,\ell;-q)=\DT_0(\mathbf 0,\ell;-q)\left(\frac{1+F_{\infty}(-q)}{\DT_0(-\mathbf e_1,0;-q)}\right)^{d}.
\end{equation}
Moreover, set $\mathbf c=-\mathbf e_1$ in \eqref{eqn:genus-0-degeneration-block}, we have
\begin{equation}\label{eqn:formula-genus-0-ell}
\begin{aligned}
\DT_0(\mathbf 0,\ell;-q)&=(1+F_{\infty}(-q))\frac{\DT(X_{\mathrm{pre}},D_{\mathrm{pre}})_{\mathrm{pr}^*\scr O_{\bb P^1}(\ell)}}{\DT(X_{\mathrm{pre}},D_{\mathrm{pre}})_{\scr O}}\\
&=\lim_{t_1^{1/2}\to1}\left((1+F_{\infty}(-q))\frac{W(-q,t_1^{-1})|_{y\mapsto yt_1^{-\ell}}}{W(-q,t_1^{-1})}\right),
\end{aligned}
\end{equation}
by Lemma \ref{lem:limit-base-torus} and using the similar arguments of Proposition \ref{prop:fundamental-torus-localization}.

For the general case, we have a sequence of simple degenerations of genus $g$ curve as the following graph $\Gamma$:
\[
\begin{tikzpicture}[
  x=1.05cm,y=1cm,
  vertex/.style={circle,draw,fill=white,inner sep=0pt,minimum size=5pt},
  every label/.style={font=\small},
  every path/.style={semithick}
]
\node[vertex,label=above:{$g$}] (original) at (0,0) {};
\node at (1,0) {$\leadsto$};
\node[vertex,label=above:{$0$}] (first-left) at (2,0) {};
\node[vertex,label=above:{$0$}] (first-right) at (3,0) {};
\node[vertex,label=above:{$0$}] (second-left) at (4,0) {};
\node[vertex,label=above:{$0$}] (second-right) at (5,0) {};
\node (dots) at (6.1,0) {$\cdots$};
\node[vertex,label=above:{$0$}] (last-left) at (7.2,0) {};
\node[vertex,label=above:{$0$}] (last-right) at (8.2,0) {};
\foreach \leftvertex/\rightvertex in
  {first-left/first-right,second-left/second-right,last-left/last-right}{
  \draw (\leftvertex) to[bend left=28] (\rightvertex);
  \draw (\leftvertex) to[bend right=28] (\rightvertex);
}
\draw (first-right) -- (second-left);
\draw (second-right) -- (dots.west);
\draw (dots.east) -- (last-left);
\end{tikzpicture}
\]
with $2g$ vertices. Using Proposition \ref{prp:K-th-degeneration-local-curves} again with Eqn. \eqref{eqn:formula-genus-0}, we have
\begin{align*}
    \DT_g(\mathbf d,\ell;-q)&=(1+F_{\infty}(-q))^{-|E(\Gamma)|}\prod_{v\in V(\Gamma)}\DT_0(\mathbf d_v,\ell_v;-q)\\
    &=(1+F_{\infty}(-q))^{-|E(\Gamma)|}\prod_{v\in V(\Gamma)}\left(\DT_0(\mathbf 0,\ell_v;-q)\left(\frac{1+F_{\infty}(-q)}{\DT_0(-\mathbf e_1,0;-q)}\right)^{d_v}\right)
\end{align*}
for $\sum_v\mathbf d_v=\mathbf d$, $\sum_v\ell_v=\ell$, $d_v=r_v-2$ and $\sum_vr_v=r+2|E(\Gamma)|$. Finally, the result followed from combining this, Eqn. \eqref{eqn:formula-genus-0-ell} and Corollary \ref{cor:cor-of-C4-rubber-relative}(1)(2).
\end{proof}

\section{\texorpdfstring{$K$}{K}-theoretic Donaldson-Thomas invariant of local surfaces}\label{sec:local-surfaces}
Let $S$ be a smooth projective surface with $L_1,L_2,\scr L\in\mathrm{Pic}(S)$ such that $L_1\otimes L_2\cong\omega_S$. Consider $X=\Tot_S(L_1\oplus L_2)$ with torus $\TT=\{t,t^{-1}\}\subset(\bb C^*)^2$ acting on the fibres. Write $X=\Tot(\omega_U)$ for $U=\Tot_S(L_1)$ for the choice of orientation. In this section, we will use the degeneration formula and algebraic cobordism group by Levine-Pandharipande \cite{LP09} and Lee-Pandharipande \cite{LP12} to compute $\DT(X)_{\scr L}$.

\subsection{\texorpdfstring{$K$}{K}-theoretic degeneration formula for local surfaces}
Here we prove a degeneration formula. Let $\mcal S\to (U,0)$ be a simple double-point degeneration with $\mcal S_0=A\cup_EB$ for smooth varieties $A,B$ and $E=\bigsqcup_{j=1}^{\rho} E_j$ and $\mcal S_{\eta}$ smooth for $\eta\neq0$, where $U\subset\bb A^1$ is an open subset. Write $N:=N_{E/A}\cong N_{E/B}^{-1}$. 

Suppose $\mcal L_1,\mcal L\in\mathrm{Pic}(\mcal S)$ extend $L_1$ and $\scr L$, then consider $\mcal Y:=\Tot_{\mcal S}(\mcal L_1)$ and
\[
\mcal X:=\Tot_{\mcal S}(\mcal L_1\oplus(\omega_{\mcal S/U}\otimes\mcal L_1^{-1}))\cong\Tot(\omega_{\mcal Y}).
\]
Define $\mcal X_{\eta}=X$ for some $\eta\neq0$ and $\mcal X_0=X_{A,E}\cup_{D_E}X_{B,E}$. For $p_E:D_E\to E$, consider
\[
\Delta_N:=\bb P_{D_E}(\scr O\oplus p_E^*N)
\]
with two divisors $D_0,D_{\infty}\subset\Delta_N$, then $\Delta_N=\bigsqcup_{j=1}^{\rho}\bb P_{D_{E_j}}(\scr O\oplus p_{E_j}^*N)$. Write $E_0=\bb P_E(\scr O_E)$, $E_{\infty}=\bb P_E(N)$ and $P_N=\bb P_{E}(\scr O\oplus N)$ with $p_N:P_N\to E$ and $Y_N:=\Tot_{P_N}(p_N^*L_{1,E})\xrightarrow{\pi_N}P_N$ and $B_N:=\pi_N^{-1}(E_0\sqcup E_{\infty})$, then
\[
\Delta_N=\Tot_{Y_N}(\omega_{Y_N}(B_N)),\quad D_{0,N}\sqcup D_{\infty,N}=\Tot(\omega_{B_N})
\]
define the orientation of rubber Hilbert stack $\Hilb^{\sim,n}(\Delta_N,D_{0,N}\sqcup D_{\infty,N})$. We denote $F^{\sim}_N(L_{1,E},\scr L_E;y,q)$ to be the corresponding rubber invariants. Then by the similar proof of Proposition \ref{prp:K-th-degeneration-local-curves}, we have the following degeneration formula.

\begin{prop}\label{prp:K-th-degeneration-local-surfaces}
We have
\[
\DT(X)_{\scr L}(y,-q)=\frac{\DT(X_{A,E},D_E)_{\scr L_A}(y,-q)\DT(X_{B,E},D_E)_{\scr L_B}(y,-q)}{1+F^{\sim}_N(L_{1,E},\scr L_E;y,-q)}.
\]
\end{prop}
Before we compute $\DT(X)_{\scr L}(y,-q)$, we need the following lemma.
\begin{lem}\label{lem:local-surfaces-rubber-N=N-inverse}
We have
\[
F^{\sim}_N(L_{1,E},\scr L_E;y,q)=F^{\sim}_{N^{-1}}(L_{1,E},\scr L_E;y,q)
\]
which exchange the boundary divisors.
\end{lem}
\begin{proof}
Note that we have the following commutative diagram
\[\begin{tikzcd}
	{P_N=\bb P_{E}(\scr O\oplus N)} & {\bb P_{E}(N^{-1}\oplus\scr O)} \\
	E & {P_{N^{-1}}=\bb P_{E}(\scr O\oplus N^{-1})}
	\arrow["\cong", from=1-1, to=1-2]
	\arrow["{p_N}", from=1-1, to=2-1]
	\arrow["{\iota,\cong}"{description}, from=1-1, to=2-2]
	\arrow["\cong", from=1-2, to=2-2]
	\arrow["{p_{N^{-1}}}"', from=2-2, to=2-1]
\end{tikzcd}\]
where $\iota$ is given by tensoring $N^{-1}$ and exchanging the two summands. Then $\iota(E_0)=E_{\infty}'$ and $\iota(E_{\infty})=E_0'$.
Then $\iota$ lifts to $f:Y_N\cong Y_{N^{-1}}$ and gives further natural lift
\[\begin{tikzcd}
	{\Delta_{N}} & {\Delta_{N^{-1}}} \\
	{Y_N} & {Y_{N^{-1}}}
	\arrow["{F,\cong}", from=1-1, to=1-2]
	\arrow["{\rho_N}"', from=1-1, to=2-1]
	\arrow["{\rho_{N^{-1}}}", from=1-2, to=2-2]
	\arrow["f", from=2-1, to=2-2]
\end{tikzcd}\]
where $F(e,w,\eta_1,\eta_2)=(e,w^{-1},\eta_1,-\eta_2)$ is $\TT$-equivariant and preserves the Calabi-Yau volume forms, and induces $\TT$-equivariant isomorphism
\[
r:\Hilb^{\sim,n}(\Delta_N,D_{0,N}\sqcup D_{\infty,N})\cong\Hilb^{\sim,n}(\Delta_{N^{-1}},D_{0,N^{-1}}\sqcup D_{\infty,N^{-1}}).
\]
To compare orientations, by the choice of the canonical lifting $F$, we know that the spectral constructions are compatible:
\[\begin{tikzcd}
	{\bb V_N^{\vee}[-2]} & {\bb E_N} & {\bb V_N} \\
	{r^*\bb V_{N^{-1}}^{\vee}[-2]} & {r^*\bb E_{N^{-1}}} & {r^*\bb V_{N^{-1}}}
	\arrow[from=1-1, to=1-2]
	\arrow["{(a^{\vee})^{-1},\cong}"', from=1-1, to=2-1]
	\arrow[from=1-2, to=1-3]
	\arrow["{b,\cong}", from=1-2, to=2-2]
	\arrow["{a,\cong}", from=1-3, to=2-3]
	\arrow[from=2-1, to=2-2]
	\arrow[from=2-2, to=2-3]
\end{tikzcd}\]
As $(-\sqrt{-1})^{\rank\bb V_{N}}=(-\sqrt{-1})^{\rank\bb V_{N^{-1}}}$, their orientations are compatible. Finally, the equivalance of spin gerbes is compatible with this compatibility of spectral constructions, hence we have
\[
\widehat{\scr O}^{\vir}_{\Hilb^{\sim,n}(\Delta_N,D_{0,N}\sqcup D_{\infty,N}),\scr L_E,y}=r^*\widehat{\scr O}^{\vir}_{\Hilb^{\sim,n}(\Delta_{N^{-1}},D_{0,N^{-1}}\sqcup D_{\infty,N^{-1}}),\scr L_E,y}.
\]
Hence the result follows.
\end{proof}

\subsection{\texorpdfstring{$K$}{K}-theoretic Donaldson-Thomas invariant of local surfaces}
We first introduce some useful constructions and results about algebraic cobordism with vector bundles developed in Lee-Pandharipande \cite{LP12}.

\begin{defi}
Let $Z_{*,1^r}^{\Omega}$ be an abelian group generated by $[X;\scr L_1,...,\scr L_r]$ for smooth projective variety $X$ and line bundles $\scr L_i$ on $X$. Consider the double-point relation on it as follows.
\begin{itemize}
    \item There exists a projective family $\mcal W\to\bb P^1$ with line bundles $\mcal L_1,...,\mcal L_r$ on $\mcal W$ such that $\mcal W$ and $X=\mcal W_{\infty}$ are smooth projective and $\mcal W_0=A\cup_DB$ of transversal intersection for smooth projective varieties $A,B,D$, which can be disconnected. Then we define the relation $\sim$ as
    \[
    [A;\mcal L_1|_A,...,\mcal L_r|_A]+[B;\mcal L_1|_B,...,\mcal L_r|_B]-[\bb P_D(\scr O\oplus N_{D/A});\mcal L_1|_{\bb P_D},...,\mcal L_r|_{\bb P_D}]\sim[X;\mcal L_1|_{X},...,\mcal L_r|_{X}].
    \]
\end{itemize}
Then we define the \textit{algebraic cobordism with bundles} as
\[
\omega_{*,1^r}:=\frac{Z_{*,1^r}^{\Omega}}{\sim}.
\]
\end{defi}

Note that \cite[Thm.~9]{LP12} compute all the generators of $\omega_{n,1^r}\otimes_{\bb Z}\bb Q$. Here we list the case we will use later.

\begin{prop}[{\cite[Thm.~9]{LP12}}]\label{prp:local-surfaces-omega-generators}
The group $\omega_{2,1^2}\otimes_{\bb Z}\bb Q$ has a basis given by $[\bb P^2;\scr O,\scr O]$, $[\bb P^2;\scr O(1),\scr O]$, $[\bb P^2;\scr O,\scr O(1)]$, $[\bb P^1\times\bb P^1;\scr O,\scr O]$, $[\bb P^1\times\bb P^1;\scr O(1,0),\scr O]$, $[\bb P^1\times\bb P^1;\scr O,\scr O(1,0)]$, and $[\bb P^1\times\bb P^1;\scr O(1,0),\scr O(0,1)]$.
\end{prop}

Similar to \cite[Eq.(0.10)]{LP09}, we begin to compute the invariants of local surfaces.

\begin{prop}\label{prp:cobordism-homomorphism}
There exists a group homomorphism
\begin{align*}
    &(\omega_{2,1^2},+)\to(1+q\bb Q(t^{1/2},y^{1/2})[\![q]\!],\cdot),\\
    &[S;L_1,\scr L]\mapsto\DT(\Tot_S(L_1\oplus\omega_S\otimes L_1^{-1}))_{\scr L}(y,-q).
\end{align*}
\end{prop}
\begin{proof}
We just need to check the double-point relation.
Indeed, consider the simple degeneration $S\rightsquigarrow A\cup_EB$ of smooth projective surfaces with $(L_{1,S},\scr L_S)\rightsquigarrow(L_{1,A},\scr L_A),(L_{1,E},\scr L_E),(L_{1,B},\scr L_B)$. Let $P:=\bb P_E(\scr O\oplus N)$ for $N=N_{E/A}\cong N_{E/B}^{-1}$.

Write $X_{\bullet}:=\Tot_{\bullet}(L_{1,\bullet}\oplus\omega_{\bullet}\otimes L_{1,\bullet}^{-1})$ for $\bullet=S,A,B,P$ and $X_{\bullet,E}:=\Tot_{\bullet}(L_{1,\bullet}\oplus\omega_{\bullet}(E)\otimes L_{1,\bullet}^{-1})$ with canonical orientations for $\bullet=A,B$. Write $D_E=\Tot_E(L_{1,E}\oplus\omega_E\otimes L_{1,E}^{-1})$, then using degeneration formula in Proposition \ref{prp:K-th-degeneration-local-surfaces}, we have
\[
\DT(X_S)_{\scr L_S}(y,-q)=\frac{\DT(X_{A,E},D_E)_{\scr L_A}(y,-q)\DT(X_{B,E},D_E)_{\scr L_B}(y,-q)}{1+F^{\sim}_N(L_{1,E},\scr L_E;y,-q)}.
\]
Again, we denote $E_0=\bb P_E(\scr O_E)$ and $E_\infty=\bb P_E(N)$ as divisors in $P$, we can define
\[
\pi_\epsilon:X_{P,E_\epsilon}
 :=\Tot_P\!\left(L_{1,P}\oplus
       \omega_P(E_\epsilon)\otimes L_{1,P}^{-1}\right)\longrightarrow P,
\quad
D_E^\epsilon:=\pi_\epsilon^{-1}(E_\epsilon),
\]
for $\epsilon\in\{0,\infty\}$. Consider deformations to normal cones along divisor $E$, we have three degeneration families:
\[
A\rightsquigarrow A\cup_EP,\quad B\rightsquigarrow B\cup_EP,\quad P\rightsquigarrow P\cup_EP.
\]
Using degeneration formula in Proposition \ref{prp:K-th-degeneration-local-surfaces} again, we have
\begin{align*}
    &\DT(X_A)_{\scr L_A}(y,-q)=\frac{\DT(X_{A,E},D_E)_{\scr L_A}(y,-q)\DT(X_{P,E_{\infty}},D_E^{\infty})_{\scr L_P}(y,-q)}{1+F^{\sim}_N(L_{1,E},\scr L_E;y,-q)},\\
    &\DT(X_B)_{\scr L_B}(y,-q)=\frac{\DT(X_{B,E},D_E)_{\scr L_B}(y,-q)\DT(X_{P,E_0},D_E^0)_{\scr L_P}(y,-q)}{1+F^{\sim}_{N^{-1}}(L_{1,E},\scr L_E;y,-q)},\\
    &\DT(X_P)_{\scr L_P}(y,-q)=\frac{\DT(X_{P,E_0},D_E^0)_{\scr L_P}(y,-q)\DT(X_{P,E_{\infty}},D_E^{\infty})_{\scr L_P}(y,-q)}{1+F^{\sim}_N(L_{1,E},\scr L_E;y,-q)}.
\end{align*}
Then the result follows from combining these equations and Lemma \ref{lem:local-surfaces-rubber-N=N-inverse}.
\end{proof}

\begin{thm}\label{thm:local-canonical-surface}
For a smooth projective surface $S$, write $X=\Tot_S(L_1\oplus L_2)$ for $L_1\otimes L_2\cong\omega_S$. For $\scr L\in\mathrm{Pic}(S)$, denote its pullback to $X$ by the same symbol, then Theorem \ref{thm:intro-tautological-DT4} holds for $(X,\emptyset)$. More explicitly,
\[
\DT(X)_{\scr L}(t,y;-q)
 =\Exp\left((K_S\cdot\scr L)\,y\frac{\partial H(y,q)}{\partial y}\right),
\]
which is independent for the choice of splitting $L_1\oplus L_2$.
\end{thm}
\begin{proof}
By Proposition \ref{prp:local-surfaces-omega-generators}, in $\omega_{2,1^2}$, we have
\[
\lambda[S;L_1,\scr L]=\sum_{i=1}^ma_i[S_i;L_{1,i},\scr L_i],
\]
for $\lambda>0$ and $a_i\in\bb Z_{\neq0}$, where $[S_i;L_{1,i},\scr L_i]$ are elements listed in Proposition \ref{prp:local-surfaces-omega-generators}. By Theorem \ref{thm:KthDT-local-toric-2} and Proposition \ref{prp:cobordism-homomorphism}, after taking limits of the characters on the base surfaces (using Lemma \ref{lem:limit-base-torus}), we have
\begin{align*}
    \DT(X_S)_{\scr L_S}(t,y;-q)^{\lambda}&=\prod_{i=1}^m\DT(X_{S_i})_{\scr L_{S_i}}(t,y;-q)^{a_i}=\prod_{i=1}^m\Exp\left((K_{S_i}\cdot\scr L_i)\,y\frac{\partial H(y,q)}{\partial y}\right)^{a_i}\\
    &=\Exp\left((K_{S}\cdot\scr L_S)\,y\frac{\partial H(y,q)}{\partial y}\right)^{\lambda},
\end{align*}
since the right-hand side of the formula also respects the double-point relation by trivial calculations. Finally, this equality holds in $1+q\bb Q(t^{1/2},y^{1/2})[\![q]\!]$ with constant term $1$, this forces
\[
\DT(X_S)_{\scr L_S}(t,y;-q)=\Exp\left((K_{S}\cdot\scr L)\,y\frac{\partial H(y,q)}{\partial y}\right)
\]
and the result follows.
\end{proof}

\section{\texorpdfstring{$K$}{K}-theoretic Donaldson-Thomas invariant of general local Calabi-Yau \texorpdfstring{$4$}{4}-folds}
Let $Y$ be a smooth quasi-projective $3$-fold and $S$ a smooth divisor of $Y$. Consider the local log Calabi-Yau 4-fold of form 
\[X=\Tot(\omega_Y(S)), \quad D=\Tot(\omega_S).\]
We equip the pair $(X,D)$ with a (possibly trivial) Calabi-Yau torus $\TT$-action, preserving the log Calabi-Yau forms, such that the total-space presentations above are $\TT$-equivariant. Let $\scr L\in\operatorname{Pic}^{\TT}(X)$, and let $y$ be the
character of an auxiliary torus $\bb C^*_y$ which acts on $X$ trivially. In this section, we will prove Theorem \ref{thm:intro-tautological-DT4} by reducing the general case to the cases in \S\ref{sec:QDE}--\S\ref{sec:local-surfaces} we have proved.

\begin{thm}\label{thm:tautological-DT4}
Suppose $\Hilb^n(X,D)^{\TT}$ is proper for every $n\geqslant 1$, we have
\[
\DT(X,D)_{\scr L}(\mathfrak t,y;-q)
 =\Exp\left(\chi_{\TT}\left(X,\frac{q(T_X(-\log D)-T_X^{\vee}(\log D))\left((\scr L\otimes y^{-1})^{1/2}-(\scr L\otimes y^{-1})^{-1/2}\right)}{\left(1-q(\scr L\otimes y^{-1})^{1/2}\right)\left(1-q(\scr L\otimes y^{-1})^{-1/2}\right)}\right)\right).
\]
\end{thm}

\subsection{Deformations to the split bundles}
Since $\Hilb^1(X,D)\cong X$, $X^{\TT}=Y^{\TT}$ is proper. We first establish the deformation invariance of smooth families with pairs.

\begin{lem}\label{lem:rel-def-inv}
Let $\mcal Y\to\bb A^1$ be a smooth quasi-projective morphism of relative dimension $3$ with smooth relative divisor $\mcal S\subset\mcal Y$. Consider
\[
\mcal X:=\Tot_{\mcal Y}(\omega_{\mcal Y/\bb A^1}(\mcal S)),\quad\mcal D=\mcal X|_{\mcal S}.
\]
Let $\TT$ acts trivially on $\bb A^1$ and $\mcal X^{\TT}\to\bb A^1$ is proper. For any insertion line bundle $\mcal L\in\mathrm{Pic}^{\TT}(\mcal X)$, both sides of Theorem \ref{thm:tautological-DT4} are independent of $t\in\bb A^1$.
\end{lem}
\begin{proof}
Similar to Li-Wu's construction, we have a relative version of smooth family
\[
\Hilb^n((\mcal X,\mcal D)/\bb A^1)\to\mcal A^n\times\bb A^1
\]
by only considering the horizontal expansion, such that its fiber at $t$ is $\Hilb^n(\mcal X_t,\mcal D_t)\to\mcal A^n$. By Lemma \ref{lem:global-quotient-resolution}, we write $\Hilb^n(\mcal X,\mcal D)=[U_n/G_n]$ with universal family $\mcal Z\to U_n$ and contraction $a:\mcal Z\to\mcal X$ and projection $r:\mcal X\to\bb A^1$. Consider section $\sigma:=a^*r-t\cdot 1$ of $p_{U_n}^*(\pi_*\scr O_{\mcal Z})$ over $U_n\times\bb A^1$, then we have 
\[
\Hilb^n((\mcal X,\mcal D)/\bb A^1)\cong[\sigma^{-1}(0)/G_n]\subset\Hilb^n(\mcal X,\mcal D)\times\bb A^1.
\]
Similar to \cite[Thm.~3.2]{CZZ} and \cite[Prop.~5.6]{Liu26}, it admits a derived enhancement $\dHilb^n((\mcal X,\mcal D)/\bb A^1)$ which is an exact $(-2)$-shifted symplectic fibration over $\mcal A^n\times\bb A^1$.

Combining all these facts and constructions in \S\ref{sec:pre-K-relDT}, we can define $\widehat{\scr O}^{\vir}_{\dHilb^n((\mcal X,\mcal D)/\bb A^1),\mcal L,y}$ such that 
\[
i_t^!\widehat{\scr O}^{\vir}_{\Hilb^n((\mcal X,\mcal D)/\bb A^1),\mcal L,y}=\widehat{\scr O}^{\vir}_{\Hilb^n(\mcal X_t,\mcal D_t),\mcal L_t,y}.
\]
Then LHS follows. For RHS, this follows from the similar arguments as \cite[Lem.~6.10]{Liu26}.
\end{proof}

Now we let $Y^{\TT}=\bigsqcup_iF_i$ be the connected components, then $\dim F_i\leq2$. Consider the deformation of $Y$ to normal cone along $Y^{\TT}$ and minus the infinity hyperplane:
\[
\mcal Y:=\mathrm{Bl}_{Y^{\TT}\times\{0\}}(Y\times\bb A^1)\backslash\widetilde{Y\times\{0\}},\quad\mcal S:=\overline{S\times\bb G_m}\subset\mcal Y,\quad\mcal X:=\Tot_{\mcal Y}(\omega_{\mcal Y/\bb A^1}(\mcal S)),
\]
that is, we have a smooth deformation
\[
(Y,S)\rightsquigarrow\left(\mcal Y_0=\bigsqcup_i\Tot_{F_i}(N_{F_i/Y}),\mcal S_0=\bigsqcup_i\Tot_{F_i\cap S}(N_{F_i\cap S/S})\right).
\]
Properness of fixed loci shows that $\mcal X^{\TT}=\mcal Y^{\TT}=Y^{\TT}\times\bb A^1$. Note that the total space may not split, we need to consider further deformation. There are two cases:
\begin{itemize}
    \item Let $F_i\not\subset S$, then $F_i$ intersect $S$ transversally. Then the special fiber is 
    \[\left(\Tot_{F_i}(N_{F_i/Y}),\Tot_{F_i\cap S}(N_{F_i/Y}|_{F_i\cap S})\right).\]
    If $F_i$ is a point or a surface, then it is already split. If $F_i$ is a curve with two non-equal normal weights, then it is also split. Here we assume it has two equal normal weights.

    In this case, as $F_i$ is a smooth curve, we can choose a extansion of $\TT$-equivariant line bundles
    \[
    0\to L_{1,i}\to N_{F_i/Y}\to L_{2,i}\to0.
    \]
    Then there is a canonical $\bb A^1$-deformation from $N_{F_i/Y}$ to $L_{1,i}\oplus L_{2,i}$.
    
    \item Let $F_i\subset S$. If $\dim F_i=2$, then $\omega_Y(S)|_{F_i}\cong\omega_{F_i}$ with trival $\TT$-weight, which is impossible by the properness of $X^{\TT}$. Therefore $\dim F_i\leq1$. The special fiber is 
    \[\left(\Tot_{F_i}(N_{F_i/Y}),\Tot_{F_i\cap S}(N_{F_i/S})\right).\]
    If $\dim F_i=0$, then it is already split. If $\dim F_i=1$, then we have an exact sequence
    \[
    0\to N_{F_i/S}\to N_{F_i/Y}\to N_{S/Y}|_{F_i}\to0.
    \]
    Then there is a canonical $\bb A^1$-deformation from $N_{F_i/Y}$ to $N_{F_i/S}\oplus N_{S/Y}|_{F_i}$.
\end{itemize}
One can take a single deformation including two cases. We write
\[
V_i:=\left\{\begin{array}{cc}
    F_i, & \text{if } F_i\not\subset S,\\
    \Tot_{F_i}(N_{S/Y}|_{F_i}), & \text{if } F_i\subset S;
\end{array}\right.\quad 
E_i:=\left\{\begin{array}{cc}
    F_i\cap S, & \text{if } F_i\not\subset S,\\
    F_i, & \text{if } F_i\subset S.
\end{array}\right.
\]
Then $\dim E_i\leq1$. Let $V:=\bigsqcup_iV_i$ and $E:=\bigsqcup_iE_i$ and the split bundle $L_{\bullet}$ on $V$ constructed as above with $L_{\bullet}|_{V_i}=\bigoplus_{j=1}^{3-\dim V_i}L_{j,i}$. Using Lemma \ref{lem:rel-def-inv}, to prove general Theorem \ref{thm:tautological-DT4}, we only need to consider the case
\begin{equation}\label{eq:general-split-models}
    X_{V,E}:=\Tot_V(L_{\bullet}\oplus\omega_V(E)(\det L_{\bullet})^{-1}),\quad 
D_E:=X_{V,E}|_E,
\end{equation}
as union of each components. By construction, the insertion line bundle $\scr L$ are also pulled back from $F_i$ and in both cases $(X_{V,E}|_{V_i})^{\TT}$ are proper.

In order to compute $\DT(X_{V,E},D_E)_{\scr L}$, we will use the similar idea of the proof of Theorem \ref{thm:local-canonical-surface} and consider
\[
X_V:=\Tot_V(L_{\bullet}\oplus\omega_V(\det L_{\bullet})^{-1}).
\]
If $F_i\not\subset S$, then $(X_V|_{V_i})^{\TT}$ is proper. However, if $F_i\subset S$, then 
\[
X_V|_{V_i}=\Tot_{F_i}((N_{S/Y}\oplus N_{F_i/S}\oplus\omega_Y)|_{F_i})
\]
for $\omega_Y|_{F_i}=\omega_Y(S)|_{F_i}\otimes N_{S/Y}^{-1}$ which may have $\TT$-weight zero, that is, $(X_V|_{V_i})^{\TT}$ may not be proper. Therefore, we define
\[
\TT_{\exp}:=\prod_{i:F_i\subset S}\bb C_{h_i}^*\times\TT
\]
such that $N_{S/Y}|_{F_i}\cong h_i\otimes(\mathrm{wt}_{\TT}(N_{S/Y}|_{F_i})^{-1}\otimes N_{S/Y}|_{F_i})$. In this case, $(X_V|_{V_i})^{\TT_{\exp}}$ is proper. For $F_i\not\subset S$, we retain the original action and set $h_i=1$.

\subsection{Degeneration formula, pole analysis and the final proof}
Let $E\neq\emptyset$ for now. Consider deformation to normal cone
\[
\mcal V:=\mathrm{Bl}_{E\times\{0\}}(V\times\bb A^1),\quad \mcal Y=\Tot_{\mcal V}(\mathrm{pr}_{V}^*L_{\bullet}),\quad\mcal X:=\Tot_{\mcal Y}(\omega_{\mcal Y/\bb A^1}).
\]
The insertion line bundle $\mcal L$ pulled back from $\scr L$. Similar as before, let $P_{N_{E/V}}:=\bb P_E(\scr O\oplus N_{E/V})$ with divisors $E_0:=\bb P_E(\scr O)$ and $E_{\infty}:=\bb P_E(N_{E/V})$, then 
\[
V\rightsquigarrow \mcal V_0=V\cup_{E=E_{\infty}}P_{N_{E/V}},\quad X_{V}\rightsquigarrow 
\mcal X_0=X_{V,E}\cup_{D_E}X_{P_{N_{E/V}},E_{\infty}},
\]
where we have $D_E=\Tot_E(L_{\bullet,E}\oplus\omega_E\otimes(\det L_{\bullet,E})^{-1})$. Define rubber target $\Delta_{N_{E/V}}:=\bb P_{D_E}(\scr O\oplus p_E^*N_{E/V})$ for $p_E:D_E\to E$ with divisors $D_{0,N_{E/V}},D_{\infty,N_{E/V}}$ and define
\[
\Hilb^{\sim,n}:=\Hilb^{\sim,n}(\Delta_{N_{E/V}},D_{0,N_{E/V}}\sqcup D_{\infty,N_{E/V}}),\quad F^{\sim}_{N_{E/V}}(q):=\sum_{n>0}q^n\chi_{\TT_{\exp}}\left(\Hilb^{\sim,n},\widehat{\scr O}^{\vir}_{\Hilb^{\sim,n},\scr L|_E,y}\right).
\]
By the similar arguments as in Proposition \ref{prp:K-th-degeneration-local-curves}, we have the following degeneration formula:
\begin{equation}\label{eq:degeneration-formula-section-7}
\DT^{\TT_{\exp}}(X_V)_{\scr L}(-q)=\frac{\DT^{\TT_{\exp}}(X_{V,E},D_E)_{\scr L_-}(-q)\cdot\DT^{\TT_{\exp}}(X_{P_{N_{E/V}},E_{\infty}},D_E)_{\scr L_+}(-q)}{1+F^{\sim}_{N_{E/V}}(-q)}.
\end{equation}
Here $\DT^{\TT_{\exp}}$ be the series defined using $\TT_{\exp}$ and all $\scr L_{\pm}$ defined by pulling back from $\scr L$.

Similar to \S\ref{sec:QDE}, we can define $\mcal L_{0,\mathsf H}$ on $\Hilb^{\sim,n}$ as a line bundle of splitting nodes. Define again
\[
W(-q,u):=1+\sum_{n>0}(-q)^n\chi_{\TT_{\exp}}\left(\Hilb^{\sim,n},\frac{\widehat{\scr O}^{\vir}_{\Hilb^{\sim,n},\scr L|_E,y}}{1-u\mcal L_{0,\mathsf H}}\right).
\]
\begin{lem}\label{lem:W-pole-section-7}
For any $n>0$, the rational function $[q^n]W(-q,u)$ vanishes at $u=\infty$ and has only poles at
\[
\mcal P:=\bigcup_{i:E_i\neq\emptyset}\{\zeta h_i^{-1}:\zeta\text{ be the root of unity}\}.
\]
\end{lem}
\begin{proof}
The bubble scaling at first bubble $z\mapsto \lambda z$ induce the action as $\lambda^{-1}$ on $\mcal L_{0,\mathsf H}$. Write $e:=n!$, then by Li-Wu stability, the first bubble has non empty points $\leq n$ and stabilizer permute them. Therefore has a trivial action on $\mcal L_{0,\mathsf H}^{\otimes e}$ and it is isomorphic to the bundle pulled back from coarse moduli space $\overline{\Hilb}^{\sim,n}$ of $\Hilb^{\sim,n}$.

Moreover, let $Z$ represents a $\TT_{\exp}$-fixed point of $\overline{\Hilb}^{\sim,n}$. Then by Lemma \ref{lem:global-quotient-resolution}, we have $\Hilb^{\sim,n}\cong[U_n/G_n]$ for $G_n\cong(\bb G_m)^n$ and hence $\TT_{\exp}\cdot Z\subset G_n\cdot Z$. By Remark \ref{rmk:T-equi-chi}, we have $s:\mathrm{Stab}_{\TT_{\exp}\times G_n}([Z])^{\circ}\cong\TT_{\exp}$. Pick a support point of $Z$ as $x=(d,v)\in\Delta_{N_{E/V}}$ in the first bubble for $d\in D_E$ lying on $E_i$ and $v\in N_{E/V}$. As $\mathrm{Stab}_{\TT_{\exp}\times G_n}([Z])^{\circ}\subset \TT_{\exp}\times G_n$, the first projection has weight $s^*h_i$ at $v$ and the second has weight $\lambda$. As $Z$ is $\TT_{\exp}$-fixed, then $\lambda s^*h_i=1$. Therefore $\mcal L_{0,\mathsf H}^{\otimes e}$ pulled back from a line bundle on $\overline{\Hilb}^{\sim,n}$ of $\TT_{\exp}$-weight $h_i^e$.

Write $\iota:\mathsf F\subset\Hilb^{\sim,n}$ be the pullback of $(\overline{\Hilb}^{\sim,n})^{\TT_{\exp}}\subset\overline{\Hilb}^{\sim,n}$, then $\mathsf F=\bigsqcup_h\mathsf F_h$ for the union of different $h_i$. Then \[
[q^n]W(-q,u)=(-1)^n\sum_h\chi_{\TT_{\exp}}\left(\mathsf F_h,\frac{\beta_h}{1-u\mcal L_{0,\mathsf H}}\right)
\]
for $\beta_h:=(\iota_*^{-1}\widehat{\scr O}^{\vir}_{\Hilb^{\sim,n},\scr L|_E,y})|_{\mathsf F_h}$. By previous paragraph, we have $M|_{\mathsf F_h}=h^{-e}\mcal L_{0,\mathsf H}^e$ where $M$ is a weight zero bundle come from coarse moduli space, therefore $(M-1)^r=0$ for $r\gg0$. Therefore, over $\mathsf F_h$, we have
\[
\frac{1}{1-u\mcal L_{0,\mathsf H}}=\left(\sum_{j=0}^{e-1}(u\mcal L_{0,\mathsf H})^j\right)\sum_{k=0}^{r-1}\frac{(uh)^{ek}(M-1)^k}{(1-(uh)^e)^{k+1}}.
\]
Hence
\[
[q^n]W(-q,u)=(-1)^n\sum_h\sum_{j=0}^{e-1}\sum_{k=0}^{r-1}\frac{u^j(uh)^{ek}}{(1-(uh)^e)^{k+1}}\chi_{\TT_{\exp}}\left(\mathsf F_h,\beta_h\otimes\mcal L_{0,\mathsf H}^j(M-1)^k\right),
\]
with only poles at $(uh)^e=1$. Moreover, since $j+ek<e(k+1)$, then it is zero if $u$ goes to infinity.
\end{proof}

Moreover, we need to prove a similar result of Proposition \ref{prop:fundamental-torus-localization}. Consider formal variable $u$ as the standard character of a torus $\bb C_u^*$. Consider $\bb C_u^*$-action on $P_{N_{E/V}}$ as $g\cdot[s:v]=[s:gv]$ for $g\in\bb C_u^*$, then $X_{P_{N_{E/V}},E_{\infty}}^{\bb C_u^*\times\TT_{\exp}}=E_0\sqcup E_{\infty}$. Write 
\[
X_{P_{N_{E/V}},E_{\infty}}^{\circ}:=X_{P_{N_{E/V}},E_{\infty}}\backslash D_E=\Tot_E(N_{E/V}\oplus L_{\bullet,E}\oplus\omega_E\otimes(\det L_{\bullet,E})^{-1}\otimes N_{E/V}^{-1}).
\]
Since the tensor product of the normal bundles of two sides of first splitting nodes are 
\[
(up_E^*N_{E/V})^{-1}\otimes(p_E^*N_{E/V}\otimes\mcal L_{0,\mathsf H}^{-1})
\cong u^{-1}\mcal L_{0,\mathsf H}^{-1},
\]
then we have
\begin{equation}\label{eq:localization-Section-7}
\DT^{\bb C_u^*\times\TT_{\exp}}(X_{P_{N_{E/V}},E_{\infty}},D_E)_{\scr L_+}(u;-q)=\DT^{\bb C_u^*\times\TT_{\exp}}(X_{P_{N_{E/V}},E_{\infty}}^{\circ})_{\scr L_+}(u;-q)\cdot W(-q,u).
\end{equation}
Now we begin to prove the general case.

\begin{proof}[Proof of Theorem \ref{thm:tautological-DT4}]
We only need to consider case \eqref{eq:general-split-models}. If $E=\emptyset$, then it follows from the results of $\bb C^4$ (Theorem \ref{thm:DT-C4}), local curves (Theorem \ref{thm:DT-local-curve}), and local surfaces (Theorem \ref{thm:local-canonical-surface}).

From now, we let $E\neq\emptyset$. First, we claim that $\DT^{\bb C_u^*\times\TT_{\exp}}(X_{P_{N_{E/V}},E_{\infty}},D_E)_{\scr L_+}(u;-q)$ is regular at $\mcal P$. Indeed, since $\dim E_i\leq1$, then $\rank L_{\bullet,E}|_{E_i}\geq1$ and $(X_{P_{N_{E/V}},E_{\infty}},D_E)$ has two spectral construction. Therefore
\begin{align*}
\widehat{\scr O}^{\vir,\bb C_u^*\times\TT_{\exp}}_{\Hilb^n(X_{P_{N_{E/V}},E_{\infty}},D_E),\scr L_+,y}&=y^{n/2}\left(\mathrm{Norm}(\scr L_+)\right)^{-1/2}\star\left(\Lambda_{-1}(\scr L_+^{[n]}\otimes y^{-1})\otimes\right)\Psi_f[\scr O_{\mcal A^n}]\\
&\in K_0^{\bb C_u^*\times\TT_{\exp}}(\Hilb^n(X_{P_{N_{E/V}},E_{\infty}},D_E))[\mathrm{wt}(\scr L_+)^{\pm1/2},y^{\pm1/2}]
\end{align*}
for $f:\Hilb^n(X_{P_{N_{E/V}},E_{\infty}},D_E)\to\mcal A^n$, using the proof of Lemma \ref{lem-coarse-descent-norm}, that is, we can directly choose
\[
\mathrm{Sq}_{-1/2}(z)=\lambda^{-1/2}\sum_{j=0}^{r}\binom{-1/2}{j}(z/\lambda-1)^j.
\]
Here we work separately on each open and closed locus where $Z$ has length $n_a$ over each connected component of $E$, with $\lambda=\prod_a(\mathrm{wt}(\scr L_+|_a)^{n_a})$ is the weight of $\mathrm{Norm}(\scr L_+)$.

Consider $\TT\subset\bb C_u^*\times\TT_{\exp}$ as $(1,1,t)$, then $X_{P_{N_{E/V}},E_{\infty}}^{\TT}$ is proper. Using the proof of Lemma \ref{lem:DM-stack-K-group-fixed-iso}, we use stratification of complement of $\TT$-fixed loci, then each stabilizer $H_i$ of each stratum do not contain $\TT$. Then we can choose a suitable non-trivial character of $\bb C_u^*\times\TT_{\exp}/H_i$ pulled back to $\bb C_u^*\times\TT_{\exp}$ to get a non-trivial character $\xi$ such that $\xi|_{H_i}=1$ but $\xi|_{\TT}\neq1$. Hence we let
\[
\Sigma:=\left\langle 1-\xi:\xi\in\bb X^*(\bb C_u^*\times\TT_{\exp}),\xi|_{\TT}\neq1\right\rangle,
\]
which induce 
\[
\chi_{\bb C_u^*\times\TT_{\exp}}\left(\widehat{\scr O}^{\vir,\bb C_u^*\times\TT_{\exp}}_{\Hilb^n(X_{P_{N_{E/V}},E_{\infty}},D_E),\scr L_+,y}\right)\in\Sigma^{-1}K_0^{\bb C_u^*\times\TT_{\exp}}(\mathrm{pt})[\mathrm{wt}(\scr L_+)^{\pm1/2},y^{\pm1/2}].
\]
Since $\xi|_{\TT}\neq1$, the denominator $1-\xi^k$ remains nonzero at $u=\zeta h_i^{-1}$, then the claim follows.

Taking $\Log$ at \eqref{eq:localization-Section-7} and use the case of $E=\emptyset$ we have proved, the direct calculation gives
\begin{align*}
&\Log W(-q,u)-\chi_{\TT_{\exp}}\left(E,\frac{\Lambda_{-1}(\Omega_E)}{1-uN_{E/V}}H(y/\scr L_E,q)\right)\\
&=\Log\DT^{\bb C_u^*\times\TT_{\exp}}(X_{P_{N_{E/V}},E_{\infty}},D_E)_{\scr L_+}(u;-q)-\chi_{\TT_{\exp}}\left(E,\left(\frac{1-\ell}{\Lambda_{-1}(L_{\bullet,E}^{\vee})}+\frac{\ell\Lambda_{-1}(\Omega_E)}{\ell-uN_{E/V}}\right)H(y/\scr L_E,q)\right).
\end{align*}
Here $\ell:=\omega_E\otimes(\det L_{\bullet,E})^{-1}$. Now we claim that both sides of this equation are zero.

For LHS, it is regular at $\bb P^1_u\backslash \mcal P$ and is zero at infinity. Indeed, by Lemma \ref{lem:W-pole-section-7}, the first term satisfies this condition. For the second term, since $h_i^{-1}N_{E/V}|_{E_i}$ is of weight zero and $\dim E_i\leq1$, then $(1-h_i^{-1}N_{E/V}|_{E_i})^2=0$ and 
\[
\left.\frac{1}{1-uN_{E/V}}\right|_{E_i}=\frac{1}{1-uh_i}+\frac{uh_i}{(1-uh_i)^2}(h_i^{-1}N_{E/V}|_{E_i}-1).
\]
Hence it is also regular at $\bb P^1_u\backslash \mcal P$ and is zero at infinity.

For RHS, it is regular at $\mcal P$. Indeed, the first term follows from the previous claim we have proved. For the second term, let $u=\zeta h_j^{-1}$, then $(\ell-uN_{E/V})|_{E_i}=\ell|_{E_i}-\zeta h_j^{-1}N_{E/V}|_{E_i}$. Since $\ell|_{E_i}=\omega_Y(S)|_{E_i}$, it has non-trivial $\TT$-weights. But $\zeta h_j^{-1}N_{E/V}|_{E_i}$ is of $\TT$-weight zero and hence $\ell|_{E_i}-\zeta h_j^{-1}N_{E/V}|_{E_i}$ is invertible. Hence it is also regular at $\mcal P$.

Combining these two observations, both sides of the equation are regular at $\bb P^1_u$ and vanish when $u=\infty$. This forces that both sides of this equation are zero and the claim follows. Then we find the formula of $W(-q,0)=1+F^{\sim}_{N_{E/V}}(-q)$ and $\DT^{\bb C_u^*\times\TT_{\exp}}(X_{P_{N_{E/V}},E_{\infty}},D_E)_{\scr L_+}(u;-q)$. Taking $u^{1/2}\to1$ and using the case of $E=\emptyset$ and \eqref{eq:degeneration-formula-section-7}, we get the formula of $\DT^{\TT_{\exp}}(X_{V,E},D_E)_{\scr L_-}(-q)$. Then the final result follows from taking $h_i^{1/2}\to\mathrm{wt}_{\TT}(N_{S/Y}|_{F_i})^{1/2}$ and several direct calculations. Here we use several times of Lemma \ref{lem:limit-base-torus}.
\end{proof}

\end{document}